\documentclass[a4paper,10pt]{article}
\usepackage[hmargin=23mm,vmargin=21mm]{geometry}
\usepackage[T1]{fontenc}
\usepackage{tgtermes,tgheros}

\usepackage{amsmath,amssymb,amsthm,mathtools}
\numberwithin{equation}{section}

\newtheorem{theorem}{Theorem}[section]
\newtheorem{proposition}[theorem]{Proposition}
\newtheorem{lemma}[theorem]{Lemma}
\newtheorem{corollary}[theorem]{Corollary}
\newtheorem{maintheorem}{Theorem}

\newtheorem{conjecture}[maintheorem]{Conjecture}

\theoremstyle{definition}
\newtheorem{definition}[theorem]{Definition}
\newtheorem{example}[theorem]{Example}

\usepackage{enumitem}
\setlist[enumerate]{label=\textup{(\arabic*)}}
\usepackage{array,booktabs,tikz,float,capt-of}
\usetikzlibrary{arrows.meta,decorations.markings,positioning,calc}
\usepackage{xcolor}
\input{tropical_trees_82}
\usepackage[hyperfootnotes=false]{hyperref}
\hypersetup{
  unicode=true,
  colorlinks=true,
  linkcolor=blue!50!black,
  citecolor=green!35!black,
  urlcolor=blue!60!black,
  pdftitle={Mirrors of q-Painlevé surfaces and mock modularity},
  pdfauthor={Yuma Mizuno}
}

\usepackage[backend=biber,style=numeric-comp,maxbibnames=99,giveninits=true,isbn=false]{biblatex}

\DeclareFieldFormat*{title}{\mkbibemph{#1}}
\DeclareFieldFormat{journaltitle}{#1}
\DeclareFieldFormat{booktitle}{#1}
\renewbibmacro{in:}{\ifentrytype{article}{}{\printtext{\bibstring{in}\intitlepunct}}}
\usepackage{titling}
\predate{}\postdate{}\date{}
\makeatletter
\newcommand{\titlenote}[1]{\begingroup\renewcommand{\thefootnote}{}%
  \renewcommand{\@makefntext}[1]{\parindent=1em ##1}\footnotetext{#1}\endgroup}
\makeatother

\newcommand{\Z}{\mathbb{Z}}
\newcommand{\Q}{\mathbb{Q}}
\newcommand{\R}{\mathbb{R}}
\newcommand{\C}{\mathbb{C}}
\newcommand{\HH}{\mathbb{H}}
\newcommand{\PP}{\mathbb{P}}
\newcommand{\cO}{\mathcal{O}}
\newcommand{\cR}{\mathcal{R}}
\newcommand{\cT}{\mathcal{T}}
\newcommand{\cI}{\mathcal{I}}
\newcommand{\ee}{\mathrm{e}}
\newcommand{\ii}{\mathrm{i}}
\newcommand{\SL}{\mathrm{SL}}
\newcommand{\Mp}{\mathrm{Mp}}
\newcommand{\GL}{\mathrm{GL}}

\DeclareMathOperator{\Pic}{Pic}
\DeclareMathOperator{\Hom}{Hom}
\DeclareMathOperator{\Adm}{Adm}
\DeclareMathOperator{\Spec}{Spec}
\DeclareMathOperator{\Proj}{Proj}
\DeclareMathOperator{\Res}{Res}
\DeclareMathOperator{\ad}{ad}
\DeclareMathOperator{\CT}{CT}
\DeclareMathOperator{\HP}{HP}
\DeclareMathOperator{\coker}{coker}

\DeclareMathOperator{\rk}{rk}
\DeclareMathOperator{\lcm}{lcm}
\DeclareMathOperator{\id}{id}

\title{Mirrors of $q$-Painlev{\'e} surfaces and mock modularity}
\author{Yuma Mizuno}

\begin{document}
\maketitle

\begin{abstract}
We consider a $q$-Painlev{\'e} surface (a rational surface $Y$ with a nef anticanonical nodal cycle $D$ satisfying $D^2=0$). We show that the genus-$0$ log Gromov--Witten generating series and the structure constants of the theta basis of the mirror algebra converge absolutely for every character $\chi:\Pic(Y)\to\C^\times$ satisfying $0<|\chi(D)|<1$. From this mirror algebra we construct a flat projective family with a smooth elliptic curve as boundary.
After a suitable normalization, these series admit completions satisfying holomorphic anomaly equations and Jacobi transformation laws, and are weak mixed mock Jacobi forms.
\end{abstract}

\section{Introduction}\label{sec:intro}

Let $Y$ be a smooth complex projective rational surface, and let $D\in|-K_Y|$ be a reduced connected anticanonical divisor.
When $D$ has at least one singularity and all of its singularities are nodes, $(Y,D)$ is called a Looijenga pair \cite{Looijenga81,GHK15Moduli}, \cite[Definition 1.1]{GHK15Mirror}.
The divisor $D$ is either an irreducible rational curve with a single node or a cycle of smooth rational curves.
In this paper we treat square-zero Looijenga pairs, in which $D$ is nef and $D^2=0$.
These are $q$-Painlev{\'e} surfaces (generalized Halphen surfaces of multiplicative type) in Sakai's theory, and they also appear in the study of connection-preserving deformations of linear $q$-difference equations \cite{Sakai01,JimboSakai96}.

Gross, Hacking, and Keel constructed the ring of functions on the mirror surface together with a basis from counts of rational curves tangent to $D$ \cite{GHK15Mirror}.
The elements of this basis are called theta elements and are indexed by the integral points of the tropicalization of $(Y,D)$ \cite[\S 1.2, Theorem 0.1]{GHK15Mirror}.
The product of theta elements is determined by a scattering diagram attaching a wall function $f_{\mathfrak d}$ to each rational ray $\mathfrak d$ of the tropicalization \cite[Theorem 2.34]{GHK15Mirror}.
Every nonzero integral point $i$ can be written uniquely as $i=\kappa u$, where $u$ is the primitive generator of the ray $\mathfrak d$ through that point and $\kappa$ is a positive integer.
We write $h_i$ for the generating series of genus-$0$ log Gromov--Witten invariants with prescribed contact direction $u$ and contact order $\kappa$ (equation~\eqref{eq:wall-series}). By \cite[Definition 3.3]{GHK15Mirror} and \cite[Example 3.14]{GrossSiebert22}, the wall function $f_{\mathfrak d}$ in the formal variable $T$ satisfies
\[
  \log f_{\mathfrak d}(T)=\sum_{\kappa\ge1}\kappa h_{\kappa u}T^\kappa.
\]

When the product of theta elements is expanded in this basis, each coefficient is a formal series just like the generating series $h_i$.
In Theorem~\ref{thm:main-convergence}, we determine a region on which these series converge, and compactify the mirror surface there by adjoining a smooth elliptic curve.

Let $\tau$ be the period of this elliptic curve. After we change basis to match theta functions on the boundary, the generating series and structure constants admit real-analytic completions.
Theorem~\ref{thm:main-anomaly} gives the holomorphic anomaly equations for the completions, and Theorem~\ref{thm:main-jacobi} gives their Jacobi transformation laws. It follows that the generating series and structure constants are weak mixed mock Jacobi forms, and their theta coefficients are weak mixed mock modular forms.

The generating series $h_i$ is known to admit a combinatorial description.
More specifically, by the Gross--Pandharipande--Siebert formula, its coefficients are expressed as weighted sums of planar tropical trees
\cite[Theorem 2.8]{GPS10}, \cite[Theorems 3.25, 3.33]{GHK15Mirror}.

\smallskip
\noindent
\begin{minipage}[c]{.51\linewidth}
  \setlength{\parindent}{1em}%
  \indent In Example~\ref{ex:n8} for a surface of type $A_7^{(1)\prime}$, the generating series of contact order $1$ yields a component of a vector-valued Jacobi form of weight $-3/2$,
  \[
    \frac{1}{\eta(\tau)^4}\sum_{m\in\Z}q^{m^2}\xi^{2m},
    \qquad q=e^{2\pi\ii\tau},\quad \xi=e^{2\pi\ii x}.
  \]
  Here let $\tau\in\HH$, $x\in\C$, and let $\eta$ be the Dedekind eta function.
  The coefficient of $q^{11/6}\xi^2$ equals the sum $-4+8=4$ of the contributions of the two trees in Figure~\ref{fig:intro-trees}.
\end{minipage}\hfill
\begin{minipage}[c]{.46\linewidth}
  \TropIntro
  \captionof{figure}{Two planar tropical trees with incoming edges in four directions (Section~\ref{subsec:tropical-trees}).}
  \label{fig:intro-trees}
\end{minipage}\par\smallskip

\subsection{Convergence and construction of the mirror family}

We write $\vartheta_i$ for the theta element corresponding to an integral point $i$ of the tropicalization, and expand the product as
\[
  \vartheta_i\vartheta_j=\sum_k\alpha_{i,j;k}\vartheta_k.
\]
Both the structure constants $\alpha_{i,j;k}$ and the generating series $h_{\kappa u}$ are formal series $\sum_\beta a_\beta\mathsf z^\beta$ indexed by curve classes $\beta\in\Pic(Y)$.
Given a character $\chi:\Pic(Y)\to\C^\times$, replacing the monomial $\mathsf z^\beta$ by $\chi(\beta)$ yields the series $\sum_\beta a_\beta\chi(\beta)$.

We denote a divisor and its linear equivalence class by the same symbol, and set $q=\chi(D)$.
Since $\chi(\beta+jD)=\chi(\beta)q^j$, collecting the terms in $\beta+\Z D$ produces a Laurent series in $q$.
We therefore impose a condition only on $q$ and,
for each sublattice $L$ of $\Pic(Y)$ containing $D$, set
\[
  \cT_L=\{\chi\in\Hom(L,\C^\times)\mid 0<|\chi(D)|<1\},
\]
and write $\cO_{\cT_L}$ for the sheaf of holomorphic functions on this open set. If we let $D^\perp=\{\beta\in\Pic(Y)\mid D\cdot\beta=0\}$, then $D^2=0$ implies $D\in D^\perp$. The restriction map on characters
\[
  \operatorname{res}:\cT_{\Pic(Y)}\longrightarrow\cT_{D^\perp},\qquad \chi\longmapsto\chi|_{D^\perp}
\]
is a principal $\C^\times$-bundle for the action $(\lambda\cdot\chi)(\beta)=\lambda^{D\cdot\beta}\chi(\beta)$ (Section~\ref{subsec:height-filtration}).

Let $n$ be the number of components of the cycle $D$, fix an orientation, and write its components in order as $D_0,\dotsc,D_{n-1}$.
We denote the nonzero integral points of the tropicalization by $[m,j]$ ($m\ge1$, $j\in\Z/nm\Z$) (Section~\ref{subsec:tropicalization}).
We call $m$ the \emph{height} of the point $[m,j]$ and of the theta element $\vartheta_{[m,j]}$.
The origin $[0,0]=0$ and the theta element $\vartheta_0=1$ are assigned height $0$.
We write $\operatorname{ht}(i)$ for the height of the point $i$.

For each integer $r\ge0$, we define the submodule $\mathcal P_r$ of $\operatorname{res}_*\cO_{\cT_{\Pic(Y)}}$ by the homogeneity condition
\[
  f(\lambda\cdot\chi)=\lambda^r f(\chi)\qquad(\lambda\in\C^\times)
\]
on local sections $f$. The sheaf $\mathcal P_r$ is invertible on $\cT_{D^\perp}$, and $\mathcal P_0=\cO_{\cT_{D^\perp}}$.

We define the free module $\mathcal A$ on $\cT_{\Pic(Y)}$ by
\[
  \mathcal A=\cO_{\cT_{\Pic(Y)}}\otimes_\C\biggl(\bigoplus_i\C\vartheta_i\biggr).
\]
We also write $\vartheta_i$ for $1\otimes\vartheta_i$ in what follows.
For each integer $m\ge0$, let $\mathcal A_m$ be the submodule spanned by the theta elements of height at most $m$, and write $\mathcal A_m(\chi)$ for the fiber of $\mathcal A_m$ at $\chi\in\cT_{\Pic(Y)}$.
We define the module $\cR_m$ and the graded module $\cR$ on $\cT_{D^\perp}$ by
\[
  \cR_m=\bigoplus_{\operatorname{ht}(i)\le m}\mathcal P_{m-\operatorname{ht}(i)}\vartheta_i
  \subset\operatorname{res}_*\mathcal A_m,\qquad \cR=\bigoplus_{m\ge0}\cR_m.
\]

\begin{maintheorem}[Convergence and construction of the mirror family]\label{thm:main-convergence}
Let $(Y,D)$ be a square-zero Looijenga pair.
\begin{enumerate}[ref=\arabic*]
  \item\label{item:main-series}
  All generating series $h_{\kappa u}$ and all structure constants $\alpha_{i,j;k}$ converge absolutely and locally uniformly on $\cT_{\Pic(Y)}$.
  In either series, for each $\beta_0\in\Pic(Y)$, the series $\sum_{j\in\Z}a_{\beta_0+jD}q^j$ contains only finitely many negative powers, and the radius of convergence of its positive-power part is at least $1$.
  \item\label{item:main-family}
  If we use the convergent structure constants to define $\vartheta_i\vartheta_j=\sum_k\alpha_{i,j;k}\vartheta_k$, then $\mathcal A$ becomes a commutative algebra with unit $\vartheta_0$, and we have
  \[
    \mathcal A_a\mathcal A_b\subset\mathcal A_{a+b},\qquad \cR_a\cR_b\subset\cR_{a+b}.
  \]
  This multiplication makes $\cR$ a commutative graded algebra locally of finite presentation over $\cT_{D^\perp}$.
  \item\label{item:main-boundary}
  Let $\mathcal J$ be the homogeneous ideal sheaf of $\cR$ generated by $\mathcal P_1\vartheta_0\subset\cR_1$, and set
  \[
    Z=\Proj_{\cT_{D^\perp}}\cR,\qquad E=\Proj_{\cT_{D^\perp}}(\cR/\mathcal J)\subset Z.
  \]
  The morphism $Z\to\cT_{D^\perp}$ is a flat projective family of Gorenstein surfaces, and $E$ is a relative Cartier divisor smooth over $\cT_{D^\perp}$. For each $\chi\in\cT_{D^\perp}$, setting $q=\chi(D)$, we have $E_\chi\cong\C^\times/q^\Z$, and the normal bundle $N_{E_\chi/Z_\chi}$ has degree $n$.
  \item\label{item:main-poles}
  The inclusions $\cR_m\hookrightarrow\operatorname{res}_*\mathcal A_m$ in each degree induce an isomorphism over $\cT_{\Pic(Y)}$
  \[
    \Spec_{\cT_{\Pic(Y)}}\mathcal A\xrightarrow{\sim}\operatorname{res}^*(Z\setminus E).
  \]
  Under this isomorphism, the filtration by the height of theta elements agrees with the filtration by pole order along the boundary. That is, for each $\chi\in\cT_{\Pic(Y)}$ and each integer $m\ge0$,
  \[
    \mathcal A_m(\chi)=H^0\bigl(Z_{\operatorname{res}(\chi)},\cO(mE_{\operatorname{res}(\chi)})\bigr).
  \]
  \item\label{item:main-del-pezzo}
  For each $\chi\in\cT_{D^\perp}$, $E_\chi$ is an ample anticanonical divisor on $Z_\chi$. If $Z_\chi$ is smooth, then $Z_\chi$ is a del Pezzo surface of degree $n$.
\end{enumerate}
\end{maintheorem}

\subsection{Holomorphic anomaly equations and Jacobi transformation laws}\label{subsec:intro-anomaly}

We express the generating series $h_{\kappa u}$ and the structure constants of Theorem~\ref{thm:main-convergence} using theta functions on the elliptic curve at the boundary of the mirror surface.

Let $K\subset\Pic(Y)$ be the lattice of classes orthogonal to every $D_i$. Then $D\in K$, and $R=K/\Z D$ becomes a positive-definite even lattice of rank $9-n$ with respect to $B(\bar x,\bar y)=-x\cdot y$ (Section~\ref{subsec:lattice-types}).
Let $\HH$ be the upper half-plane, and let $(\tau,z)\in\HH\times(R\otimes\C)$. Set $\ee(t)=\exp(2\pi\ii t)$, $q=\ee(\tau)$, and $q^r=\ee(r\tau)$ ($r\in\Q$).
We define the line bundle $N_\tau$ of degree $n$ on $E_\tau=\C^\times/q^\Z$ by $(x,v)\sim(qx,q^{-n/2}x^{-n}v)$ and set $S_m(\tau)=H^0(E_\tau,N_\tau^m)$.
Set $\nu=12-n$. For $m\ge1$ and $0\le j<nm$, define the theta basis of $S_m(\tau)$ and the rational numbers $d_{m,j}$ used in the change of basis by
\[
  \sigma_{m,j}(\tau,x)=\sum_{r\equiv j\bmod nm}q^{r^2/(2nm)}x^r,\qquad
  d_{m,j}=\frac{j^2}{2nm}-\frac j2-\frac{m\nu}{24}
\]
(Section~\ref{sec:theta-weil}, Proposition~\ref{prop:aux-indep}). For $m=0$, set $\sigma_{0,0}=1$ and $d_{0,0}=0$.

Choose a $(-1)$-curve $O$ on $Y$ (Section~\ref{subsec:lattice-types}). Since $O\cdot D=1$, the curve $O$ meets a unique boundary component, so we relabel the boundary components along the orientation so that this component is $D_0$.
Moreover, there is a unique lift $z_O$ of $z$ to $K\otimes\C$ orthogonal to $O$.
We define the character $\chi^O_{\tau,z}:\Pic(Y)\to\C^\times$ by
\begin{equation}\label{eq:standard-character}
 \chi^O_{\tau,z}(\beta)=q^{(O+D)\cdot\beta}\ee(-\beta\cdot z_O)
 \qquad(\beta\in\Pic(Y)).
\end{equation}

We define the components of the generating series and structure constants in the theta basis by
\begin{equation}\label{eq:chosen-components}
 \begin{aligned}
 h^O_{m,j}(\tau,z)&=q^{d_{m,j}}h_{[m,j]}(\chi^O_{\tau,z}),\\
 \alpha^{O;c,k}_{a,i;b,j}(\tau,z)&=q^{d_{a,i}+d_{b,j}-d_{c,k}}\alpha_{[a,i],[b,j];[c,k]}(\chi^O_{\tau,z}),
 \end{aligned}
\end{equation}
and call $\alpha^{O;c,k}_{a,i;b,j}$ the \emph{product coefficients}. Here $m,a,b\ge1$ and $0\le c\le a+b$, and the second indices $i,j,k$ run over the same ranges as in the theta basis above.

If we change $O$ and relabel the boundary components accordingly, the values in \eqref{eq:chosen-components} for the same indices do not change (Proposition~\ref{prop:independent-origin}). Below we omit the superscript $O$ from $h$ and $\alpha$.
We define the \emph{level} of a product coefficient $\alpha_{a,i;b,j}^{c,k}$ to be $\ell=a+b-c$. The product coefficients of level $0$ are the entries of the multiplication of sections $S_a(\tau)\otimes S_b(\tau)\to S_{a+b}(\tau)$ (Proposition~\ref{prop:aux-indep}), and we write them as $M_{a,i;b,j}^{a+b,k}(\tau)$.

Let $\HH^-$ be the lower half-plane, let $V,W$ be finite-dimensional complex vector spaces, and let $\Omega\subset\HH\times V$ be an open set.
Suppose that a function $\widehat g: \Omega\to W$ is represented as $\widehat g(\tau,z)=G(\tau,z,\bar\tau)$ by a holomorphic function $G: \Omega\times\HH^-\to W$.
Such a $G$ is uniquely determined by $\widehat g$.
When the limit $g(\tau,z)=\lim_{\operatorname{Im}u\to-\infty}G(\tau,z,u)$ exists locally uniformly on $\Omega$,
we call the function $g: \Omega\to W$ the \emph{holomorphic limit} of $\widehat g$, and $\widehat g$ a \emph{completion} of $g$.

\begin{maintheorem}[Holomorphic anomaly equations]\label{thm:main-anomaly}
The functions $h_{m,k}$ and $\alpha_{a,i;b,j}^{c,k}$ admit unique completions $\widehat h_{m,k}$ and $\widehat \alpha_{a,i;b,j}^{c,k}$ satisfying \textup{(1)} and \textup{(2)} below.
Set $y=\operatorname{Im}\tau$, and let $\partial_{\bar\tau}$ denote the partial derivative with $z$ held fixed.
\begin{enumerate}
  \item The $\partial_{\bar\tau}$-derivative of $\widehat h_{m,k}$ is determined solely by the $\widehat h_{a,i}$ with $a<m$:
  \begin{equation}\label{eq:intro-anomaly-wall}
    \partial_{\bar\tau}\widehat h_{m,k}
    =\frac{\sqrt{2n}}{32\pi\ii y^{3/2}}\sum_{\substack{a+b=m\\a,b>0}}\sqrt{mab}\sum_{i,j}
      \overline{M_{a,i;b,j}^{m,k}(\tau)}\,\widehat h_{a,i}\widehat h_{b,j}.
  \end{equation}
  In particular, $\widehat h_{1,k}=h_{1,k}$ is holomorphic in $\tau$.
  \item On the section ring $S_\tau=\bigoplus_{m\ge0}S_m(\tau)$, let $\widehat \alpha^{(0)}$ be the multiplication of sections.
  For $\ell\ge1$, define the linear map $\widehat \alpha^{(\ell)}: S_\tau\otimes S_\tau\to S_\tau$ of degree $-\ell$ as follows.
  When $a,b>0$ and $c=a+b-\ell\ge0$, its matrix entries on $S_a(\tau)\otimes S_b(\tau)$ are $\widehat \alpha_{a,i;b,j}^{c,k}$, and it is zero on all other direct summands.
  For $s\ge1$, define the entries from $S_m(\tau)$ to $S_c(\tau)$ of the linear map $\cR^{(s)}: S_\tau\to S_\tau$ of degree $-s$, when $c=m-s\ge0$, by
  \begin{equation}\label{eq:intro-anomaly-conn}
    \cR_{c,j;m,k}=\frac{\sqrt{2nmcs}}{16\pi\ii y^{3/2}}\sum_i\widehat h_{s,i}\,\overline{M_{s,i;c,j}^{m,k}(\tau)}
    \quad(c>0),\qquad
    \cR_{0,0;m,k}=\frac{m\widehat h_{m,k}}{8\pi\ii y^2}\quad(c=0).
  \end{equation}
  For $\ell\ge1$, differentiating entrywise gives
  \begin{equation}\label{eq:intro-anomaly-prod}
    \partial_{\bar\tau}\widehat \alpha^{(\ell)}
    =\sum_{s=1}^{\ell}\Bigl(\widehat \alpha^{(\ell-s)}(\cR^{(s)}\otimes1+1\otimes\cR^{(s)})-\cR^{(s)}\widehat \alpha^{(\ell-s)}\Bigr).
  \end{equation}
\end{enumerate}
\end{maintheorem}

We state the transformation laws of the completions under a change of period basis for the generators $S,T$ of $\SL_2(\Z)$.
Their action is $S(\tau,z)=(-1/\tau,z/\tau)$ and $T(\tau,z)=(\tau+1,z)$.
For each integer $d\ge1$, define the unitary matrices $U_d(S),U_d(T)$ indexed by $j,j'\bmod d$ by
\begin{equation}\label{eq:intro-weil}
  U_d(S)_{j,j'} = \ee(-d/4)\frac{\ee(-jj'/d)}{\sqrt{d}},
  \qquad
  U_d(T)_{j,j'} = \delta_{j,j'}\,\ee\!\left(\frac{j^2}{2d} - \frac{j}{2} + \frac{d}{8}\right).
\end{equation}
Set the scalar factors to be
\begin{equation}\label{eq:lambda-ST}
  \begin{aligned}
    J_S &= \tau, & j_S &= (-\ii\tau)^{1/2}, & \lambda_S &= -\ee(n/4)\,\ee\!\left(\frac{B(z,z)}{2\tau}\right),\\
    J_T &= 1, & j_T &= 1, & \lambda_T &= \ee\!\left(-\frac{\nu}{24}-\frac{n}{8}\right).
  \end{aligned}
\end{equation}
We choose the branch of the square root that takes the value $1$ at $\tau=\ii$.

\begin{maintheorem}[Jacobi transformation laws and theta decomposition]\label{thm:main-jacobi}
Write $h_m(\tau,z),\alpha_{a,b;c}(\tau,z)$ for the column vectors formed by the components $h_{m,j},\alpha_{a,i;b,j}^{c,k}$, respectively. Denote their completions in the same way.
The indices of the product coefficients are ordered as $(i,j,k)$.
\begin{enumerate}
  \item For $g=S,T$,
  \begin{align}
    \widehat h_m(g(\tau,z))
      &=J_g^{-2}\lambda_g^m j_g U_{nm}(g)\,\widehat h_m(\tau,z), \label{eq:intro-jacobi-wall}\\
    \widehat \alpha_{a,b;c}(g(\tau,z))
      &=\lambda_g^\ell j_g\bigl(U_{na}(g)\otimes U_{nb}(g)\otimes\overline{U_{nc}(g)}\bigr)\widehat \alpha_{a,b;c}(\tau,z)
      \quad(c>0), \label{eq:intro-jacobi-prod}\\
    \widehat \alpha_{a,b;0}(g(\tau,z))
      &=\lambda_g^{a+b}j_g^2\bigl(U_{na}(g)\otimes U_{nb}(g)\bigr)\widehat \alpha_{a,b;0}(\tau,z). \notag
  \end{align}
  \item For $u,v\in R$,
  \[
    \begin{aligned}
      \widehat h_m(\tau,z+u+\tau v)
        &=\ee\!\left(-mB(v,z)-\frac{m\tau}{2}B(v,v)\right)\widehat h_m(\tau,z),\\
      \widehat \alpha_{a,b;c}(\tau,z+u+\tau v)
        &=\ee\!\left(-\ell B(v,z)-\frac{\ell\tau}{2}B(v,v)\right)\widehat \alpha_{a,b;c}(\tau,z).
    \end{aligned}
  \]
  \item The completions have at most exponential growth at the cusps.
  The pairs $(h_m,\widehat h_m)$ and $(\alpha_{a,b;c},\widehat \alpha_{a,b;c})$ are weak mixed mock Jacobi forms for the lattice $(R,B)$ in the sense of Definition~\ref{def:mock-jacobi}, with weights, indices, and depth bounds as follows:
  \[
    \begin{array}{c|ccc}
       &\text{weight}&\text{index}&\text{depth bound}\\ \hline
      h_m & -3/2 & m & m-1\\
      \alpha_{a,b;c}\ (c>0) & 1/2 & \ell & \ell\\
      \alpha_{a,b;0} & 1 & a+b & a+b
    \end{array}
  \]
  \item Set $L(d)=d$ if $d$ is odd and $L(d)=2d$ if it is even.
  A necessary and sufficient condition for the action of $\SL_2(\Z)$ defined by the projective classes of the matrices in (1) to be trivial on the principal congruence subgroup $\Gamma(N)=\{g\in\SL_2(\Z)\mid g\equiv I_2\bmod N\}$ is $L(nm)\mid N$ for $h_m$, and $\lcm(L(na),L(nb),L(nc))\mid N$ for $\alpha_{a,b;c}$. For $c=0$, we omit $L(nc)$.
  \item Let $\phi$ be one of $h_m$ or $\alpha_{a,b;c}$ having positive index $m$, and write $\widehat\phi$ for its completion.
  For product coefficients, $m=a+b-c$.
  Let $R^\vee$ be the dual lattice of $R$, and for $\lambda\in R^\vee/mR$ define the lattice theta series by
  \[
    \vartheta_{m,\lambda}(\tau,z)
    =\sum_{\xi\in\lambda+mR}q^{B(\xi,\xi)/(2m)}\ee(B(\xi,z)).
  \]
  Then they can be written uniquely as
  \[
    \phi(\tau,z)=\sum_{\lambda\in R^\vee/mR}\phi_\lambda(\tau)\,\vartheta_{m,\lambda}(\tau,z),
    \qquad
    \widehat\phi(\tau,z)=\sum_{\lambda\in R^\vee/mR}\widehat\phi_\lambda(\tau)\,\vartheta_{m,\lambda}(\tau,z).
  \]
  The vector $(\phi_\lambda)_\lambda$ of theta coefficients is a vector-valued weak mixed mock modular form with completion $(\widehat\phi_\lambda)_\lambda$.
  Its weight is smaller than the value in (3) by $(9-n)/2$, and its depth bound is the same as in (3).
  Its multiplier representation is the tensor product of the original representation with the dual of the Weil representation of $(R,mB)$.
Each nonzero component of $\phi_\lambda$ is, up to a rational power of $q$, the generating series obtained by collecting the coefficients of curve classes $\beta+dD$ over $d\ge0$ from the corresponding $h_{\kappa u}$ or $\alpha_{i,j;k}$ (equation~\eqref{eq:orbit-decomp}).
\end{enumerate}
\end{maintheorem}

Let $m\ge1$ and $k\in\Z/nm\Z$, and set $\kappa=\gcd(m,k)$. Removing the multiple-cover contributions from $h_{m,k}$ by means of the M\"obius function $\mu$, we define the generating series of log BPS invariants by
\[
  h^{\mathrm{BPS}}_{m,k}(\tau,z)
  =\sum_{r\mid\kappa}\frac{\mu(r)(-1)^{\kappa-\kappa/r}}{r^2}\,
  h_{m/r,k/r}(r\tau,rz).
\]
We write its theta expansion as
\[
  h^{\mathrm{BPS}}_{m,k}(\tau,z)
  =\sum_{\lambda\in R^\vee/mR} h^{\mathrm{BPS}}_{m,k,\lambda}(\tau)\,\vartheta_{m,\lambda}(\tau,z).
\]
From the results of Bousseau \cite[\S 8]{BousseauQTV20} and Davison--Mandel \cite[Theorems 2.15, 2.19, Remark 2.16]{DavisonMandel21},
all Fourier coefficients of $h^{\mathrm{BPS}}_{m,k,\lambda}$ are nonnegative integers.

Removing the $m$-th power of the common factor $\eta^{-\nu}$ appearing in the height-$1$ formula (Theorem~\ref{thm:level-one-wall}), we set
\[
  g^{\mathrm{BPS}}_{m,k,\lambda}(\tau)
  =\eta(\tau)^{m\nu}h^{\mathrm{BPS}}_{m,k,\lambda}(\tau).
\]
The numerical examples in Section~\ref{subsec:bps-examples} suggest the following property.

\begin{conjecture}\label{conj:eta-bps}
For every $m\ge1$, $k\in\Z/nm\Z$, and $\lambda\in R^\vee/mR$,
all Fourier coefficients of $g^{\mathrm{BPS}}_{m,k,\lambda}$ are nonnegative integers.
\end{conjecture}

\subsection{Relation to previous work}

The analytic convergence of the mirror and its compactification by an elliptic curve for square-zero Looijenga pairs are stated in \cite[arXiv v1, \S 0.2]{GHK15Mirror}.
Barrott \cite{Barrott21} showed that when $D$ has four components, the coefficients of the defining equation of the mirror family converge in a neighborhood of the origin.
For mirror symmetry between del Pezzo surfaces and rational elliptic surfaces, see \cite{AKO06,DoranThompson18,HK22,CJL}.

Modular forms occur in the generating series for sections of rational elliptic surfaces and for rational curves on $K3$ surfaces \cite{YauZaslow96,BryanLeung00}.
Holomorphic anomaly equations have been studied for generating series of multisections of rational elliptic surfaces and for E-string partition functions \cite{MNVW98,HST99}. For Jacobi forms and holomorphic anomalies in the Gromov--Witten theory of elliptic fibrations, see \cite{OberdieckPixton19}.
Holomorphic anomaly equations and higher-depth mock modularity have also been studied for the Vafa--Witten partition functions \cite{VafaWitten94} of $N=4$ topological Yang--Mills theory \cite{Manschot19,AMP20,Alexandrov21}.

Arg{\"u}z \cite[Conjecture 1.1]{Arguz26} conjectured mock modularity for the log Gromov--Witten series of elliptic fibrations and proved it in heights up to $3$ for the mirror of $\PP^2$ \cite[Corollary 5.8, Conjecture 5.9]{Arguz26}.
For a rational elliptic surface with a fiber of type $I_n$, Theorem~\ref{thm:main-jacobi}~(5) gives weak mixed mock modularity at every height for the one-pointed genus-$0$ series without insertions relative to this fiber.

The relation between the monodromy varieties appearing in the Riemann--Hilbert correspondence for $q$-Painlev{\'e} equations \cite{OhyamaRamisSauloy20,JoshiRoffelsen21,JoshiRoffelsen23,RamisSauloy23,Roffelsen24,JoshiMazzoccoRoffelsen26,RoffelsenStokes26} and
the mirror surface $Z_\chi\setminus E_\chi$ is a subject for future work.

\subsection{Organization of this paper}

In Sections~\ref{sec:theta-weil}--\ref{sec:harmonic} we derive the holomorphic anomaly equations from the change of coordinates between two normal forms of a formal neighborhood of an elliptic curve, and in Sections~\ref{sec:looijenga}--\ref{sec:mock-theta} we apply the result to the mirror family (Figure~\ref{fig:proof-flow}).
In Section~\ref{sec:convergence} we obtain a degeneration and a projective compactification of the affine mirror from the algebra graded by intersection number with the boundary (Theorem~\ref{thm:mirror-degeneration}).
In Section~\ref{sec:completions} we identify the theta elements with the canonical lifts, and in Section~\ref{sec:jacobi} we derive the Jacobi transformation laws from isomorphisms of mirror surface pairs.

\begin{figure}[!ht]
\centering
\hypersetup{linkcolor=black}
\begin{tikzpicture}[
  font=\footnotesize, >=Stealth,
  box/.style={draw=black!55, rounded corners=3pt, align=center, inner sep=4pt, line width=0.55pt},
  arr/.style={->, draw=black!65, line width=0.65pt, shorten >=1.5pt, shorten <=1.5pt},
  lbl/.style={font=\scriptsize, inner sep=2pt}
]
\node[box,text width=4.2cm] (A) at (0,0) {Sections~\ref{sec:looijenga}--\ref{sec:convergence}\quad \textbf{Theorem~\ref{thm:main-convergence}}\\ Convergence of the series and construction of the mirror family};
\node[box,text width=4.2cm] (B) at (5.3,0) {Section~\ref{sec:completions}\quad \textbf{Theorem~\ref{thm:main-anomaly}}\\ Holomorphic anomaly equations};
\node[box,text width=4.6cm] (C) at (10.7,0) {Sections~\ref{sec:jacobi}--\ref{sec:mock-theta}\quad \textbf{Theorem~\ref{thm:main-jacobi}}\\ Jacobi transformation laws and weak mixed mock modularity};

\node[box,text width=5.6cm] (L1) at (0.7,2.05) {Sections~\ref{sec:theta-weil}--\ref{sec:germs}\quad Local theory along an elliptic curve\\ Normal form of the deck transformation and canonical lifts};
\node[box,text width=7.9cm] (L2) at (9.05,2.05) {Section~\ref{sec:harmonic}\quad Harmonic normal form and holomorphic anomaly equations\\ Comparison of the two splittings, transport over one period, and completion};

\draw[arr] (L1.east) -- (L2.west);
\draw[arr] (A.east) -- (B.west);
\draw[arr] (B.east) -- (C.west);
\draw[arr] (A.north |- L1.south) -- node[right,lbl]{Constant term identity} (A.north);
\draw[arr] (B.north |- L2.south) -- node[right,lbl]{Application of the local theory} (B.north);
\draw[arr] (C.north |- L2.south) -- node[right,lbl]{\parbox{2.55cm}{\centering Naturality of the harmonic normal form}} (C.north);
\end{tikzpicture}
\caption{Outline of the proofs of the three main theorems.}\label{fig:proof-flow}
\end{figure}

\paragraph*{Acknowledgments.}
The author was supported by the Irish Research Council Advanced Laureate Award IRCLA/\allowbreak 2023/\allowbreak 1934 held by Robert Osburn.

\paragraph*{Use of AI.}
The author used LLMs in the research and in preparing the manuscript.

\section{Products of theta functions on an elliptic curve and the Weil representation}\label{sec:theta-weil}

\subsection{Bases of theta functions and half-period translation}

Fix an integer $n\ge1$. For $\tau\in\HH$, let $q=\ee(\tau)$, and use $x=\ee(\zeta)$ to write $E_\tau=\C/(\Z+\tau\Z)$ as $\C^\times/q^\Z$.
We define the line bundle $N_\tau$ of degree $n$ on $E_\tau$ as the quotient of $\C^\times\times\C$ by the equivalence relation $(x,v)\sim(qx,q^{-n/2}x^{-n}v)$.
For $m\ge1$, set $d=nm$. Global sections of $N_\tau^m$ correspond to holomorphic functions $f$ on $\C^\times$ satisfying
\begin{equation}\label{eq:N-automorphy}
  f(qx)=q^{-d/2}x^{-d}f(x).
\end{equation}
Substituting the Laurent expansion $f(x)=\sum_r a_rx^r$ gives $a_{r+d}=q^{r+d/2}a_r$.
Hence $q^{-r^2/(2d)}a_r$ depends only on $r\bmod d$. For each residue class, set
\begin{equation}\label{eq:tate-theta}
  \sigma_{m,j}(\tau,x)=\sum_{r\equiv j\bmod d}q^{r^2/(2d)}x^r
  \qquad (j\in\Z/d\Z).
\end{equation}
Since $|q|<1$, each series converges absolutely and locally uniformly on $\HH\times\C^\times$, and these $d$ sections form a basis of $H^0(E_\tau,N_\tau^m)$ (see \cite[\S 5]{Mumford72} for the construction of theta bases in degenerations).
In classical notation, $\sigma_{m,j}(\tau,\ee(\zeta))=\theta\bigl[\begin{smallmatrix}j/d\\0\end{smallmatrix}\bigr](d\zeta\mid d\tau)$ \cite[Ch.~I]{Mumford83}.
For $m=0$, let $\sigma_{0,0}=1$ be the basis, and for $m<0$, since $\deg N_\tau^m<0$, the only section is zero.

When $\tau$ is replaced by $\tau+1$, the ratio of the factors multiplying the terms indexed by $r$ and $r+d$ in \eqref{eq:tate-theta} is $(-1)^d$.
So that each basis vector is scaled by a constant even for odd $d$, for every integer $d\ge1$ and $j\in\Z/d\Z$, we set
\begin{equation}\label{eq:half-period-frame}
  V_{d,j}(\tau, \zeta)
  = \sum_{r \equiv j \pmod d} \ee\!\left(\frac{\tau(r - d/2)^2}{2d} + \left(r - \frac{d}{2}\right)\left(\zeta + \frac{1}{2}\right)\right).
\end{equation}
This change can be described by translation by the half-period $(1-\tau)/2$.

\begin{lemma}\label{lem:frame-comparison}
When $d=nm$, we have
\begin{equation}\label{eq:V-sigma}
  V_{d,j}(\tau, \zeta)
  = \ee\!\left(\frac{d\tau}{8} - \frac{d(\zeta + 1/2)}{2}\right) \sigma_{m,j}\bigl(\tau, \ee(\zeta - \tau/2 + 1/2)\bigr).
\end{equation}
The factor multiplying $\sigma_{m,j}$ on the right-hand side is the $m$-th power of the factor for $m=1$.
Let $o=[0]\in E_\tau$ be the origin; then $V_{d,j}$ ($j\bmod d$) form a basis of global sections of $\cO_{E_\tau}(d[o])$.
\end{lemma}

\begin{proof}
Expanding the exponent in \eqref{eq:half-period-frame} and pulling out the factor independent of $r$ yields \eqref{eq:V-sigma}.
The function $V_{1,0}$ is a nonzero constant multiple of the odd theta function, and by its product representation \cite[Example 1.6, (14)]{CleryGritsenko13} its zeros lie solely at the lattice points and are all simple.
Since the quasi-periodicity factor of $V_{d,j}$ is the $d$-th power of that of $V_{1,0}$, the corresponding line bundle is $\cO_{E_\tau}(d[o])$. That they form a basis follows from \eqref{eq:V-sigma}.
\end{proof}

\subsection{Product matrices}

Let $a,b\ge1$ and $m=a+b$. We expand the product $\sigma_{a,i}\sigma_{b,j}$ in the basis of height $m$.
For $i\bmod na$, $j\bmod nb$, and an integer $k$, set
\begin{equation}\label{eq:product-matrix}
  M_{a,i;b,j}^{m,k}(\tau)
  = \sum_{\substack{u \equiv i \bmod na,\; v \equiv j \bmod nb \\ u + v = k}} q^{(bu - av)^2 / (2nabm)}.
\end{equation}
When $k$ is replaced by $k+nm$, the map $(u,v)\mapsto(u+na,v+nb)$ maps the summation indices bijectively and preserves $bu-av$.
Hence $M_{a,i;b,j}^{m,k}$ is a function of $k\bmod nm$.

\begin{proposition}\label{prop:product-matrix}
The series \eqref{eq:product-matrix} converges absolutely and locally uniformly on $\HH$, and
\begin{equation}\label{eq:sigma-product}
  \sigma_{a,i}(\tau, x)\,\sigma_{b,j}(\tau, x)
  = \sum_{k \bmod nm} M_{a,i;b,j}^{m,k}(\tau)\,\sigma_{m,k}(\tau, x).
\end{equation}
Moreover, $V_{na,i}V_{nb,j}=\sum_{k\bmod nm}M_{a,i;b,j}^{m,k}V_{nm,k}$.
\end{proposition}

\begin{proof}
If we write $v=k-u$, the exponent in \eqref{eq:product-matrix} is $(mu-ak)^2/(2nabm)$, from which convergence follows.
Next, from
\[
  \frac{u^2}{2na} + \frac{v^2}{2nb} = \frac{(u + v)^2}{2nm} + \frac{(bu - av)^2}{2nabm}
\]
it follows that the coefficient of $x^k$ in $\sigma_{a,i}\sigma_{b,j}$ is $q^{k^2/(2nm)}M_{a,i;b,j}^{m,k}$.
Collecting terms according to $k\bmod nm$ yields \eqref{eq:sigma-product}.
Since multiplying the factors in equation~\eqref{eq:V-sigma} for heights $a,b$ gives the factor for height $m$, the same matrix appears in the product of the $V$'s.
\end{proof}

\subsection{Weil matrices and the metaplectic representation}

Let the generators of $\SL_2(\Z)$ be
\[
  S = \begin{pmatrix} 0 & -1 \\ 1 & 0 \end{pmatrix},
  \qquad
  T = \begin{pmatrix} 1 & 1 \\ 0 & 1 \end{pmatrix}.
\]
For $g=\begin{pmatrix}\alpha&\beta\\\gamma&\delta\end{pmatrix}\in\SL_2(\Z)$, we write $J=J(g,\tau)=\gamma\tau+\delta$, $\tau'=g\tau=(\alpha\tau+\beta)/J$, $z'=z/J$, and $q'=\ee(\tau')$.

We compare the transformation matrices $U_d(S),U_d(T)$ (equation~\eqref{eq:intro-weil}) of the column vector $V_d=(V_{d,j})_{j\bmod d}$ with the Weil representation.
Set the quadratic form appearing in the diagonal entries of $U_d(T)$ to be
\[
  \mathfrak q_d(j)=\frac{j^2}{2d}-\frac j2\bmod\Z.
\]
Since replacing $j$ by $j+d$ changes this by the integer $j$, $\mathfrak q_d$ is well-defined on $\Z/d\Z$.
The associated bilinear form is $jj'/d\bmod\Z$ and is nondegenerate.
Hence $U_d(S)$ is the finite Fourier transform multiplied by a constant of absolute value $1$, and is unitary together with $U_d(T)$.
This quadratic module is the discriminant module of the lattice obtained by reversing the sign of the inner product on the root lattice $A_{d-1}$.
Indeed, the $j$-th fundamental weight represents $j\bmod d$ in the discriminant group, and half its square is $-j(d-j)/(2d)=\mathfrak q_d(j)\bmod\Z$ (for $d=1$, the trivial group).

The metaplectic group $\Mp_2(\Z)$ consists of pairs consisting of $g\in\SL_2(\Z)$ and a holomorphic function $\phi$ satisfying $\phi(\tau)^2=J(g,\tau)$.
The product is $(g,\phi)(g',\phi')=(gg',(\phi\circ g')\phi')$.
Let $\widetilde S=(S,\sqrt\tau)$ and $\widetilde T=(T,1)$ be generators. We choose the principal branch of the square root, and $(-\ii\tau)^{1/2}=\ee(-1/8)\sqrt\tau$.
We define the multiplier character $\varepsilon:\Mp_2(\Z)\to\C^\times$ of the Dedekind eta function by $\eta(g\tau)=\varepsilon(g,\phi)\phi(\tau)\eta(\tau)$.
We have $\varepsilon(\widetilde S)=\ee(-1/8)$ and $\varepsilon(\widetilde T)=\ee(1/24)$.

Following \cite[Definition 5.1]{Stromberg13}, we define the Weil representation $\rho_d : \Mp_2(\Z) \to \mathrm{U}(\C[\Z/d\Z])$ of the finite quadratic module $(\Z/d\Z, \mathfrak{q}_d)$ by
\[
  \rho_d(\widetilde{T})_{j,j'} = \delta_{j,j'}\,\ee(\mathfrak{q}_d(j)),
  \qquad
  \rho_d(\widetilde{S})_{j,j'} = s_d \frac{\ee(-jj'/d)}{\sqrt{d}}.
\]
Here $s_d = d^{-1/2} \sum_{j \bmod d} \ee(-\mathfrak{q}_d(j))$ is the Weil index.

\begin{proposition}\label{prop:frame-weil}
For every $d \ge 1$, the following hold.
\begin{enumerate}
  \item $V_d$ satisfies the transformation laws
  \begin{equation}\label{eq:V-transform}
    V_d(\tau + 1, \zeta) = U_d(T)\,V_d(\tau, \zeta),
    \qquad
    V_d(-1/\tau, \zeta/\tau) = (-\ii\tau)^{1/2}\,\ee\!\left(\frac{d\zeta^2}{2\tau}\right) U_d(S)\,V_d(\tau, \zeta).
  \end{equation}
  \item The Weil index is $s_d=\ee((d-1)/8)$. For $\widetilde g=(g,\phi)\in\{\widetilde S,\widetilde T\}$, we have
  \begin{equation}\label{eq:U-rho-compare}
    j_g U_d(g)=\phi(\tau)\,\varepsilon(\widetilde g)^{3d}\rho_d(\widetilde g).
  \end{equation}
  Hence the multiplier representation of $V_d$ is $\varepsilon^{3d}\rho_d$.
\end{enumerate}
\end{proposition}

\begin{proof}
(1) Set $\Theta_a=\sum_{l\equiv a\bmod 4d}q^{l^2/(8d)}\ee(l\zeta/2)$.
Splitting the sum in \eqref{eq:half-period-frame} according to $2r-d\bmod 4d$ gives
\[
  V_{d,j}=\ee(a/4)\bigl(\Theta_a+(-1)^d\Theta_{a+2d}\bigr),\qquad a=2j-d.
\]
We apply the theta transformation law for the even lattice $\langle4d\rangle$ \cite[\S 1, just before Example 1.9]{CleryGritsenko13}.
The phase for $T$ is $\ee(a^2/(8d))$, and for $S$ only the components with $b\equiv d\bmod 2$ survive.
Writing $b=2j'-d$, we have $\ee((a-b)/4-ab/(4d))=\ee(-jj'/d-d/4)$, which yields \eqref{eq:V-transform}.

(2) Since the signature of the lattice $A_{d-1}(-1)$ is $1-d$, Milgram's formula \cite[\S 5, just after Definition 5.1]{Stromberg13} gives $s_d=\ee((d-1)/8)$.
Using $\ee(-1/8-d/4)=s_d\,\varepsilon(\widetilde S)^{3d}$ and $\ee(d/8)=\varepsilon(\widetilde T)^{3d}$ in equation~\eqref{eq:intro-weil} yields \eqref{eq:U-rho-compare}.
\end{proof}

By the finite Fourier inversion formula, $U_d(S)^2=(-1)^d(\delta_{j,-j'})_{j,j'}$.

\subsection{Scalar action on a principal congruence subgroup}

The kernel of $\Mp_2(\Z)\to\SL_2(\Z)$ is generated by $\widetilde S^4$, which acts as a scalar under $\rho_d$.
Hence $g\mapsto[\rho_d(\widetilde g)]$ does not depend on the lift and defines a homomorphism $\SL_2(\Z)\to\operatorname{PGL}_d(\C)$.
By equation~\eqref{eq:U-rho-compare}, the images of $S,T$ are $[U_d(S)],[U_d(T)]$. We call this action the projective action of $U_d$.
Since $\mathfrak q_d(j)=j^2\mathfrak q_d(1)$, the least common multiple of the denominators of its values is the order of $(1-d)/(2d)\bmod\Z$, that is, $L(d)$ from Theorem~\ref{thm:main-jacobi}~(4).

\begin{proposition}\label{prop:congruence-level}
For positive integers $N,d,d_1,d_2,d_3$, the following hold.
\begin{enumerate}
  \item The projective action of $U_d$ is trivial on $\Gamma(N)$ if and only if $L(d)\mid N$.
  \item The projective action of $U_{d_1}\otimes U_{d_2}\otimes\overline{U_{d_3}}$ is trivial on $\Gamma(N)$ if and only if $\lcm(L(d_1),L(d_2),L(d_3))\mid N$. When the $3$rd factor is omitted, $L(d_3)$ is omitted as well.
\end{enumerate}
\end{proposition}

\begin{proof}
(1) We use equation~\eqref{eq:U-rho-compare}.
If $L(d)\mid N$, then $\rho_d$ is a scalar matrix on any lift of each element of $\Gamma(N)$ \cite[Lemma 5.5]{Stromberg13}.
Conversely, when we compare the diagonal entries of $T^N\in\Gamma(N)$ at $j=1$ and $j=0$, their ratio $\ee(N\mathfrak q_d(1))$ equals $1$, so $L(d)\mid N$.

(2) The eigenvalues of a tensor product of unitary matrices are all products of the eigenvalues of the individual factors.
By varying the eigenvalue of one factor at a time, we see that the tensor product is a scalar if and only if each factor is a scalar. Hence it suffices to apply (1) to each factor.
\end{proof}

\section{Formal neighborhoods of elliptic curves and lifts of theta functions}\label{sec:germs}

\subsection{Formal neighborhoods and the pole order filtration}\label{subsec:formal-neighborhood}

For a formal complex space $X$, let $\cI_X$ be the ideal sheaf of its reduction, and for $m\ge0$ write $X_m$ for the complex analytic space $(|X|,\cO_X/\cI_X^{m+1})$ (see \cite[\S 1]{Bingener78}).
In what follows, let $X$ be a smooth formal complex surface such that $X_0$ is a smooth curve.
Each point of $X_0$ has an open neighborhood $U\subset X_0$ on which there is an isomorphism
$X|_U\simeq(U,\cO_U[[v]])$ inducing the identity on $U$ (see \cite[\S 1.2]{Thom20}).
The curve $X_0$ is an effective Cartier divisor, and we write $N_{X_0/X}=(\cI_X/\cI_X^2)^\vee$ for its normal bundle.
We write $K_X$ for the canonical bundle of $X$.

Let $E$ be a complex elliptic curve and let $N$ be a holomorphic line bundle of degree $n>0$ on $E$.

\begin{definition}\label{def:germ}
A \emph{formal neighborhood of an anticanonical divisor} with prescribed $(E,N)$ is a triple $\mathfrak X=(X,i,\varphi)$ consisting of a smooth formal complex surface $X$,
an isomorphism $i:E\xrightarrow{\sim}X_0$ of complex analytic spaces, and an isomorphism
$\varphi:i^*N_{X_0/X}\xrightarrow{\sim}N$ of holomorphic line bundles on $E$,
subject to the condition $K_X(X_0)\simeq\cO_X$.

For an isomorphism $\Psi:X\xrightarrow{\sim}X'$ of formal surfaces, we write the induced isomorphisms of the reduced curves and of the normal bundles as
$\Psi_0:X_0\xrightarrow{\sim}X'_0$ and $N(\Psi):N_{X_0/X}\xrightarrow{\sim}\Psi_0^*N_{X'_0/X'}$, respectively.
An isomorphism from a formal neighborhood $\mathfrak X$ to a formal neighborhood $\mathfrak X'=(X',i',\varphi')$ with the same prescribed pair $(E,N)$ is an isomorphism $\Psi$ satisfying $\Psi_0\circ i=i'$ and $\varphi'\circ i^*N(\Psi)=\varphi$.
\end{definition}

Let $j:E\hookrightarrow Z$ be a closed embedding into a complex analytic surface, and suppose that $Z$ is smooth along $j(E)$ and that $K_Z(j(E))$ is trivial in a neighborhood of this curve.
Let $\nu:N_{E/Z}\xrightarrow{\sim}N$ be an isomorphism of holomorphic line bundles on $E$.
Let $\mathcal J$ be the ideal sheaf of $j(E)$ and $k:|j(E)|\hookrightarrow|Z|$ the inclusion of the underlying spaces, and set
$X=\widehat Z_{j(E)}=(|j(E)|,\varprojlim_m k^{-1}(\cO_Z/\mathcal J^{m+1}))$.
The map $j$ induces an isomorphism $i:E\xrightarrow{\sim}X_0$. Since completion preserves the $1$st infinitesimal neighborhood, there is a canonical isomorphism $\kappa:i^*N_{X_0/X}\xrightarrow{\sim}N_{E/Z}$.
A trivialization of $K_Z(j(E))$ induces a trivialization of $K_X(X_0)$.

\begin{definition}\label{def:formal-completion}
The \emph{formal completion} of $(Z,j,\nu)$ is the formal neighborhood $(X,i,\nu\circ\kappa)$ with prescribed $(E,N)$.
\end{definition}

Let $\mathfrak X=(X,i,\varphi)$ be any formal neighborhood as in Definition~\ref{def:germ}, and write $\cI=\cI_X$.
Since for $j>0$ the line bundle $i^*(\cI^j/\cI^{j+1})\simeq N^{-j}$ has no nonzero global sections, all global holomorphic functions on each $X_m$ are constant, and $H^0(X,\cO_X)=\C$.
Thus $i^*\circ\Res_{X_0}:H^0(X,K_X(X_0))\xrightarrow{\sim} H^0(E,K_E)$ is an isomorphism. We write $\Omega_\eta$ for the log $2$-form corresponding under this map to a nonzero holomorphic differential $\eta$.

For $m\in\Z$, set $S_m=H^0(E,N^m)$, and call the degree in the section ring $S=\bigoplus_{m\ge0}S_m$ the height. We have $S_0=\C$, and $S_m=0$ for $m<0$. We write $W(E,N)=\prod_{m>0}S_m^\vee$ for the dual of the positive-degree part of $S$.
For $M\ge0$, set $S_{\le M}=\bigoplus_{j=0}^M S_j$, $\cI^{-M}=\cO_X(MX_0)$, and $\mathcal L_M=\cI^{-M}|_{X_M}=\cI^{-M}/\cI$.
The space $\widehat{\mathcal A}_M=H^0(X,\cI^{-M})$ consists of formal meromorphic functions of pole order at most $M$. Set $V_M=H^0(X_M,\mathcal L_M)$ and define the restriction map and the leading-coefficient map by
\[
 \widehat{\mathcal A}_M\xrightarrow{\rho_M} V_M\xrightarrow{\ell_M} S_M,\qquad
 \rho_M(F)=F|_{X_M},\quad \ell_M(A)=\varphi^{\otimes M}\bigl(i^*(A|_{X_0})\bigr).
\]
Here we have used $\mathcal L_M|_{X_0}\simeq N_{X_0/X}^{\otimes M}$.
A \emph{lift} of $f\in S_M$ is an element $F\in\widehat{\mathcal A}_M$ such that $\ell_M(\rho_M F)=f$.

\begin{lemma}\label{lem:jets-dual}
The map $\rho_M$ is injective, and $V_0=\C$. For $M>0$, the sequence $0\to V_{M-1}\to V_M\xrightarrow{\ell_M} S_M\to0$ with the map induced by $\cI^{1-M}\subset\cI^{-M}$ is exact.
Moreover, $\Omega_\eta$ gives the following dualities.
\[
 H^1(X_M,\cO_{X_M})^\vee\simeq V_M,\qquad
 H^1(X_M,\cI/\cI^{M+1})^\vee\simeq V_M/\C .
\]
\end{lemma}

\begin{proof}
Since $H^0(X,\cI)=0$, the map $\rho_M$ is injective. By the adjunction formula for $X_M=(M+1)X_0$ and the form $\Omega_\eta$,
we have $\omega_{X_M}\simeq K_X((M+1)X_0)|_{X_M}\simeq\mathcal L_M$, so Serre duality \cite[Théorème 2]{RamisRuget70} gives the first isomorphism.
Since all global holomorphic functions on each $X_j$ are constant, the map $H^1(X_M,\cO_{X_M})\to H^1(X_{M-1},\cO_{X_{M-1}})$ is surjective with kernel $H^1(E,N^{-M})$. Dualizing gives the exactness of the above sequence. Similarly, $\cO_{X_M}\to\cO_{X_0}$ gives the second isomorphism.
\end{proof}

The map $\rho_0$ is an isomorphism, and for $j>0$ we have $\ker(\ell_j\rho_j)=\widehat{\mathcal A}_{j-1}$. Thus by Lemma~\ref{lem:jets-dual} and induction, $\rho_M$ is an isomorphism if and only if for every $j$ with $1\le j\le M$ every section in $S_j$ lifts.

\subsection{Deck transformations on the cylinder and classification of formal neighborhoods}

Let $(E',N')$ also be a pair consisting of a complex elliptic curve and a holomorphic line bundle of degree $n$ on it, and write $S'_m$ for $H^0(E',(N')^m)$.
An \emph{isomorphism of pairs} from $(E,N)$ to $(E',N')$ consists of an isomorphism $f:E\xrightarrow{\sim}E'$ of complex curves and an isomorphism $\lambda_N:N\xrightarrow{\sim}f^*N'$ of holomorphic line bundles.
For an isomorphism of pairs $u=(f,\lambda_N)$, we write the pullback of sections and the induced map on the duals of the positive-degree parts as
\[
 T_{u,m}:S'_m\to S_m,\quad s\mapsto(\lambda_N^{\otimes m})^{-1}f^*s,\qquad
 T_u^\vee=\prod_{m>0}T_{u,m}^\vee:W(E,N)\to W(E',N').
\]
Set $T_u=\bigoplus_{m\ge0}T_{u,m}$ and $T_{u,\le M}=\bigoplus_{j=0}^M T_{u,j}$.
Let $\mathfrak X=(X,i,\varphi)$ and $\mathfrak X'=(X',i',\varphi')$ be formal neighborhoods with prescribed pairs $(E,N)$ and $(E',N')$, respectively.
Set $u_*\mathfrak X=(X,i\circ f^{-1},(f^{-1})^*(\lambda_N\circ\varphi))$.
We call an isomorphism $\Psi:u_*\mathfrak X\xrightarrow{\sim}\mathfrak X'$ an \emph{extension} of $u$. That is, $\Psi:X\xrightarrow{\sim}X'$ satisfies
$\Psi_0\circ i=i'\circ f$ and $(f^*\varphi')\circ i^*N(\Psi)=\lambda_N\circ\varphi$.
Writing $\Psi_M:X_M\xrightarrow{\sim}X'_M$ for the restriction of $\Psi$ to $X_M$, we have
$\rho_M\Psi^*=\Psi_M^*\rho'_M$ and $\ell_M\Psi_M^*=T_{u,M}\ell'_M$.

For $\tau\in\HH$, we call the pair $(E_\tau,N_\tau)$ consisting of the elliptic curve and line bundle of Section~\ref{sec:theta-weil} the \emph{standard pair}.
A \emph{period presentation} $\delta=(\tau;\psi,\lambda_N)$ of $(E,N)$ consists of $\tau\in\HH$ and an isomorphism of pairs $(\psi,\lambda_N):(E,N)\xrightarrow{\sim}(E_\tau,N_\tau)$.
In $T_\delta$ and $\delta_*$ and in compositions and inverses of maps, $\delta$ stands for the isomorphism of pairs $(\psi,\lambda_N)$.
The existence of a period presentation follows from uniformization and the surjectivity of the map $E_\tau\to\Pic^0(E_\tau)$, $a\mapsto t_a^*N_\tau\otimes N_\tau^{-1}$, defined by translation $t_a$.
We write $S_m(\tau)=H^0(E_\tau,N_\tau^m)$, $S_{\le M}(\tau)=\bigoplus_{j=0}^M S_j(\tau)$, and $W_\tau=W(E_\tau,N_\tau)$.
For a period presentation $\delta$, set $\sigma^\delta_{m,j}=T_{\delta,m}\sigma_{m,j}(\tau)$, $\eta_\delta=\psi^*\mathrm d\zeta$, and $\omega_\delta=2\pi\ii\eta_\delta$.

Let $\mathfrak X=(X,i,\varphi)$ be a formal neighborhood with prescribed pair $(E_\tau,N_\tau)$, and set $\omega=2\pi\ii\,\mathrm d\zeta$.
Let $x=\ee(\zeta)$ and $q=\ee(\tau)$. We write the pullback of $X$ along the covering $\pi:\C^\times\to E_\tau$, $x\mapsto[\zeta]$, as
$\widetilde X=(\C^\times,(i\circ\pi)^{-1}\cO_X)$.
The fiber coordinate on $\pi^*N_\tau$ is a nowhere vanishing holomorphic section of the dual bundle. We write $\bar v$ for its image under $\pi^*(\varphi^\vee)$.
We call formal coordinates $(x,v)$ lifting $x,\bar v$ to $\cO_{\widetilde X}$ and $(i\circ\pi)^{-1}\cI$, respectively, \emph{adapted coordinates} if the pullback of $\Omega_\omega$ is $\mathrm d\log v\wedge\mathrm d\log x$.

\begin{lemma}\label{prop:adapted-marking}
Adapted coordinates exist on the cylinder.
\end{lemma}
\begin{proof}
The successive obstructions to lifting $x,\bar v$ lie in $H^1(\C^\times,\cO_{\C^\times})$ and vanish since the cylinder is Stein.
Write $x,v_0$ for the resulting coordinates. Since $\Omega_\omega$ is $1+\sum_{j>0}u_j(x)v_0^j$ times $\mathrm d\log v_0\wedge\mathrm d\log x$, it suffices to set $v=v_0\exp(\sum_{j>0}u_j(x)v_0^j/j)$.
\end{proof}

Choose adapted coordinates and write the ring of global functions on $\widetilde X$ as $\widehat R=\cO(\C^\times)[[v]]$.
We write $g$ for the pullback on $\widetilde X$ by the deck transformation corresponding to $\zeta\mapsto\zeta+\tau$, and $g_0$ for the pullback on the normal bundle. By the definitions of adapted coordinates and $N_\tau$,
\[
 g_0(x)=qx,\qquad g_0(v)=q^{-n/2}x^{-n}v,\qquad
 g(x)=g_0(x)+O(v),\quad g(v)=g_0(v)+O(v^2).
\]
Set $L=v\partial_v$. The Poisson bracket on $\widehat R[v^{-1}]$ corresponding to $\Omega_\omega$ is $\{f_1,f_2\}=(Lf_1)x\partial_x f_2-(x\partial_x f_1)Lf_2$.
For $A\in v\widehat R$ and $B\in v^2\widehat R$, we define the substitution $F(x,v)\mapsto F(x+A,v+B)$ on $\widehat R[v^{-1}]$ by $\sum_j f_j(x)v^j\mapsto\sum_j\sum_{k\ge0}f_j^{(k)}(x)A^k(v+B)^j/k!$.
Among these substitutions, those preserving the Poisson bracket form a group $\mathcal G_+$, and $gg_0^{-1}\in\mathcal G_+$. For $H\in v\widehat R$, the operator $\ad_H=\{H,-\}$ raises the degree in $v$, so $E_H=\exp(\ad_H)\in\mathcal G_+$ is well defined.

We call the degree in $v$ the normal degree. For $h=(h_m)_{m>0}\in W_\tau$, $m>0$, and $j\in\Z$, set $h_{m,j}=h_m(\sigma_{m,j\bmod nm}(\tau))$.
We call $j/m$ the slope of the monomial $x^{-j}v^m$, and for $s\in\Q$ define the Hamiltonian $H_s(h)$ by
\begin{equation}\label{eq:intro-germ-wall}
  H_s(h)=\sum_{\substack{m\ge1,\,j\in\Z\\j/m=s}} h_{m,j}\,q^{-j^2/(2nm)}x^{-j}v^m.
\end{equation}
Since $g_0$ sends $j$ to $j+nm$, we have $g_0H_s(h)=H_{s+n}(h)$.
With an upper bound on the degree in $v$, only finitely many slopes occur in a bounded interval. For $\mu\in\R$, arranging the factors from left to right in increasing order of slope, set
\begin{equation}\label{eq:ordered-product}
 g_{\mu,h}=\left(\prod_{\mu<s\le\mu+n}^{\nearrow} E_{H_s(h)}\right)g_0.
\end{equation}

We write $\CT$ for the coefficient of $x^0v^0$ on $\widehat R[v^{-1}]$.
For $m>0$, set $\mathcal B_m=\cO(\C^\times)v^m$.

\begin{lemma}[Cokernel of the difference operator]\label{lem:diff}
If we define $\pi_m:\mathcal B_m\to S_m(\tau)^\vee$ by $\pi_m(b)(f)=\CT(bfv^{-m})$, then the following sequence is exact.
\[
 0\longrightarrow\mathcal B_m\xrightarrow{1-g_0}\mathcal B_m\xrightarrow{\pi_m}S_m(\tau)^\vee\longrightarrow0.
\]
Let $d=nm$, and for $j\in\Z$ set $u_j=q^{-j^2/(2d)}x^{-j}v^m$. Then $\pi_m(u_j)$ is the basis vector dual to $\sigma_{m,j\bmod d}(\tau)$.
\end{lemma}

\begin{proof}
Since the cylinder is Stein and the group of deck transformations is infinite cyclic, the Cartan--Leray spectral sequence identifies the kernel and cokernel of $1-g_0$
with $H^0(E_\tau,N_\tau^{-m})=0$ and $H^1(E_\tau,N_\tau^{-m})$, respectively. By Serre duality, the cokernel has dimension $\dim S_m(\tau)$.
For $f\in S_m(\tau)$, we have $g_0(fv^{-m})=fv^{-m}$, and $g_0$ preserves the constant term, so $\pi_m$ factors through the cokernel.
By equation~\eqref{eq:tate-theta}, we have $\pi_m(u_j)(\sigma_{m,i}(\tau))=\delta_{j\bmod d,i}$, so the map from the cokernel to $S_m(\tau)^\vee$ is an isomorphism.
\end{proof}

\begin{theorem}[Normal form of the deck transformation]\label{thm:normal-form}
Let $g\in\mathcal G_+g_0$ and $\mu\in\R$.
There is a unique pair $(\gamma_\mu,h)\in\mathcal G_+\times W_\tau$ satisfying $g=\gamma_\mu g_{\mu,h}\gamma_\mu^{-1}$.
For fixed $\mu$, the coefficients of $\gamma_\mu(x),\gamma_\mu(v)$ and the $h_{m,j}$ depend continuously on the coefficients of $g(x),g(v)$ in the topology of locally uniform convergence. If $\tau$ and $g$ depend holomorphically on parameters, then these coefficients also depend holomorphically on the same parameters.
\end{theorem}

\begin{proof}
Set $\Phi=gg_0^{-1}$. Since $\Phi-1$ raises the degree in $v$, the series $\Phi^t=\sum_{k\ge0}\binom tk(\Phi-1)^k$ is a polynomial in $t$ in each degree.
It preserves multiplication and the bracket for nonnegative integers $t$, hence for all $t$, so $\log\Phi$ is a Poisson derivation.
Write $p_m x\partial_x+l_mL$ for the component of $\log\Phi$ that raises the degree in $v$ by $m>0$. Since $x\partial_x p_m+Ll_m=0$, this component equals $\ad_{p_m/m}$.

Write $g^{<m}$ for the result of omitting the terms of degree at least $m$ in $v$ from each $H_s$ in equation~\eqref{eq:ordered-product}.
Suppose that after conjugation $g$ agrees with $g^{<m}$ through degree $m-1$. Then the degree-$m$ component of $\log(g(g^{<m})^{-1})$ can be written as $\ad_R$ for some $R\in\mathcal B_m$.
For $K\in\mathcal B_m$, replacing $g$ by $E_K g E_{-K}$ changes $R$ by $(1-g_0)K$. On the other hand, the degree-$m$ correction to the ordered product is the sum of the corrections to the individual factors. We therefore represent the class of $R$ in the cokernel as a linear combination of the $u_j$ satisfying $\mu<j/m\le\mu+n$ (see \cite[\S 2.6]{vanDerPutReversat07}). That is, we solve for $K$ and $h_m$ in
\[
 R+(1-g_0)K=\sum_{\mu<j/m\le\mu+n}h_{m,j}u_j.
\]
Applying $\pi_m$ to both sides gives $h_m=\pi_m(R)$ by Lemma~\ref{lem:diff}. Exactness also determines $K$ uniquely.
Writing $K_m$ for the $K$ at each step, we have $\gamma_\mu^{-1}=\cdots E_{K_2}E_{K_1}$. Every element of $\mathcal G_+$ admits a unique factorization of this form by successively determining the rightmost factor from the lowest-degree term of the logarithm.

For continuity and holomorphic dependence, it suffices to prove these properties for the inverse of $1-g_0$ on its image. Set $d=nm$, $b=\sum_j b_j x^{-j}v^m\in\ker\pi_m$, and $\tilde b_j=q^{j^2/(2d)}b_j$.
Since $g_0u_j=u_{j+d}$, the solution of $(1-g_0)\sum_j k_ju_j=b$ is
$k_j=\sum_{\ell\ge0}\tilde b_{j-\ell d}=-\sum_{\ell>0}\tilde b_{j+\ell d}$.
Using the sum on the left for $j<0$ and the one on the right for $j\ge0$, we see that on returning to Laurent coefficients, the coefficient of $b_r$ has absolute value $|q|^{(r^2-j^2)/(2d)}\le1$.
For every closed annulus $K\subset\C^\times$, Cauchy estimates for $b$ on the two boundary circles of an annulus containing $K$ in its interior give uniform convergence on $K$.
\end{proof}

For $h\in W_\tau$ and $\mu<\mu'$, we define the wall-crossing automorphism by
$\theta_{\mu',\mu}(h)=(\prod_{\mu<s\le\mu'}^{\nearrow} E_{H_s(h)})^{-1}$.
Set $\theta_{\mu,\mu'}(h)=\theta_{\mu',\mu}(h)^{-1}$ and $\theta_{\mu,\mu}(h)=1$.
The composition law $\theta_{t,s}(h)\theta_{s,r}(h)=\theta_{t,r}(h)$ and the identity $g_0H_s(h)=H_{s+n}(h)$ give
$\theta_{\mu+n,\mu}(h)=g_0g_{\mu,h}^{-1}$ and
$g_{\mu',h}=\theta_{\mu',\mu}(h)g_{\mu,h}\theta_{\mu',\mu}(h)^{-1}$.

For $\mu\in\R$ and $h\in W_\tau$, we define the formal neighborhood $\mathfrak U_{\mu,h}=(U,i_U,\varphi_U)$ with prescribed pair $(E_\tau,N_\tau)$ by
$U=(|E_\tau|,(\pi_*(\cO_{\C^\times}[[v]]))^{g_{\mu,h}})$.
Restriction along local sections of $\pi$ gives local isomorphisms of the invariant subsheaf with $\cO_{E_\tau}[[v]]$.
Restriction to $v=0$ induces $i_U:E_\tau\xrightarrow{\sim}U_0$, and $g_{\mu,h}(v)\equiv g_0(v)\bmod v^2$ induces $\varphi_U:i_U^*N_{U_0/U}\xrightarrow{\sim}N_\tau$.
The invariant log form $\mathrm d\log v\wedge\mathrm d\log x$ trivializes $K_U(U_0)$.

\begin{corollary}[Classification of formal neighborhoods]\label{prop:ordered-product}
For each formal neighborhood $\mathfrak X$ with prescribed pair $(E_\tau,N_\tau)$ and each $\mu\in\R$, there is a unique pair consisting of an element $h\in W_\tau$ and an isomorphism $\mathfrak X\xrightarrow{\sim}\mathfrak U_{\mu,h}$.
This $h$ is independent of $\mu$, and the map $w_\tau:\mathfrak X\mapsto h$ induces a bijection between the set of isomorphism classes of formal neighborhoods and $W_\tau$.
\end{corollary}

\begin{proof}
Let $g$ be the pullback by the deck transformation in adapted coordinates on $\mathfrak X$.
The pullback by an isomorphism $\mathfrak X\xrightarrow{\sim}\mathfrak U_{\mu,h}$ gives, on the cylinder,
an element $\gamma\in\mathcal G_+$ satisfying $g\gamma=\gamma g_{\mu,h}$. Indeed, the isomorphism preserves the identifications of the boundary and the normal bundle as well as $\Omega_\omega$.
Conversely, such a $\gamma$ maps the invariant subsheaves isomorphically to one another and induces the identity on the reduced curve and on the normal bundle.
Thus Theorem~\ref{thm:normal-form} uniquely determines $h$ and the isomorphism. The wall-crossing conjugacy formula gives $\mathfrak U_{\mu',h}\simeq\mathfrak U_{\mu,h}$, so $h$ is independent of $\mu$.
\end{proof}

For a formal neighborhood $\mathfrak X$ with the prescribed standard pair and $\mu\in\R$, we call adapted coordinates in which the pullback by the deck transformation is $g_{\mu,w_\tau(\mathfrak X)}$ \emph{$\mu$-canonical coordinates}. They are uniquely determined by the isomorphism in Corollary~\ref{prop:ordered-product}.
Writing $F_\mu$ for the expansion of $F\in\widehat{\mathcal A}_M$ in these coordinates, we have $F_{\mu'}=\theta_{\mu',\mu}(w_\tau(\mathfrak X))F_\mu$.

For a formal neighborhood $\mathfrak X$ with prescribed pair $(E,N)$ and a period presentation $\delta$, we define the \emph{wall coordinates} of $\mathfrak X$ by
$h^\delta(\mathfrak X)=(T_\delta^\vee)^{-1}w_\tau(\delta_*\mathfrak X)\in W(E,N)$ and let its \emph{wall coefficients} be $h^\delta_{m,j}(\mathfrak X)=h^\delta_m(\mathfrak X)(\sigma^\delta_{m,j})$.
Since $\delta_*$ is invertible, $h^\delta$ also induces a bijection between the set of isomorphism classes and $W(E,N)$. An extension of an isomorphism of pairs is unique if it exists.

\begin{lemma}[Holomorphic dependence of the wall coefficients]\label{lem:wall-holomorphic}
Let $Z\to B$ be a family of surfaces over a complex manifold $B$, and let $E\subset Z$ be a relative effective Cartier divisor. Suppose that $E\to B$ is a smooth proper family of elliptic curves and that $Z\to B$ is smooth along $E$. Suppose that $K_{Z/B}(E)$ is trivial in a neighborhood of $E$.
For each $b\in B$, let $j_b:E_b\hookrightarrow Z_b$ be the inclusion and assume that $\deg N_{E_b/Z_b}=n>0$. Let $\mathfrak X_b$ be the formal completion of $(Z_b,j_b,\id_{N_{E_b/Z_b}})$.
If a period presentation $\delta_b$ of $(E_b,N_{E_b/Z_b})$ depends holomorphically on $b$, then each wall coefficient $b\mapsto h^{\delta_b}_{m,j}(\mathfrak X_b)$ is holomorphic.
\end{lemma}

\begin{proof}
We may assume that $B$ is a polydisk. We normalize the residue of a relative log $2$-form to $\omega_{\delta_b}$.
Since $B\times\C^\times$ is Stein, we can choose adapted coordinates on $\delta_{b*}\mathfrak X_b$ depending holomorphically on $b$ as in the proof of Lemma~\ref{prop:adapted-marking}. The conclusion now follows from Theorem~\ref{thm:normal-form}.
\end{proof}

\subsection{Differentials of wall coordinates and canonical lifts}

Let $\mathfrak X$ be a formal neighborhood with prescribed pair $(E_\tau,N_\tau)$, and set $h_\tau=w_\tau(\mathfrak X)$. Write $g$ for the pullback by the deck transformation in adapted coordinates.
Let $\mu\in\R$ and $\xi\in v\widehat R$. For $t\in\C$, write $g_{\mu,h_\xi(t)}$ for the normal form of $E_{t\xi}g$.
By Theorem~\ref{thm:normal-form}, each component $h_{\xi,j}:\C\to S_j(\tau)^\vee$ of $h_\xi:\C\to W_\tau$ is holomorphic, and $h_\xi(0)=h_\tau$.
For $j>0$, set $\dot h_j(\xi)=\left.\frac{\mathrm d}{\mathrm dt}\right|_{t=0}h_{\xi,j}(t)$.

Let $M\ge0$. Using the same covering as in Lemma~\ref{lem:diff}, we have $V_M\simeq(v^{-M}\widehat R/v\widehat R)^g$, and
$H^1(X_M,\cI/\cI^{M+1})$ is isomorphic to the cokernel of $1-g$ on $v\widehat R/v^{M+1}\widehat R$. We write $[\xi]$ for the class of $\xi$ in this cokernel. Changing the representative of $f\in V_M$ leaves $\CT(f)$ and $\CT(\xi f)$ unchanged.

\begin{theorem}[Splitting of the pole order filtration]\label{thm:canonical-lifts}
The map $[\xi]\mapsto(\dot h_j(\xi))_{j=1}^M$ defines a linear isomorphism $H^1(X_M,\cI/\cI^{M+1})\xrightarrow{\sim}\bigoplus_{j=1}^M S_j(\tau)^\vee$.
Moreover, there is a unique linear isomorphism $p^{\mathrm{wall}}_{\le M}=(p^{\mathrm{wall}}_j)_{j=0}^M:V_M\xrightarrow{\sim}S_{\le M}(\tau)$ satisfying the following identities for every $f\in V_M$ and $\xi\in v\widehat R$.
\begin{equation}\label{eq:wall-variation}
 p^{\mathrm{wall}}_0(f)=\CT(f),\qquad \sum_{j=1}^M\langle\dot h_j(\xi),p^{\mathrm{wall}}_j(f)\rangle=\CT(\xi f).
\end{equation}
This splitting is independent of the adapted coordinates and satisfies, for $0\le j\le M$,
$p^{\mathrm{wall}}_{\le M}|_{V_j}=p^{\mathrm{wall}}_{\le j}$ and $p^{\mathrm{wall}}_j|_{V_j}=\ell_j$.
\end{theorem}

\begin{proof}
For $\xi,\xi'\in v\widehat R$, each coefficient of the normal form of $E_{t\xi+t'\xi'}g$ is holomorphic in $t,t'$, so $\dot h_j$ is linear. For $\chi\in v\widehat R$, the map $E_{t\chi}g E_{-t\chi}$ agrees with $E_{t(1-g)\chi}g$ to first order in $t$, so $\dot h_j((1-g)\chi)=0$.
Let $j\ge1$, and write $\xi_j$ for the term of normal degree $j$ in $\xi\in v^j\widehat R$. By the proof of Theorem~\ref{thm:normal-form}, we have $\dot h_i(\xi)=0$ for $i<j$, and $\dot h_j(\xi)=\pi_j(\xi_j)$.
Thus the differential through height $M$ depends only on $[\xi]$. Since each $\pi_j$ is surjective, we can prescribe arbitrary values successively starting at height $1$, and the dimensions of the two sides agree by Lemma~\ref{lem:jets-dual}.

Let $e\in H^1(X_M,\cO_{X_M})$ be the class of the cocycle sending the generator of the deck transformation group to $1$, and normalize the Serre duality trace associated with $\eta=\mathrm d\zeta$ by $\langle e,1\rangle=1$.
Since $\CT$ annihilates Poisson brackets, it is invariant under $\mathcal G_+$, and it is also invariant under $g_0$. Thus it annihilates the image of $1-g$ and agrees with this trace on the one-dimensional space $H^1(X_M,\mathcal L_M)$.
Hence $\langle e,f\rangle=\CT(f)$ and $\langle[\xi],f\bmod\C\rangle=\CT(\xi f)$.
The latter duality and the isomorphism $[\xi]\mapsto(\dot h_j(\xi))_{j=1}^M$ uniquely determine the components of positive height, which together with the constant term give the desired isomorphism.
Let $f\in V_j$. For $\xi\in v^{j+1}\widehat R$ we have $\CT(\xi f)=0$, so the components above height $j$ vanish. If $j>0$ and $\xi\in\mathcal B_j$, then $\CT(\xi f)=\langle\pi_j(\xi),\ell_j(f)\rangle$ gives $p^{\mathrm{wall}}_j(f)=\ell_j(f)$.
Compatibility with restriction follows from uniqueness. A change of adapted coordinates conjugates $g$ and $E_{t\xi}g$ by the same element and preserves the constant term, so the splitting is unchanged.
\end{proof}

\begin{proposition}[Formula for the splitting in canonical coordinates]\label{lem:wall-variation}
Let $f\in V_M$, and for each $\mu\in\R$ write the expansion of $f$ in $\mu$-canonical coordinates as
\[
 f_\mu=\sum_{k=0}^M\sum_{a\in\Z} f_{k,a}(\mu)\,x^av^{-k}\ \in v^{-M}\widehat R/v\widehat R.
\]
Then the following formula holds for $1\le k\le M$.
\begin{equation}\label{eq:canonical-lift-cond}
  p^{\mathrm{wall}}_k(f)=\sum_{a\bmod nk}q^{-a^2/(2nk)}f_{k,a}(a/k)\,\sigma_{k,a}(\tau).
\end{equation}
\end{proposition}
\begin{proof}
Since $g_{\mu,h_\tau}f_\mu=f_\mu$, we have $f_{\mu+n}=\theta_{\mu+n,\mu}(h_\tau)f_\mu=g_0f_\mu$.
Hence $f_{k,a+nk}(\mu+n)=q^{a+nk/2}f_{k,a}(\mu)$, so each term in equation~\eqref{eq:canonical-lift-cond} is independent of the representative of $a\bmod nk$.

Let $1\le k\le M$, $a\in\Z$, and $\mu=a/k$. Let $\varepsilon\in W_\tau$ have the basis vector dual to $\sigma_{k,a\bmod nk}(\tau)$ as its component of height $k$ and zero in all other components.
In the ordered product for $g_{\mu,h_\tau}$, only the factor of slope $\mu+n$ varies in the direction $\varepsilon$. Terms of the same slope Poisson commute, and $H_{\mu+n}(\varepsilon)=g_0H_\mu(\varepsilon)$, so $g_{\mu,h_\tau+t\varepsilon}=g_{\mu,h_\tau}E_{tH_\mu(\varepsilon)}$.
Setting $g=g_{\mu,h_\tau}$ and $\xi=g(H_\mu(\varepsilon))$, we obtain $\dot h_j(\xi)=\varepsilon_j$ from $E_{t\xi}g=g_{\mu,h_\tau+t\varepsilon}$. Equation~\eqref{eq:wall-variation} and $gf_\mu=f_\mu$ give $\langle\varepsilon_k,p^{\mathrm{wall}}_k(f)\rangle=\CT(\xi f_\mu)=\CT(H_\mu(\varepsilon)f_\mu)$.
Since $H_\mu(\varepsilon)=q^{-a^2/(2nk)}x^{-a}v^k$, this constant term equals $q^{-a^2/(2nk)}f_{k,a}(a/k)$.
\end{proof}

For a formal neighborhood $\mathfrak X$ with a general prescribed pair $(E,N)$ and a period presentation $\delta$, we define the splitting by
\[
 p^{\mathrm{wall}}_{\le M}(\mathfrak X;\delta)
 =T_{\delta,\le M}\circ p^{\mathrm{wall}}_{\le M}(\delta_*\mathfrak X):V_M\longrightarrow S_{\le M}.
\]
Let $\mathfrak X'$ be a formal neighborhood with prescribed pair $(E',N')$, and let $\delta'$ be a period presentation of $(E',N')$. If an isomorphism of pairs $u:(E,N)\to(E',N')$ satisfies $\delta=\delta'\circ u$, then for every extension $\Psi:u_*\mathfrak X\xrightarrow{\sim}\mathfrak X'$ we have
\begin{equation}\label{eq:wall-pullback}
  h^{\delta'}(\mathfrak X')=T_u^\vee h^\delta(\mathfrak X),
  \qquad
  p^{\mathrm{wall}}_{\le M}(\mathfrak X;\delta)
  \Psi_M^*
  =T_{u,\le M}p^{\mathrm{wall}}_{\le M}(\mathfrak X';\delta').
\end{equation}
Indeed, pulling back adapted coordinates by $\Psi$ gives the same expression for the deck transformation, and $T_\delta=T_uT_{\delta'}$.

In what follows we write $p^{\mathrm{wall}}_{\le j}=p^{\mathrm{wall}}_{\le j}(\mathfrak X;\delta)$.
When $\rho_j$ is an isomorphism, set $L^{\mathrm{wall}}_j=(p^{\mathrm{wall}}_{\le j}\rho_j)^{-1}:S_{\le j}\to\widehat{\mathcal A}_j$.
Among the lifts $F$ of $\sigma\in S_j$, only $L^{\mathrm{wall}}_j(\sigma)$ satisfies $p^{\mathrm{wall}}_k(\rho_j F)=0$ for $0\le k<j$. We call it the \emph{canonical lift} of $\sigma$.
Let $a,b\ge0$, and assume that $\rho_{a+b}$ is an isomorphism. Then $\rho_a,\rho_b$ are also isomorphisms, so we define the product $\alpha_{a,b}:S_{\le a}\otimes S_{\le b}\to S_{\le a+b}$ by
\begin{equation}\label{eq:lifted-multiplication}
 \alpha_{a,b}(\sigma\otimes\sigma')=p^{\mathrm{wall}}_{\le a+b}\rho_{a+b}
 \bigl(L^{\mathrm{wall}}_a(\sigma)L^{\mathrm{wall}}_b(\sigma')\bigr).
\end{equation}

\subsection{Zeroth Poisson homology and deformations of the cone}\label{subsec:poisson-deform}

Let $\delta$ be a period presentation of $(E,N)$. We define a Poisson bracket on the section ring $S$ as follows.
Let $a,b\ge0$, and using a holomorphic section $e$ locally trivializing $N$, write $s_1\in S_a$ and $s_2\in S_b$ as $s_1=f_1e^{\otimes a}$ and $s_2=f_2e^{\otimes b}$, respectively.
Define $[s_1,s_2]_{a,b}\in S_{a+b}$ by $[s_1,s_2]_{a,b}\,\omega_\delta=(b f_2\,\mathrm df_1-a f_1\,\mathrm df_2)e^{\otimes(a+b)}$. The right-hand side is independent of $e$.
In particular, writing $s_1=T_{\delta,a}\sigma_1$ and $s_2=T_{\delta,b}\sigma_2$, we have $\{\sigma_1v^{-a},\sigma_2v^{-b}\}=T_{\delta,a+b}^{-1}[s_1,s_2]_{a,b}\,v^{-a-b}$ on the cylinder.
For $m>0$, we write the linear map induced by the bracket as
$\beta_m:\bigoplus_{a+b=m,\ a,b>0} S_a\otimes S_b\to S_m$,
and set $B_m=\operatorname{im}\beta_m$ and $Q_m=S_m/B_m$.
Multiplying $\omega_\delta$ by $c\in\C^\times$ multiplies the bracket by $c^{-1}$, so $B_m,Q_m$ are independent of the period presentation. The space $Q_m$ is the height-$m$ part of $\HP_0(S)$ (zeroth Poisson homology).
The dual of the quotient map $S_m\to Q_m$ maps $Q_m^\vee$ isomorphically onto $\ker\beta_m^\vee\subset S_m^\vee$.

Let $R$ be a commutative $\C$-algebra and $A$ a commutative $R$-algebra. Suppose that an $R$-bilinear Poisson bracket on $A((v))$ and an $R$-algebra automorphism $g_0$ are $v$-adically continuous and satisfy
$\{Av^i,Av^j\}\subset Av^{i+j}$ and $g_0(Av^i)=Av^i$.
Let $\ell:A((v))\to R$ be an $R$-linear map depending only on the coefficient of $v^0$,
and assume that $\ell(\{f,k\})=0$ for every $f,k\in A((v))$.

Let $(p_s)_{s\in I}$ be a family of elements of $vA[[v]]$ indexed by a totally ordered set $I$, and suppose that for each $k>0$ only finitely many $s$ satisfy $p_s\not\equiv0\bmod v^k$.
Set $g=(\prod_s^\nearrow\exp(\{p_s,-\}))g_0$. For $m>0$, write $g^{<m}$ for $g$ with each $p_s$ truncated to degrees less than $m$, and $\kappa_m$ for the sum of the terms of degree $m$ in the $p_s$.

\begin{lemma}[Truncation of an ordered product and the constant term]\label{lem:wall-ct}
Let $a,b>0$ and $m=a+b$, and write $u_0,z_0$ for the terms of degrees $-a,-b$ in $u\in v^{-a}A[[v]]$ and $z\in v^{-b}A[[v]]$, respectively.
If $g_0u_0=u_0$, then
\[
 \ell\bigl(z(g-1)u\bigr)=\ell\bigl(z(g^{<m}-1)u\bigr)+\ell\bigl(\kappa_m\{u_0,z_0\}\bigr).
\]
\end{lemma}
\begin{proof}
Since $m-a=b$, we have $(g-g^{<m})u\equiv\{\kappa_m,u_0\}\bmod v^{b+1}A[[v]]$.
Thus the difference between the left-hand side and the first term on the right-hand side equals $\ell(z_0\{\kappa_m,u_0\})$. The conclusion follows from $\ell(\{u_0,z_0\kappa_m\})=0$.
\end{proof}

\begin{corollary}[Comparison of wall coordinates]\label{cor:first-wall-difference}
For two formal neighborhoods $\mathfrak X,\mathfrak X'$ with prescribed pair $(E,N)$, set $h=h^\delta(\mathfrak X)$ and $h'=h^\delta(\mathfrak X')$.
Let $m\ge1$, and suppose that $\rho_{m-1},\rho'_{m-1}$ are both isomorphisms. If $h'_j=h_j$ for $1\le j<m$, then $h'_m-h_m\in Q_m^\vee$.
\end{corollary}

\begin{proof}
For $m=1$, we have $Q_1=S_1$. Let $m\ge2$, $a,b>0$, and $a+b=m$.
Since $a,b\le m-1$, both $\rho_a,\rho'_b$ are isomorphisms. For every $s_1\in S_a$ and $s_2\in S_b$,
choose a lift of $s_1$ on $\mathfrak X$ and a lift of $s_2$ on $\mathfrak X'$.
Let $\mu\in\R$, and write $u,z$ for the expansions of these lifts in $\mu$-canonical coordinates on $\delta_*\mathfrak X$ and $\delta_*\mathfrak X'$, respectively.
Setting $g=g_{\mu,T_\delta^\vee h}$ and $g'=g_{\mu,T_\delta^\vee h'}$, we have $gu=u$ and $g'z=z$.
Since $g'$ preserves the constant term, we have $\CT(z(g'-g)u)=\CT(g'(zu)-zu)=0$.

On the other hand, the leading terms of $u,z$ are $u_0=(T_{\delta,a}^{-1}s_1)v^{-a}$ and $z_0=(T_{\delta,b}^{-1}s_2)v^{-b}$, respectively, and $g_0u_0=u_0$.
We apply Lemma~\ref{lem:wall-ct} to $g,g'$ with $R=\C$, $A=\cO(\C^\times)$, and $\ell=\CT$.
Write $\kappa'_m$ for the $\kappa_m$ corresponding to $g'$. Since $g^{<m}=(g')^{<m}$ by hypothesis, we subtract the two identities and use the dual basis formula of Lemma~\ref{lem:diff} to obtain
\[
  \CT(z(g'-g)u)=\CT\bigl((\kappa'_m-\kappa_m)\{u_0,z_0\}\bigr)
  =(h'_m-h_m)([s_1,s_2]_{a,b}).
\]
Thus $h'_m-h_m$ vanishes on $B_m$.
\end{proof}

Let $n\ge1$ and $\tau\in\HH$, and write $S_\tau=\bigoplus_{m\ge0}S_m(\tau)$ for the section ring of the standard pair $(E_\tau,N_\tau)$. Set $S_m=S_m(\tau)$ and $\omega=2\pi\ii\,\mathrm d\zeta$.
Let $\mathcal M_\tau\subset W_\tau$ be the set of wall coordinates $w_\tau(\mathfrak X)$ of all formal neighborhoods $\mathfrak X$ with the prescribed standard pair such that $\rho_M$ is an isomorphism for every $M\ge0$.
Let $D_\tau$ be the $\C$-algebra generated by the functions $h\mapsto h_m(f)$ on $\mathcal M_\tau$ for $m>0$ and $f\in S_m$.
Let $\lambda\in\C^\times$. The substitution $v\mapsto\lambda v$ preserves pole order and, for every $\mu\in\R$, sends $g_{\mu,h}$ to $g_{\mu,(\lambda^m h_m)_{m>0}}$ by conjugation. Thus $h\mapsto(\lambda^m h_m)_{m>0}$ preserves $\mathcal M_\tau$. Under this $\C^\times$-action, $h\mapsto h_m(f)$ has weight $m$.

For $1\le n\le4$, we determine $D_\tau$ using negative-weight deformations of the cone $\Spec S_\tau$ \cite{Pinkham74,Looijenga77}.
Present the section ring as $S_\tau=\C[x_1,\dotsc,x_r]/I$ with $\deg x_i=w_i$.
For $n=1,2,3$, the weights are $(1,2,3)$, $(1,1,2)$, and $(1,1,1)$, respectively, and $I$ is generated by a polynomial $F_1$ of degree $\sum_i w_i$ \cite{Saito74,Pinkham74}.
For $n=4$, all four variables have weight $1$, and $I$ is generated by quadrics $F_1,F_2$.
For $m>0$, we write the space of first-order deformations of degree $-m$ as
\[
 T^1_{-m}=\coker\left(\bigoplus_i S_{w_i-m}(\tau)\longrightarrow\Hom_{S_\tau}(I/I^2,S_\tau)_{-m}\right),\qquad
 (u_i)\longmapsto\left(F_\lambda\mapsto\sum_i u_i\partial_{x_i}F_\lambda\right).
\]

Represent $t_m\in T^1_{-m}$ by $F_\lambda\mapsto P_{\lambda,m}(t_m)\bmod I$. Here let $P_{\lambda,m}(t_m)$ be a homogeneous polynomial of degree $\deg F_\lambda-m$ depending linearly on $t_m$.
For $t=(t_m)\in\bigoplus_{m>0}T^1_{-m}$, we adjoin a variable $s$ of weight $1$ and define the surface $Z_t$ in $\PP(w_1,\dotsc,w_r,1)$ by
\begin{equation}\label{eq:universal-cone}
  F_\lambda+\sum_{m>0}s^m P_{\lambda,m}(t_m)=0.
\end{equation}
For the boundary $E=\{s=0\}$, write $j_t:E_\tau\hookrightarrow Z_t$ for the composite of the canonical isomorphism $E_\tau\xrightarrow{\sim}\Proj S_\tau=E$ with the inclusion.

\begin{theorem}[Structure of $D_\tau$ and realization by surface pairs]\label{thm:cone-deform}
Let $1\le n\le4$.
\begin{enumerate}
  \item For each $m>0$, we have $T^1_{-m}\simeq Q_m^\vee$.
  \item $D_\tau$ is a polynomial ring with $\dim Q_m$ generators of each weight $m$.
  \item $Z_t$ is reduced and irreducible and is smooth along $E$, and $K_{Z_t}(E)$ is trivial in a neighborhood of the boundary. For each $m>0$, the restriction map $H^0(Z_t,\cO_{Z_t}(mE))\to S_m(\tau)$ is surjective.
  For the isomorphism $\nu_s:N_{E_\tau/Z_t}\xrightarrow{\sim}j_t^*\cO_{Z_t}(1)\xrightarrow{\sim}N_\tau$ induced by $s$, write $\mathfrak X_t$ for the formal completion of $(Z_t,j_t,\nu_s)$. Then $Z_t\simeq\Proj\bigoplus_{m\ge0}\widehat{\mathcal A}_m(\mathfrak X_t)$.
  \item The map $\bigoplus_{m>0}T^1_{-m}\to\mathcal M_\tau$, $t\mapsto h(Z_t):=w_\tau(\mathfrak X_t)$, is bijective.
  Each component of this map and of its inverse is a weighted homogeneous polynomial, and if $x_i,F_\lambda,P_{\lambda,m}$ depend holomorphically on $\tau$, so do the coefficients.
\end{enumerate}
\end{theorem}

\begin{proof}
(1) For sufficiently large $k$, the bundles $N_\tau^k,N_\tau^{k+1}$ are generated by global sections. Thus at each $p\in E$ the weights of the $x_i$ for which $x_i(p)\ne0$ have greatest common divisor $1$, and the $\C^\times$-action defining $\PP_w=\PP(w_1,\dotsc,w_r)$ is free on the inverse image of $E$.
Pulling back the Euler sequence of $\PP_w$ to $E_\tau$ and twisting by $N_\tau^{-m}$, we see from $\sum_i w_ix_iS_{m-w_i}=S_m$ that the first map is injective on $H^1$.
Thus the normal bundle sequence gives $T^1_{-m}\simeq\ker(H^1(E_\tau,T_{E_\tau}\otimes N_\tau^{-m})\to H^1(E_\tau,T_{\PP_w}|_{E_\tau}\otimes N_\tau^{-m}))$.
Taking Serre duals and using $\omega$ to trivialize $\Omega_{E_\tau}^1$, we see that $(T^1_{-m})^\vee$ is the cokernel of the map sending each tuple with entries $g_i\in S_{m-w_i}$ satisfying $\sum_i w_ix_ig_i=0$ to $\sum_i g_i\,\mathrm dx_i/\omega\in S_m$.
The image is contained in $B_m$ by $m\sum_i g_i\,\mathrm dx_i/\omega=\sum_{w_i<m}[x_i,g_i]_{w_i,m-w_i}$.
Conversely, let $a+b=m$ and represent $f_1\in S_a,f_2\in S_b$ by homogeneous polynomials. By Euler's formula, the tuple with entries $g_i=b f_2\partial_{x_i}f_1-a f_1\partial_{x_i}f_2$ satisfies the above condition and maps to $[f_1,f_2]_{a,b}$.

(3) At $s=0$ the defining equations become the regular sequence $(F_\lambda)_\lambda$, so $s$ is a nonzerodivisor in the homogeneous coordinate ring. Since the quotient by $s$ is the domain $S_\tau$, the homogeneous coordinate ring is also a domain.
The family is smooth along $E$, and by relative adjunction $K_{Z_t}(E)$ is trivial in a neighborhood of $E$.
Dividing a homogeneous polynomial representing $f\in S_a$ by $s^a$ gives a lift of $f$. Thus $h(Z_t)\in\mathcal M_\tau$, and by induction on pole order the homogeneous coordinate ring is isomorphic to the Rees ring $\bigoplus_{a\ge0}\widehat{\mathcal A}_a(\mathfrak X_t)$.

(4) The isomorphism $Z_{(\lambda^l t_l)_l}\to Z_t$, $s\mapsto\lambda s$, shows that $h_m(Z_t)$ has weight $m$, and by Lemma~\ref{lem:wall-holomorphic} it is holomorphic in $t$, hence polynomial.
Set $t_{<m}=(t_1,\dotsc,t_{m-1},0,\dotsc)$.
By weight, $h_m(Z_t)-h_m(Z_{t_{<m}})$ is linear in $t_m$, and by Corollary~\ref{cor:first-wall-difference} it belongs to $Q_m^\vee$.
We show that this linear map $L_m:T^1_{-m}\to Q_m^\vee$ is an isomorphism.

Let $\xi\in\ker L_m$, and set $t_m=r\xi$ and $t_l=0$ for $l\ne m$.
By weight, the term of first order in $r$ in $h(Z_t)$ is $rL_m(\xi)=0$.
Set $\epsilon=r\bmod r^2$. Applying Theorem~\ref{thm:normal-form} in the adapted coordinates of the proof of Lemma~\ref{lem:wall-holomorphic} gives $g\gamma_\mu=\gamma_\mu g_0$ modulo $r^2$.
Thus $\gamma_\mu$ trivializes the first-order deformation of the formal neighborhood along $E$.
The formal neighborhood of the boundary in $Z_0$ is the formal neighborhood of the zero section in $N_\tau$. Since $H^0(E_\tau,N_\tau^{-k})=0$ for $k>0$, the space of sections of $\cO_{Z_0}(w_iE)$ on this neighborhood is $\bigoplus_{d=0}^{w_i}s^{w_i-d}S_d$.
The trivialization induces the identity on the central fiber and on the normal bundle of the boundary and preserves the canonical section $s$ of $\cO(E)$. Thus $x_i$ maps to $x_i+\epsilon\sum_{0\le d<w_i}s^{w_i-d}u_{i,d}$ for some $u_{i,d}\in S_d$. Comparing coefficients of $\epsilon s^m$ in equation~\eqref{eq:universal-cone} gives
$P_{\lambda,m}(\xi)=-\sum_{w_i\ge m}u_{i,w_i-m}\partial_{x_i}F_\lambda$.
Thus $\xi=0$, and by (1), $L_m$ is an isomorphism.

Conversely, for $h'\in\mathcal M_\tau$, define $t_m=L_m^{-1}(h'_m-h_m(Z_{t_{<m}}))$ successively starting at $m=1$. The difference in parentheses belongs to $Q_m^\vee$ by Corollary~\ref{cor:first-wall-difference}.
Each component of the inverse map is also a weighted homogeneous polynomial, and under the same hypothesis its coefficients are holomorphic in $\tau$. Thus $D_\tau$ is isomorphic to the polynomial ring on $\bigoplus_m T^1_{-m}$, proving (2) as well.
\end{proof}

\begin{theorem}[Dimensions of the zeroth Poisson homology]\label{thm:hp0-table}
For every $n\ge1$, the dimensions $\dim Q_m$ are as follows and vanish for $m>6$.
\[
\begin{array}{c|rrrrrr|c}
  n \setminus m & 1 & 2 & 3 & 4 & 5 & 6 & \max\{m:Q_m\ne0\} \\ \hline
  1 & 1 & 2 & 2 & 2 & 1 & 1 & 6 \\
  2 & 2 & 3 & 2 & 1 & 0 & 0 & 4 \\
  3 & 3 & 3 & 1 & 0 & 0 & 0 & 3 \\
  4 & 4 & 2 & 0 & 0 & 0 & 0 & 2 \\
  n \ge 5 & n & 0 & 0 & 0 & 0 & 0 & 1
\end{array}
\]
\end{theorem}

\begin{proof}
For $n\le4$ we use Theorem~\ref{thm:cone-deform} (1). Since the kernel of the map defining $T^1_{-m}$ is $H^0(E_\tau,T_{E_\tau}\otimes N_\tau^{-m})=0$,
setting $s_j=\dim S_j$ gives $\dim Q_m=\sum_\lambda s_{\deg F_\lambda-m}-\sum_i s_{w_i-m}$.
Substituting $s_0=1$, $s_j=nj$ for $j>0$, and $s_j=0$ for $j<0$ gives the first four rows (see \cite[Example 2.1]{Rains21}).

Let $n\ge5$. Since $B_1=0$, we have $\dim Q_1=n$.
For $m\ge2$, the line bundles $N_\tau,N_\tau^{m-1}$ both have degree at least $5$, so by Pareschi \cite[Theorem 2.1]{Pareschi95} the Gaussian map
\[
  \ker(S_1\otimes S_{m-1}\to S_m)\longrightarrow S_m,\qquad
  \sum_i f_i\otimes g_i\longmapsto\frac{\sum_i g_i\,\mathrm{d}f_i}{\omega}
  =\frac1m\sum_i[f_i,g_i]_{1,m-1}
\]
is surjective. Here we have used $\omega$ to trivialize $\Omega_{E_\tau}^1$ and $\sum_i f_i g_i=0$ for the last equality.
Hence $B_m=S_m$.
\end{proof}

\section{Harmonic normal form and holomorphic anomaly equations}\label{sec:harmonic}

\subsection{Harmonic normal form and extension of isomorphisms}\label{subsec:naturality}

Let $\mathfrak X=(X,i,\varphi)$ be a formal neighborhood with prescribed pair $(E,N)$ (Definition~\ref{def:germ}), and let $\eta$ be a nonzero holomorphic differential on $E$.
In this section we equip $E$ with the flat metric of area $1$ and $N$ with a constant-curvature Hermitian metric. The metric on $N$ is unique up to a positive constant factor, and rescaling it leaves both the space of harmonic forms and the orthogonal projection onto holomorphic sections unchanged for each $N^j$.

We formally complete the total space of $N$ along the zero section. For a holomorphic section $e$ locally trivializing $N$, we write $ve$ for an element of the fiber.
The local expression $\mathrm d\log v\wedge\eta$ is independent of $e$ and defines a log $2$-form $\Omega_{0,\eta}$ on this formal completion.
We write $\mathcal A_E^{0,k}$ for the sheaf of smooth $(0,k)$-forms on $E$. We define the Dolbeault complex of this formal completion by
$\mathcal C_N^\bullet=\prod_{j\ge0}\mathcal A_E^{0,\bullet}(N^{-j})$, with differential $\bar\partial$ on each factor. A local section $(\alpha_j e^{-j})_j$ corresponds to the series $\sum_j\alpha_j v^j$.

Let $M\ge0$. In formal coordinates $(z,t)$ on $X$, write $X_0$ as $t=0$ and denote the domain of the coordinates by $i(U)$.
On $U$, the complex $\mathcal A_U^{0,\bullet}[t]/(t^{M+1})$ with $\bar\partial$ acting on each coefficient gives a resolution of $i^{-1}\cO_{X_M}$ (see \cite[Example 2.7, Proposition 2.8]{Yu13}).
For a change of coordinates $z'=Z(z,t)$, $t'=T(z,t)$, set $Z_0=Z(z,0)$. We define the pullback by $t'\mapsto T$, $\mathrm d\bar z'\mapsto\mathrm d\bar Z_0$, and the following formula for smooth coefficients.
\[
 f(z',\bar z')\longmapsto
 \sum_{j=0}^M\frac{(\partial_{z'}^j f)(Z_0,\bar Z_0)}{j!}(Z-Z_0)^j .
\]
By the chain rule, these maps are compatible with composition, and they commute with $\bar\partial$ and the quotient maps to each order.
By local exactness, the complex $\mathcal C_{X_M}^\bullet$ obtained by this gluing is a resolution of $i^{-1}\cO_{X_M}$.
Set $\mathcal C_X^\bullet=\varprojlim_M\mathcal C_{X_M}^\bullet$ and write $\bar\partial_X,\bar\partial_N$ for the differentials of $\mathcal C_X^\bullet,\mathcal C_N^\bullet$, respectively.

For a local coordinate $\zeta$ on $E$ with $\eta=\mathrm d\zeta$ and a section $e$ locally trivializing $N$, we use formal coordinates $(z,t)$ satisfying $i^*(z|_{X_0})=\zeta$ and $i^*(t\bmod\cI^2)=\varphi^\vee(e^\vee)$.
Let $z\mapsto\zeta+O(v)$ and $t\mapsto v+O(v^2)$ be substitutions by series with smooth coefficients that preserve $\bar\zeta,\mathrm d\bar\zeta$. We define their action on smooth functions by the Taylor expansion above and their action on log forms by requiring it to commute with exterior differentiation.

\begin{theorem}[Harmonic normal form]\label{thm:harmonic-coords}
There is a unique pair consisting of an isomorphism $\Phi^*:\mathcal C_X^\bullet\xrightarrow{\sim}\mathcal C_N^\bullet$ of sheaves of graded $\C$-algebras locally given by substitutions of the above form
and a sequence $(b_m)_{m>0}$ of harmonic $(0,1)$-forms $b_m$ with values in $N^{-m}$ such that, setting $b=(0,b_1,b_2,\dotsc)\in\Gamma(E,\mathcal C_N^1)$, we have
\begin{equation}\label{eq:hodge-normal}
      \Phi^*\Omega_\eta=\Omega_{0,\eta}+\mathrm db.
\end{equation}
The image of $i^{-1}\cO_X$ under $\Phi^*$ consists of the local sections $F$ of $\mathcal C_N^0$ satisfying $\mathrm dF\wedge(\Omega_{0,\eta}+\mathrm db)=0$.
\end{theorem}

\begin{proof}
We first solve $\Phi^*\Omega_\eta=\Omega_{0,\eta}$ modulo $\mathrm d\bar\zeta$. The same calculation as in Lemma~\ref{prop:adapted-marking} gives local solutions.
Let $L=v\partial_v$, and write $\partial$ for the part of $\mathrm d$ that does not involve $\mathrm d\bar\zeta$.
We use weights with respect to $v\mapsto av$. Let $m>0$ and suppose that on every overlap the local solutions agree in weights less than $m$.
For two local solutions, the component of weight $m$ of $\Phi_2^*(\Phi_1^*)^{-1}-1$ can be written uniquely, as in the proof of Theorem~\ref{thm:normal-form}, as
$X_U=(LU)\partial_\zeta-(\partial_\zeta U)L$ with $\iota_{X_U}\Omega_{0,\eta}=-\partial U$. Here $U$ is a smooth local section of $N^{-m}$.
The sections $U$ obtained on the overlaps form a $1$-cocycle with values in the fine sheaf $\mathcal A_E^{0,0}(N^{-m})$. It is therefore a coboundary, and we can correct the local solutions by Hamiltonian flows to make them agree through weight $m$. Iteration gives a global solution.

Set $\Delta=\Phi^*\Omega_\eta-\Omega_{0,\eta}$. Then $\Delta$ is a closed form with a factor $\mathrm d\bar\zeta$, and the leading terms of $\Phi^*z,\Phi^*t$ show that its weight-zero component vanishes.
Write $\Delta_m$ for the component of $\Delta$ of weight $m>0$, and set $\gamma_m=m^{-1}\iota_L\Delta_m$. Then $\gamma_m$ is a $(0,1)$-form with values in $N^{-m}$, and Cartan's formula gives $\Delta_m=\mathrm d\gamma_m$.
Since $\mathcal L_{X_U}\Omega_{0,\eta}=-\mathrm d\partial U=\mathrm d\bar\partial U$, for $U$ of weight $m$ the map $\exp X_U$ preserves the components of weight less than $m$ and sends $\gamma_m$ to $\gamma_m+\bar\partial U$.
Let $b_m$ be the harmonic representative of $[\gamma_m]\in H^1(E,N^{-m})$ \cite[VI, (7.2)]{Demailly12}. The equation $\bar\partial U=b_m-\gamma_m$ has a solution, which is unique since $H^0(E,N^{-m})=0$.
We make these corrections in order of increasing weight. If two solutions differ, the same calculation at the first weight at which they differ shows that $\bar\partial U$ is harmonic. Thus $\bar\partial U=0$ and hence $U=0$, a contradiction.
For a local section $G$ of $\mathcal C_X^0$, the condition $\mathrm dG\wedge\Omega_\eta=0$ is equivalent to $\bar\partial_X G=0$. Setting $G=(\Phi^*)^{-1}F$ gives the last assertion.
\end{proof}

We write $(\Phi^*,b_\eta)$ for the solution of Theorem~\ref{thm:harmonic-coords} for $(\mathfrak X,\eta)$ and $b_{\eta,m}$ for the component of weight $m$ of $b_\eta$.
We define the \emph{harmonic coefficients} $c_\eta(\mathfrak X)=(c_{\eta,m}(\mathfrak X))_{m>0}\in W(E,N)$ of $(\mathfrak X,\eta)$ by
\begin{equation}\label{eq:hodge-coeff}
 c_{\eta,m}(\mathfrak X)(f)=-2\pi\ii\int_E b_{\eta,m}\wedge(f\eta)\qquad(f\in S_m).
\end{equation}
By Serre duality \cite[VI, (7.3)]{Demailly12}, for fixed $\eta$ this integral formula gives a linear isomorphism between the space of sequences of harmonic forms and $W(E,N)$.
For $a\in\C^\times$, multiplying equation~\eqref{eq:hodge-normal} by $a$ gives $(\Phi^*,a b_\eta)$ as the solution for $(\mathfrak X,a\eta)$. Thus $\Phi^*$ is independent of $\eta$, and $c_{a\eta}(\mathfrak X)=a^2 c_\eta(\mathfrak X)$.

We extend $\Phi^*$ to local sections of $\cI^{-M}$ by setting $\Phi^*(t^{-M})=(\Phi^*t)^{-M}$.
Apply $\Phi^*$ to a local representative of $F\in V_M$ and write $\sum_{j=0}^M F_{-j}v^{-j}$ for the sum obtained by discarding the terms of positive normal degree.
Since $\Phi^*$ sends $(t)$ to $(v)$, each coefficient is independent of the representative. By the transformation law for $e$, $F_{-j}e^j$ defines a smooth global section of $N^j$.
For $0\le j\le M$, write $p^{\mathrm{harm}}_j(F)$ for its $L^2$-orthogonal projection onto $S_j$. In particular, $p^{\mathrm{harm}}_0(F)$ is the average of $F_0$.
Set $p^{\mathrm{harm}}_{\le M}(\mathfrak X)=(p^{\mathrm{harm}}_j)_{0\le j\le M}:V_M\to S_{\le M}$.
By $p^{\mathrm{harm}}_j|_{V_j}=\ell_j$ and Lemma~\ref{lem:jets-dual}, this is a filtration-preserving linear isomorphism.

When $\rho_j$ is an isomorphism, set $L^{\mathrm{harm}}_j=(p^{\mathrm{harm}}_{\le j}\rho_j)^{-1}:S_{\le j}\to\widehat{\mathcal A}_j$ and define the \emph{harmonic lift} of $f\in S_j$ to be $L^{\mathrm{harm}}_j(f)$.
Let $a,b\ge0$ and assume that $\rho_{a+b}$ is an isomorphism. We define the product $\widehat\alpha_{a,b}:S_{\le a}\otimes S_{\le b}\to S_{\le a+b}$ by replacing $p^{\mathrm{wall}},L^{\mathrm{wall}}$ with $p^{\mathrm{harm}},L^{\mathrm{harm}}$ in equation~\eqref{eq:lifted-multiplication}.

Let $u=(f,\lambda_N):(E,N)\xrightarrow{\sim}(E',N')$ be an isomorphism of pairs, and let $\mathfrak X,\mathfrak X'$ be formal neighborhoods with the respective prescribed pairs.
For nonzero holomorphic differentials $\eta,\eta'$ on $E,E'$, respectively, write $f^*\eta'=\lambda_0\eta$. We write $(\Phi'^*,b'_{\eta'})$ for the solution of Theorem~\ref{thm:harmonic-coords} for $(\mathfrak X',\eta')$.
For $m\in\Z$, we also write $T_{u,m}=(\lambda_N^{\otimes m})^{-1}f^*$ for the pullback of smooth $(N')^m$-valued forms. Using $T_{u,-j}$ on each component gives $T_u:f^{-1}\mathcal C_{N'}^\bullet\to\mathcal C_N^\bullet$.

\begin{proposition}[Naturality of the harmonic normal form]\label{prop:naturality}
\begin{enumerate}
  \item An extension $\Psi$ of $u$ satisfies $\Psi^*\Omega_{\eta'}=\lambda_0\Omega_\eta$.
  \item The map $u$ admits an extension if and only if $T_{u,-m}b'_{\eta',m}=\lambda_0 b_{\eta,m}$ for every $m>0$. This is equivalent to
  \[
   c_{\eta'}(\mathfrak X')=\lambda_0^2 T_u^\vee c_\eta(\mathfrak X).
  \]
  The extension is unique if it exists.
  \item For the pullback $\Psi^*:f^{-1}\mathcal C_{X'}^\bullet\to\mathcal C_X^\bullet$ by an extension, we have $\Phi^*\Psi^*=T_u f^{-1}(\Phi'^*)$ and
  $p^{\mathrm{harm}}_{\le M}(\mathfrak X)\Psi_M^*=T_{u,\le M}p^{\mathrm{harm}}_{\le M}(\mathfrak X')$.
  \item Suppose that $u$ admits an extension. For each $m\ge0$, arrange bases of $S_m,S'_m$ in column vectors $\sigma_m,\sigma'_m$, respectively, and write $T_{u,m}\sigma'_m=R_m(u)\sigma_m$. Let $\sigma_0=\sigma'_0=1$.
  For each $m>0$, evaluating the functionals on the entries of the columns gives $c_{\eta',m}(\mathfrak X')(\sigma'_m)=\lambda_0^2 R_m(u)c_{\eta,m}(\mathfrak X)(\sigma_m)$.
  Suppose further that $a,b\ge0$ and that $\rho_{a+b}$ is an isomorphism. For $0\le k\le a+b$,
  write $\widehat\alpha_{a,b;k}$ for the column of coefficients of the $S_a\otimes S_b\to S_k$ component of $\widehat\alpha_{a,b}$, with indices in the order $S_a,S_b,S_k$. Then
  \begin{equation}\label{eq:naturality-b-mu}
    \widehat\alpha'_{a,b;k}=\bigl(R_a(u)\otimes R_b(u)\otimes(R_k(u)^{-1})^{\mathsf T}\bigr)\widehat\alpha_{a,b;k}.
  \end{equation}
\end{enumerate}
\end{proposition}

\begin{proof}
If $\Psi$ is an extension of $u$, comparing residues gives (1). The map $f$ preserves the flat metric of area $1$, and the metric on $N'$ pulled back by $u$ is a positive constant multiple of the metric on $N$. Thus $T_{u,m}$ maps harmonic forms to harmonic forms and commutes with orthogonal projection. Uniqueness in Theorem~\ref{thm:harmonic-coords} gives (3) and $T_u b'_{\eta'}=\lambda_0 b_\eta$.
Applying $f^*\eta'=\lambda_0\eta$ in equation~\eqref{eq:hodge-coeff}, we see by Serre duality that the two conditions in (2) are equivalent.
Conversely, if $T_u b'_{\eta'}=\lambda_0 b_\eta$, then $(\Phi^*)^{-1}T_u f^{-1}(\Phi'^*)$ preserves the condition for holomorphic functions in Theorem~\ref{thm:harmonic-coords} and, by its leading terms, defines an extension of $u$. Uniqueness follows from (3).
Assertion (4) follows from (2), (3), and $\rho_M\Psi^*=\Psi_M^*\rho'_M$.
\end{proof}

\subsection{Comparison of the two systems of coordinates and splittings}

Let $\tau\in\HH$, and set $\eta=\mathrm d\zeta$ on $E_\tau$.
For $h\in W_\tau$, Corollary~\ref{prop:ordered-product} gives a formal neighborhood $\mathfrak X$ with prescribed standard pair $(E_\tau,N_\tau)$ satisfying $w_\tau(\mathfrak X)=h$, unique up to isomorphism.
Let $M\ge0$, and define the maps $\mathcal H_{\tau,\bar\tau}:W_\tau\to W_\tau$ and $B_{\le M}:W_\tau\to\GL(S_{\le M}(\tau))$ by
\[
 \mathcal H_{\tau,\bar\tau}(h)=c_\eta(\mathfrak X),\qquad
 B_{\le M}(h)\,p^{\mathrm{wall}}_{\le M}(\mathfrak X)=p^{\mathrm{harm}}_{\le M}(\mathfrak X).
\]
Since isomorphisms preserve the harmonic coefficients and both splittings, the two maps are independent of the representative (equation~\eqref{eq:wall-pullback} and Proposition~\ref{prop:naturality}).

Set $c=\mathcal H_{\tau,\bar\tau}(h)$ and $S_+=\bigoplus_{j=1}^M S_j(\tau)$. For $w\in W_\tau$, write $w_{\le M}=(w_j)_{j=1}^M$ and $\mathcal E_M(w)=(jw_j)_{j=1}^M\in S_+^\vee$. We write $p^{\mathrm{wall}}_+,p^{\mathrm{harm}}_+$ for the $S_+$ components of the two splittings, respectively.

\begin{theorem}[Differential of the harmonic coefficients and the two splittings]\label{thm:harmonic-projection}
For each $m>0$, $c_m-h_m$ is a homogeneous polynomial of weight $m$ in $h_1,\dotsc,h_{m-1}$. In particular, $c_1=h_1$.
Fix $\tau$ and write $J_M$ for the differential of $h_{\le M}\mapsto c_{\le M}$ at $h_{\le M}$. Then $J_M$ is an automorphism of $S_+^\vee$, and on $S_{\le M}(\tau)=\C\oplus S_+$ we have
\begin{equation}\label{eq:harmonic-basis-change}
 B_{\le M}(h)
 =\begin{pmatrix}
  1&\mathcal E_M(h)/(2\pi\ii(\tau-\bar\tau))\\
  0&(J_M^{\mathsf T})^{-1}
 \end{pmatrix}.
\end{equation}
Here $J_M^{\mathsf T}$ is the complex-linear dual.
\end{theorem}

\begin{proof}
Let $\mu\in\R$ and apply Theorem~\ref{thm:harmonic-coords} to $\mathfrak U_{\mu,h}$.
Each coefficient of $g_{\mu,h}$ used for gluing is a polynomial in $h$. To correct the local solutions, we use the same partition of $1$ for all $h$. In each weight, the harmonic representative and the section used for the correction depend complex linearly on $\gamma_m$.
Thus each coefficient of $\Phi^*$ and each $c_m$ are polynomials in $h$. Under $v\mapsto av$, the component $c_m$ has weight $m$, so it depends only on $h_1,\dotsc,h_m$, and $J_M\mathcal E_M(h)=\mathcal E_M(c)$.

Let $\zeta=r+s\tau$ ($r,s\in\R$), $T=\tau-\bar\tau$, and $\lambda=\mathrm d\bar\zeta/T$, and write $b_\eta=A\lambda$.
With the metric $\|v\|^2=|v|^2 e^{-2\pi n(\operatorname{Im}\tau)s^2}$ on $N_\tau$, the Chern connection acting on the coefficients in each $N_\tau^{-m}$ is $\nabla_\zeta=\partial_\zeta-2\pi\ii nsL$, and the harmonicity condition becomes $\nabla_\zeta A=0$.
Set $d_A=\Phi^*\bar\partial_X(\Phi^*)^{-1}$. We also use the Poisson bracket of Section~\ref{sec:germs} on smooth coefficients, with $x\partial_x=(2\pi\ii)^{-1}\partial_\zeta$. The harmonicity condition gives the following identities.
\[
 \begin{aligned}
 \Omega_{0,\eta}+\mathrm db_\eta&=(\mathrm d\log v+2\pi\ii ns\,\mathrm d\zeta)\wedge(\mathrm d\zeta+(LA)\lambda),\\
  d_A&=\bar\partial_{N_\tau}-\lambda(LA)\nabla_\zeta
     =\bar\partial_{N_\tau}-2\pi\ii\lambda\{A,-\}.
 \end{aligned}
\]
Indeed, by the first identity and Theorem~\ref{thm:harmonic-coords}, the right-hand side of the second identity annihilates the images of local holomorphic coordinates and sends $\bar\zeta$ to $\mathrm d\bar\zeta$.

Using $\Phi^*$, we express the Dolbeault resolution of $\mathcal L_M$ locally as $v^{-M}\mathcal C_N^\bullet/v\mathcal C_N^\bullet$. The differential is $d_A$. Write $\operatorname{pr}_0$ for the projection onto normal degree zero.
For a global section $\gamma$ of degree $1$ of this complex, the integral $\int_{E_\tau}\operatorname{pr}_0(\gamma)\wedge\mathrm d\zeta$ defines a linear functional on $H^1(X_M,\mathcal L_M)$. Indeed, by $\operatorname{pr}_0((LA)\nabla_\zeta F)=\partial_\zeta\operatorname{pr}_0((LA)F)$ the integral vanishes when $\gamma=d_A F$.

Let $\dot h\in W_\tau$ and denote by a dot differentiation at $t=0$ when $h$ is replaced by $h+t\dot h$. For $\Phi^*$ we differentiate each coefficient in the common coordinates $x,v$ on the cylinder.
Set $g=g_{\mu,h}$. As in the proof of Theorem~\ref{thm:normal-form}, there is a unique $\xi\in v\widehat R$ such that $\dot g g^{-1}=\ad_\xi$.
Since $g_{\mu,h+t\dot h}$ and $E_{t\xi}g$ agree to first order in $t$, the isomorphism of Theorem~\ref{thm:canonical-lifts} sends $[\xi]$ to $\dot h_{\le M}$.
Since $\Phi^*$ also preserves the log form modulo $\mathrm d\bar\zeta$, there is a unique $\chi\in v C^\infty(\C^\times)[[v]]$ such that $\dot\Phi^*(\Phi^*)^{-1}=\ad_\chi$.

Let $e\in H^1(X_M,\cO_{X_M})$ be the class of the cocycle sending the generator of the deck transformation group to $1$. We determine Dolbeault representatives of $[\xi]$ and $e$.
Differentiating $g_0\Phi^*=\Phi^*g$ and $d_A=\Phi^*\bar\partial_X(\Phi^*)^{-1}$ and using $[\ad_\chi,d_A]=-\ad_{d_A\chi}$ gives the first row below. The second row results from applying $1-g_0,d_A$ to $-s$.
\[
 \begin{aligned}
 (1-g_0)(-\chi)&=\Phi^*\xi, & d_A(-\chi)&=-2\pi\ii\,\dot b_\eta,\\
 (1-g_0)(-s)&=1, & d_A(-s)&=(1+LA/T)\lambda .
 \end{aligned}
\]
By the identities in the left column, the two forms in the right column represent $[\xi]$ and $e$, respectively, modulo $v^{M+1}$.
Since $\lambda\wedge\mathrm d\zeta=\mathrm dr\wedge\mathrm ds$, this functional sends $e\cdot 1$ to $1$. Since $H^1(X_M,\mathcal L_M)$ is one-dimensional, this integral agrees with the trace normalized in the proof of Theorem~\ref{thm:canonical-lifts}.

Let $F\in V_M$. Since the metric is independent of $t$, $b_{\eta,j},\dot b_{\eta,j}$ are both harmonic. In integrals against these forms we can replace the coefficient of normal degree $-j$ in $\Phi^*F$ by its orthogonal projection $p^{\mathrm{harm}}_j(F)$.
Mapping $[\xi]$ into $H^1(X_M,\cO_{X_M})$ and, for $a\in\C$, expressing $\langle a e+[\xi],F\rangle$ by equations~\eqref{eq:wall-variation} and~\eqref{eq:hodge-coeff}, we obtain
\[
 a p^{\mathrm{wall}}_0(F)+\dot h_{\le M}(p^{\mathrm{wall}}_+(F))
 =a\left(p^{\mathrm{harm}}_0(F)-\frac{\mathcal E_M(c)(p^{\mathrm{harm}}_+(F))}{2\pi\ii T}\right)+\dot c_{\le M}(p^{\mathrm{harm}}_+(F)).
\]
Since $\dot c_{\le M}=J_M\dot h_{\le M}$ and $\dot h$ is arbitrary, we have $p^{\mathrm{wall}}_+=J_M^{\mathsf T}p^{\mathrm{harm}}_+$.
Both splittings induce the same isomorphism $\ell_j$ on each graded quotient $V_j/V_{j-1}$, so $J_M$ is triangular with identity diagonal blocks. Thus by weight the only term of $c_m$ involving $h_m$ is $h_m$ itself.
Comparing coefficients of $a$ and using $J_M\mathcal E_M(h)=\mathcal E_M(c)$ gives the first row of equation~\eqref{eq:harmonic-basis-change} as well.
\end{proof}

For an isomorphism $u=(f,\lambda_N):(E_\tau,N_\tau)\xrightarrow{\sim}(E_{\tau'},N_{\tau'})$ of standard pairs, we use Corollary~\ref{prop:ordered-product} to define a bijection $\Gamma_u:W_\tau\to W_{\tau'}$ by
$\Gamma_u(w_\tau(\mathfrak X))=w_{\tau'}(u_*\mathfrak X)$.
Since $u_*$ leaves $\rho_M$ unchanged, $\Gamma_u$ maps $\mathcal M_\tau$ bijectively onto $\mathcal M_{\tau'}$.
Write $f^*\mathrm d\zeta'=\lambda_0\mathrm d\zeta$. By Theorem~\ref{thm:harmonic-projection}, the map $\mathcal H_{\tau',\bar\tau'}$ is invertible. Thus Proposition~\ref{prop:naturality} gives
\[
 \Gamma_u(h)=\mathcal H_{\tau',\bar\tau'}^{-1}
 \bigl(\lambda_0^2 T_u^\vee\mathcal H_{\tau,\bar\tau}(h)\bigr).
\]
Moreover, if another isomorphism $u'$ of standard pairs can be composed with $u$, then $\Gamma_{u'\circ u}=\Gamma_{u'}\Gamma_u$ by definition.

For a formal neighborhood $\mathfrak X$ with prescribed pair $(E,N)$ and a period presentation $\delta$, the map $\id_X$ is an extension of $\delta$ from $\mathfrak X$ to $\delta_*\mathfrak X$. Proposition~\ref{prop:naturality} gives
$\mathcal H_{\tau,\bar\tau}(T_\delta^\vee h^\delta(\mathfrak X))=T_\delta^\vee c_{\eta_\delta}(\mathfrak X)$.
For another period presentation $\delta'$, we have
$T_{\delta'}^\vee h^{\delta'}(\mathfrak X)=\Gamma_{\delta'\circ\delta^{-1}}(T_\delta^\vee h^\delta(\mathfrak X))$.

\begin{corollary}[Isomorphism criterion for formal neighborhoods]\label{cor:harmonic-comparison}
In the notation of Proposition~\ref{prop:naturality}, suppose that for every $M\ge0$ $\rho_M,\rho'_M$ are both isomorphisms.
The map $u$ admits an extension if and only if $c_{\eta',m}(\mathfrak X')=\lambda_0^2 T_{u,m}^\vee c_{\eta,m}(\mathfrak X)$ for each $m>0$ with $Q_m\ne0$.
\end{corollary}
\begin{proof}
Necessity follows from Proposition~\ref{prop:naturality}. Conversely, use the same period presentation to transport $\mathfrak X$ and $(u^{-1})_*\mathfrak X'$ to the standard pair, and write $h,h'$ for their wall coordinates and $c,c'$ for their harmonic coefficients with respect to $\mathrm d\zeta$. By Proposition~\ref{prop:naturality} and $c_{a\eta}=a^2c_\eta$, if $Q_m\ne0$ then $c'_m=c_m$.
If there were a least $m$ such that $h'_m\ne h_m$, Corollary~\ref{cor:first-wall-difference} and Theorem~\ref{thm:harmonic-projection} would give $0\ne h'_m-h_m=c'_m-c_m\in Q_m^\vee$, a contradiction. Thus $h'=h$, and Corollary~\ref{prop:ordered-product} gives $u_*\mathfrak X\simeq\mathfrak X'$.
\end{proof}

\subsection{Transport over one period and holomorphic anomaly equations}

For $\tau\in\HH$, set $\eta=\mathrm d\zeta$, $\omega=2\pi\ii\eta$, and $y=\operatorname{Im}\tau$.
Let $a,b>0$, and write $M_{a,b}^\dagger$ for the $L^2$-adjoint of the multiplication map $M_{a,b}:S_a(\tau)\otimes S_b(\tau)\to S_{a+b}(\tau)$ on sections. Rescaling the metric on $N_\tau$ by a positive constant changes the inner products on the domain and codomain of multiplication by the same factor, so the adjoint is unchanged.
For $u\in\HH^-$, set $T=\tau-u$ and $Y=T/(2\ii)$. For $\sqrt Y$ we choose the branch positive on the positive real axis.
For $c\in W_\tau$, $m>0$, and $p\in\Z$, write $c_{m,p}=c_m(\sigma_{m,p\bmod nm}(\tau))$. Define the quadratic map $\mathcal Q_{\tau,u}:W_\tau\to W_\tau$ by
\[
 \bigl(\mathcal Q_{\tau,u}(c)\bigr)_{m,k}
 =\frac{\sqrt{2n}}{32\pi\ii Y^{3/2}}
   \sum_{\substack{a+b=m\\a,b>0}}\sqrt{mab}
   \sum_{i\bmod na,\,j\bmod nb}\overline{M_{a,i;b,j}^{m,k}(\bar u)}\,c_{a,i}c_{b,j}.
\]

\begin{theorem}[Holomorphic anomaly equations]\label{thm:wall-anomaly}
The family of maps $\mathcal H_{\tau,\bar\tau}$ for $\tau\in\HH$ extends to a holomorphic family $\mathcal H_{\tau,u}:W_\tau\to W_\tau$ on $\HH\times\HH^-$.
For $h\in W_\tau$ and each $m>0$, the difference $\mathcal H_{\tau,u}(h)_m-h_m$ is a polynomial in $h_1,\dotsc,h_{m-1}$ of weight $m$ whose coefficients in the theta basis are holomorphic in $(\tau,u)$. Moreover,
\begin{equation}\label{eq:hodge-ode}
 \partial_u\mathcal H_{\tau,u}(h)=\mathcal Q_{\tau,u}(\mathcal H_{\tau,u}(h)),\qquad
 \lim_{\operatorname{Im}u\to-\infty}\mathcal H_{\tau,u}(h)=h,
\end{equation}
where the limit at height $m$ is locally uniform in $(\tau,h_1,\dotsc,h_m)$ in the theta basis.

If each theta component of $h(\tau,t)\in W_\tau$ is holomorphic on an open set $U\subset\HH\times\C^r$, then $c=\mathcal H_{\tau,\bar\tau}(h)$ is the unique completion of $h$ satisfying the following equation.
\begin{equation}\label{eq:hodge-anomaly}
 \partial_{\bar\tau}c_m=\frac{m}{32\pi\ii y^2}
    \sum_{\substack{a+b=m\\a,b>0}}(c_a\otimes c_b)\circ M_{a,b}^\dagger .
\end{equation}
Here $\partial_{\bar\tau}$ acts on each component in the theta basis with $t$ held fixed, and we consider the completion height by height.
\end{theorem}

\begin{proof}
Let inner products be linear in the first variable. Write $\xi^\sharp\in S_a(\tau)$ for the Riesz representative of $\xi\in S_a(\tau)^\vee$. That is, $\xi(f)=\langle f,\xi^\sharp\rangle$.
Defining $\nu^\sharp$ similarly for $\nu\in S_b(\tau)^\vee$, we obtain from the definition of the adjoint
\begin{equation}\label{eq:eta-product}
 \bigl((\xi\otimes\nu)\circ M_{a,b}^\dagger\bigr)^\sharp
 = M_{a,b}(\xi^\sharp\otimes\nu^\sharp)=\xi^\sharp\nu^\sharp .
\end{equation}

Let $\zeta=r+s\tau$ and $x=\ee(\zeta)$. The metric used in the proof of Theorem~\ref{thm:harmonic-projection} is given by $\|v\|^2=|w|^2$ in the smooth fiber coordinate $w=\exp(\pi\ii n\tau s^2)v$ on the cylinder.
Write $f^{\mathrm{sm}}=\exp(\pi\ii nm\tau s^2)f(x)$ for the coefficient of $f\in S_m(\tau)$ in this coordinate.
Substituting equation~\eqref{eq:tate-theta} into the inner product and integrating with respect to $r$ leaves only terms with equal exponents of $x$, so the theta basis is orthogonal.
Making the change of variables $t=s+p/(nm)$ for each $p\equiv j\bmod nm$ and summing gives $\|\sigma_{m,j}(\tau)\|^2=\int_{\R}e^{-2\pi nmyt^2}\,\mathrm dt=(2nmy)^{-1/2}$.
Thus for $m=a+b$ the $(i,j;k)$ entry of $M_{a,b}^\dagger$ is $\sqrt{2naby/m}\,\overline{M_{a,i;b,j}^{m,k}(\tau)}$, and the right-hand side of equation~\eqref{eq:hodge-anomaly} equals $\mathcal Q_{\tau,\bar\tau}(c)_m$.

We construct transport over one period from $c\in W_\tau$. Regard $\zeta$ and $s\in\R$ as independent variables, and for $m>0$ and $p\in\Z$ set $d=nm$ and $z_{m,p}=s+p/d$.
Let $\gamma_d(z;T)=\sqrt{2dY}\exp(\pi\ii dTz^2)$, and for each $s$ define $A(s;c,u)\in v\widehat R$ by
\begin{equation}\label{eq:hodge-gaussian}
 A=A(s;c,u)=\sum_{m>0,\,p\in\Z}A_{m,p},\qquad
 A_{m,p}=-\frac{c_{m,p}}{2\pi\ii}q^{-p^2/(2d)}x^{-p}v^m\gamma_d(z_{m,p};T).
\end{equation}
Since the coefficient of $p^2$ in the real part of the exponent is $\pi\operatorname{Im}u/d<0$, the series converges normally in each normal degree.
When $u=\bar\tau$, restrict to the cylinder by setting $s=\operatorname{Im}\zeta/y$, and set $\lambda=\mathrm d\bar\zeta/T$.
Then $A\lambda$ is the harmonic form corresponding under equation~\eqref{eq:hodge-coeff} to $c$.
Indeed, completing the square and using the computation of the norms of the theta basis elements gives $-2\pi\ii A=\sum_{m>0}\overline{(c_m^\sharp)^{\mathrm{sm}}}\,w^m$.
Multiplying the metric dual of a holomorphic section by $\lambda$ gives a harmonic form, and $\lambda\wedge\mathrm d\zeta=\mathrm dr\wedge\mathrm ds$.

Write $\iota:\cO(\C^\times)((v))\xrightarrow{\sim}\cO(\C^\times)((v'))$ for the isomorphism changing the variable from $v$ to $v'$.
Define an $\cO(\C^\times)$-algebra isomorphism $I_s$ in the opposite direction by $I_s(v')=v\exp(A/T)$, and set $A'=I_s^{-1}A$.
For $u=\bar\tau$, since $\lambda=\mathrm d\zeta/T-\mathrm ds$, we can write $\Omega_{0,\eta}+\mathrm d(A\lambda)$ in terms of $v'$ as
$\mathrm d\log v'\wedge\mathrm d\zeta+\mathrm ds\wedge\mathrm dA'$.
Thus for $F\in\cO(\C^\times)((v'))$ depending smoothly on $s$, the condition that the wedge product of $\mathrm dF$ with this $2$-form vanish is
\begin{equation}\label{eq:hodge-transport}
  (\partial_s+2\pi\ii\ad_{A'})F=0.
\end{equation}
We use $x,v'$ for the bracket. The partial derivative $\partial_s$ holds $x,v'$ fixed and corresponds on the cylinder to $\partial_s|_r-\tau\partial_r$ with $v'$ fixed.

Let $u\in\HH^-$ and $s_1,s_2\in\R$. Since the Hamiltonian derivation in equation~\eqref{eq:hodge-transport} raises the normal degree, the initial value $F(s_1)\in\cO(\C^\times)((v'))$ uniquely determines each coefficient by a finite number of iterated integrals.
Write $T_c(s_2,s_1;u)$ for the Poisson automorphism sending $F(s_1)$ to $F(s_2)$.
Set $g'_0=\iota g_0\iota^{-1}$. Since $g_0A(s+1;c,u)=A(s;c,u)$, we have $g_0I_{s+1}=I_sg'_0$ and
$g'_0 T_c(s_2+1,s_1+1;u)=T_c(s_2,s_1;u)g'_0$.
Fix an irrational number $\mu$ for the rest of the proof and set $s_0=-\mu/n$ and $s_1=s_0-1$.
Set $g(c,u)=T_c(s_0,s_1;u)g'_0$. Since $\iota^{-1}g(c,u)\iota\in\mathcal G_+g_0$, Theorem~\ref{thm:normal-form} uniquely determines $\Xi_{\tau,u}(c)\in W_\tau$ and a transformation $\gamma_\mu(c,u)\in\iota\mathcal G_+\iota^{-1}$ in the variable $v'$ satisfying
\begin{equation}\label{eq:hodge-period}
 g(c,u)
       =\gamma_\mu(c,u)\iota g_{\mu,\Xi_{\tau,u}(c)}\iota^{-1}\gamma_\mu(c,u)^{-1}.
\end{equation}

Let $u=\bar\tau$. For a formal neighborhood $\mathfrak X$ with the prescribed standard pair, set $h=w_\tau(\mathfrak X)$ and write $(\Phi^*,b_\eta)$ for the solution of Theorem~\ref{thm:harmonic-coords}.
Setting $c=\mathcal H_{\tau,\bar\tau}(h)$, we have $b_\eta=A\lambda$ on the cylinder.
Set $\widetilde D_s=T_c(s,s_0;u)\gamma_\mu(c,u)\iota$. Since the transport and $\gamma_\mu(c,u)$ are Poisson transformations, modulo $\mathrm ds$ we have
$\mathrm d\log(\widetilde D_s v)\wedge\mathrm d\log(\widetilde D_s x)\equiv 2\pi\ii\,\mathrm d\log v'\wedge\mathrm d\zeta$.
Since the two functions $\widetilde D_s v,\widetilde D_s x$ satisfy equation~\eqref{eq:hodge-transport}, the left-hand side has the vector field of that equation in its kernel. This condition also determines the terms containing $\mathrm ds$, and the left-hand side equals
$2\pi\ii(\mathrm d\log v'\wedge\mathrm d\zeta+\mathrm ds\wedge\mathrm dA')$.

Set $D_s=I_s\widetilde D_s$. Periodicity and equation~\eqref{eq:hodge-period} give $g_0 D_{s+1}=D_s g_{\mu,\Xi_{\tau,\bar\tau}(c)}$.
Restricting to the cylinder by setting $s=\operatorname{Im}\zeta/y$ gives the following identity.
\[
 \mathrm d\log(D_s v)\wedge\mathrm d\log(D_s x)=2\pi\ii(\Omega_{0,\eta}+\mathrm db_\eta)=\Phi^*\Omega_\omega .
\]
By Theorem~\ref{thm:harmonic-coords}, the images under $(\Phi^*)^{-1}$ of $D_s x,D_s v$ are holomorphic, with leading terms $x,v$, respectively.
Thus they form adapted coordinates, and Theorem~\ref{thm:normal-form} gives $\Xi_{\tau,\bar\tau}\circ\mathcal H_{\tau,\bar\tau}=\id$.

The coefficients of $I_s^{-1}$ through normal degree $m$ depend holomorphically on $\tau,u,c_1,\dotsc,c_m$. Since transport and normalization by Theorem~\ref{thm:normal-form} preserve holomorphic dependence in each degree, $\Xi_{\tau,u}(c)_m$ also depends holomorphically on these variables.
For $u=\bar\tau$, Theorem~\ref{thm:harmonic-projection} shows that $\Xi_{\tau,\bar\tau}(c)_m-c_m$ is a polynomial of weight $m$ in $c_1,\dotsc,c_{m-1}$.
Applying the identity theorem for holomorphic functions to the Taylor coefficients in $c$ shows that this form persists for all $u$ and the coefficients are independent of $\mu$. Thus the inverse map $\mathcal H_{\tau,u}=\Xi_{\tau,u}^{-1}$ is determined holomorphically in order of increasing height.

Next we differentiate transport over one period with respect to $u$ to derive the differential equation in~\eqref{eq:hodge-ode}.
Fix $\tau$, and suppose that each component of $c:\HH^-\to W_\tau$ is holomorphic. Define the series $U,U'$ of positive degree in $v,v'$, respectively, and the operator $\nabla^{(u)}$ by
\[
 U=-\sum_{m,p}\frac{z_{m,p}}{2T}A_{m,p},\qquad U'=I_s^{-1}U,\qquad
 \nabla^{(u)}=\partial_\zeta+T^{-1}\partial_s-2\pi\ii nsL.
\]
When differentiating with respect to $s,u$, we hold $x,v'$ fixed for $A',U'$ and $x,v$ fixed for $A,U$. The $u$ derivative includes the variation of $c(u)$.
Equation~\eqref{eq:hodge-gaussian} and $\partial_u\gamma_d(z;T)=\partial_z(-z\gamma_d(z;T)/(2T))$ give
\[
 \nabla^{(u)}A=0,\qquad \nabla^{(u)}U=-A/(2T^2),\qquad
 \partial_u A-\partial_s U=A(s;\partial_u c,u).
\]
Setting $F'=\partial_u A'-\partial_s U'+2\pi\ii\{U',A'\}$, we see that
the commutator of $\partial_u+2\pi\ii\ad_{U'}$ and $\partial_s+2\pi\ii\ad_{A'}$ is $2\pi\ii\ad_{F'}$.
Differentiating $v'=v\exp(A/T)$ with $R=1+LA/T$ gives
\[
 \begin{aligned}
 R I_s(F')&=\partial_u A-\partial_s U-(LA)A/T^2
       +(LU)\nabla^{(u)}A-(LA)\nabla^{(u)}U\\
 &=A(s;\partial_u c,u)-A\,LA/(2T^2).
 \end{aligned}
\]
Here $R I_s(\partial_u A')=\partial_u A-(LA)A/T^2$ and $R I_s(\partial_s U')=R\partial_s U-(LU)\partial_s A/T$, and
the contribution of the bracket is $(LU)\partial_\zeta A-(LA)\partial_\zeta U$.
First fix $c$ and let $u=\bar\tau$, and express $A$ in terms of $c_m^\sharp$. We compute $A\,LA/(2T^2)$ using equation~\eqref{eq:eta-product}.
Symmetrizing the sum over $a+b=m$ replaces the factor $b$ arising from $L$ by $m/2$, and the coefficient of the product given by the adjoint becomes $-m/(8\pi\ii T^2)=m/(32\pi\ii y^2)$.
Hence $A\,LA/(2T^2)=A(s;\mathcal Q_{\tau,u}(c),u)$. Varying $r$ with $s$ fixed gives an identity of holomorphic functions of $x$, which by holomorphicity in $(\tau,u)$ also holds for general $u$.

Let $u_*\in\HH^-$ and $c_*\in W_\tau$ be arbitrary. Setting $c(u)=c_*+(u-u_*)\mathcal Q_{\tau,u_*}(c_*)$ gives $F'=0$ at $u=u_*$.
Write $D_U(s)=2\pi\ii\ad_{U'(s)}$ and $T_c=T_{c(u)}(s_0,s_1;u)$. At $u_*$ the commutator vanishes, so uniqueness of solutions of the transport equation gives
$\frac{\mathrm d}{\mathrm du}T_c=-D_U(s_0)T_c+T_c D_U(s_1)$.
Since $g'_0D_U(s_0)=D_U(s_1)g'_0$, we have $\frac{\mathrm d}{\mathrm du}g(c(u),u)=[-D_U(s_0),g(c(u),u)]$. Since the differential of the wall coordinates annihilates variations by conjugation (proof of Theorem~\ref{thm:canonical-lifts}), the derivative of $\Xi_{\tau,u}(c(u))$ at $u_*$ vanishes.
Since $u_*,c_*$ are arbitrary, for the partial derivative with $c$ fixed we have
$\partial_u\Xi_{\tau,u}(c)+d_c\Xi_{\tau,u}(\mathcal Q_{\tau,u}(c))=0$.
Differentiating the inverse map gives the differential equation in~\eqref{eq:hodge-ode}.

We first examine the limit in~\eqref{eq:hodge-ode} in the vertical direction.
Fix $\tau,c$ and set $u_\beta=\operatorname{Re}\tau-\ii\beta$. Let $u=u_\beta$ and let $\beta\to+\infty$.
Then $\gamma_d(z;T)$ in equation~\eqref{eq:hodge-gaussian} is a real Gaussian kernel of total mass $1$.
With an upper bound on the normal degree, only finitely many centers $-p/(nm)$ lie within distance $1$ of $[s_1,s_0]$.
As $x$ ranges over a closed annulus, the remaining terms decay exponentially in $\beta$ uniformly on the annulus. The same holds after applying $\partial_x^k$ for every $k\ge0$, with a bound of $O(\exp(-c_0\beta p^2+C|p|))$ for large $|p|$.
Substituting $v=v'\exp(-A'/T)$ into $A$ and expanding in order of increasing normal degree, we see that each term of $A'-\iota A$ contains, for some $\ell\ge1$, a product of $\ell+1$ kernels and $T^{-\ell}$. Using the $L^1_s$ norm for one kernel and the $L^\infty_s$ norm for the others, we find that the $L^1_s$ norm of the product is $O(\beta^{-\ell/2})$.
Thus the contribution of this difference vanishes in every finite iterated integral in the limit.

Since $\mu$ is irrational, no center is an endpoint.
Choose disjoint small intervals around the centers in the interval. Since monomials with the same center Poisson commute, transport on each small interval converges to the flow whose Hamiltonian is the limit of the integral of $-2\pi\ii\,\iota A$.
As $s$ increases, the slope $p/m=-ns$ corresponding to the center decreases. In the composition of the transports, the factors corresponding to later intervals are on the left, so the order of the factors agrees with equation~\eqref{eq:ordered-product}.
Thus $g(c,u_\beta)\to\iota g_{\mu,c}\iota^{-1}$ in each normal degree, and Theorem~\ref{thm:normal-form} gives $\Xi_{\tau,u_\beta}(c)\to c$.
The coefficients of a homogeneous polynomial of weight $m$ can be recovered linearly from its values at finitely many points. Thus at each height $\Xi_{\tau,u_\beta}$ converges coefficientwise to the identity, and the inverse map does so as well.

We show by induction on height that the convergence of $\mathcal H_{\tau,u}(h)\to h$ is uniform in $\operatorname{Re}u$. At height $1$ we have $\mathcal H_{\tau,u}(h)_1=h_1$.
Let $\operatorname{Im}u=-\beta$. If the components below height $m$ are uniformly bounded for sufficiently large $\beta$, then since $\overline{M_{a,i;b,j}^{m,k}(\bar u)}$ is also bounded by Proposition~\ref{prop:product-matrix}, the $m$-th component of the right-hand side of equation~\eqref{eq:hodge-ode} is $O(|\tau-u|^{-3/2})$.
Integrating this bound vertically downward from $u_\beta$ shows that the difference between the value at $u_\beta$ and the limit is $O(\beta^{-1/2})$. The integral over the entire horizontal line $\operatorname{Im}u=-\beta$ is also $O(\beta^{-1/2})$, so the same estimate holds independently of the real part. These estimates are uniform on each compact set of values of $(\tau,h_1,\dotsc,h_m)$ in the theta basis.

Substituting the holomorphic $h(\tau,t)$ and setting $u=\bar\tau$ gives equation~\eqref{eq:hodge-anomaly}.
By the identity theorem, the holomorphic extension of any completion satisfying equation~\eqref{eq:hodge-anomaly} also satisfies equation~\eqref{eq:hodge-ode}. Since the right-hand side involves only components of lower height, the holomorphic limit uniquely determines the solution in order of increasing height.
\end{proof}

\subsection{Completion of the product of lifts}

Let $\tau\in\HH$, $u\in\HH^-$, and $h\in W_\tau$, and set $T=\tau-u$ and $Y=T/(2\ii)$.
For each $M\ge0$, write $J_M$ for the differential of $h_{\le M}\mapsto\mathcal H_{\tau,u}(h)_{\le M}$.
On the right-hand side of equation~\eqref{eq:harmonic-basis-change}, replace $\bar\tau$ by $u$ and use this $J_M$. By triangularity in Theorem~\ref{thm:wall-anomaly}, these matrices are compatible with restriction in $M$ and define a filtration-preserving isomorphism $B_{\tau,u}(h):S_\tau\xrightarrow{\sim}S_\tau$.
At $u=\bar\tau$, its restriction to $S_{\le M}(\tau)$ is $B_{\le M}(h)$.

For $c\in W_\tau$, define a linear map $\cR_{\tau,u}(c):S_\tau\to S_\tau$ as follows. Its components between positive heights are given by $(d_c\mathcal Q_{\tau,u})^{\mathsf T}$ at each finite stage.
For $m>0$, let its $S_m(\tau)\to S_0(\tau)$ component be $mc_m/(8\pi\ii Y^2)$, and let it vanish on $S_0(\tau)$. At $u=\bar\tau$, we obtain the component formula given by replacing $\widehat h_{m,k}$ with $c_{m,k}$ in equation~\eqref{eq:intro-anomaly-conn}.

\begin{corollary}[Holomorphic anomaly equation for the product]\label{thm:germ-anomaly}
Let $a,b\ge1$, and suppose that each theta component of $h(\tau,t)\in W_\tau$ is holomorphic on an open set $U\subset\HH\times\C^r$. Assume that at each point $\rho_{a+b}$ is an isomorphism for the formal neighborhood satisfying $w_\tau(\mathfrak X)=h(\tau,t)$, and that each component of the product $\alpha=\alpha_{a,b}$ is also holomorphic on $U$.
Set $c=\mathcal H_{\tau,\bar\tau}(h)$ and $\cR=\cR_{\tau,\bar\tau}(c)$.
The product $\widehat\alpha=\widehat\alpha_{a,b}$ defined by harmonic lifts is given by
\[
  \widehat\alpha=B_{\le a+b}(h)\circ\alpha\circ(B_{\le a}(h)^{-1}\otimes B_{\le b}(h)^{-1}).
\]
Moreover, $\widehat\alpha$ is the unique completion of $\alpha$ satisfying the following equation.
\[
 \partial_{\bar\tau}\widehat\alpha
   =\widehat\alpha\circ(\cR\otimes1+1\otimes\cR)-\cR\circ\widehat\alpha .
\]
For $\ell\ge1$, the component of degree $-\ell$ is the restriction of equation~\eqref{eq:intro-anomaly-prod} to $S_{\le a}(\tau)\otimes S_{\le b}(\tau)$.
\end{corollary}

\begin{proof}
The formula for the product follows from the definitions of the two lifts and $p^{\mathrm{harm}}_{\le M}=B_{\le M}(h)p^{\mathrm{wall}}_{\le M}$.
Set $B=B_{\tau,u}(h)$ and $\tilde c=\mathcal H_{\tau,u}(h)$, and obtain a holomorphic extension by replacing each $B_{\le j}(h)$ in the formula for the product by the restriction of $B$ to $S_{\le j}(\tau)$.
At each finite stage equation~\eqref{eq:hodge-ode} gives $\partial_u J_M=(d_{\tilde c}\mathcal Q_{\tau,u})J_M$, and
$J_M\mathcal E_M(h)=\mathcal E_M(\tilde c)$ and $\partial_u(1/(2\pi\ii T))=-1/(8\pi\ii Y^2)$ give $\partial_u B=-\cR_{\tau,u}(\tilde c)B$, including the row of height zero.
Differentiating the formula for the product with respect to $u$ and setting $u=\bar\tau$ gives the asserted equation.
At each height the holomorphic limit of $\mathcal H_{\tau,u}$ is the identity coefficientwise, so the holomorphic limit of $B$ is also the identity.
Conversely, composing the holomorphic extension of any completion satisfying the same equation with $B^{-1}$ on the output and $B$ on both inputs gives a map whose $u$-derivative vanishes and which therefore equals $\alpha$ by the holomorphic limit.
\end{proof}

\section{Lattices and log Gromov--Witten series of square-zero Looijenga pairs}\label{sec:looijenga}

\subsection{Tropicalization and log Gromov--Witten invariants}\label{subsec:tropicalization}

We write $D_0,\dotsc,D_{n-1}$ for the boundary components of a square-zero Looijenga pair $(Y,D)$ in order along the orientation.
Since $D$ is nef and $D^2=0$, we have $D\cdot D_i=0$ for each component, and $D_i^2=-2$ when $n\ge2$. When $n=1$, the normal bundle of the normalization map $\PP^1\to Y$ has degree $D^2-2=-2$ \cite[\S 1.2]{GHK15Mirror}.

We write $\mathcal B$ for the tropicalization and $\mathcal B(\Z)$ for the set of its integral points. Following Gross, Hacking, and Keel \cite[arXiv v1, just before and in the proof of Lemma 1.5]{GHK15Mirror}, we identify the universal cover of $\mathcal B\setminus\{0\}$ with $\R\times\R_{>0}$.
For $i\in\Z$, set $v_i=(i,1)$. The ray through $v_i$ corresponds to $D_{i\bmod n}$, and consecutive vectors $v_i,v_{i+1}$ span a two-dimensional cone.
The deck transformation group is generated by $(x,t)\mapsto(x+nt,t)$. Writing $[m,j]$ for the image of the lattice point $(j,m)$, we have $[m,j]=[m,j']\iff j\equiv j'\pmod{nm}$. Letting $\kappa=\gcd(m,j)$, the primitive generator of the ray through $[m,j]$ is $[m/\kappa,j/\kappa]$.

Choose a strictly convex rational polyhedral cone that lies in the half-space $\{\beta\in\Pic(Y)\otimes\R\mid D\cdot\beta\ge0\}$ and contains all effective curve classes, and let $P$ be its monoid of lattice points \cite[Example 3.6]{GHK15Mirror}.
We write $\C[[P]]$ for the completion of $\C[P]$ with respect to the ideal generated by the nonconstant monomials. When we write an element of it as $\sum_{\beta\in\Pic(Y)}a_\beta\mathsf z^\beta$, we have $a_\beta=0$ for $\beta\notin P$.

For genus-$0$ stable log maps to $(Y,D)$ with one marked point, let $p\in\mathcal B(\Z)\setminus\{0\}$ be the contact vector at the marked point \cite[\S 2.2]{Bousseau20}. If a lift of $p$ is $av_i$, the contact order along $D_{i\bmod n}$ is $a$. If $a,b>0$ and the lift is $av_i+bv_{i+1}$, the contact orders along the two branches at the corresponding node are $a,b$, respectively.
For a prescribed curve class $\beta\in\Pic(Y)$, the moduli space of these maps has virtual dimension $0$ \cite[\S 4.1]{Bousseau20}.
We define the log Gromov--Witten invariant $N_{p,\beta}\in\Q$ as the degree of the virtual fundamental class of this space.
We define the generating series $h_p\in\C[[P]]$ by
\begin{equation}\label{eq:wall-series}
  h_p=\sum_{\beta\in\Pic(Y)}N_{p,\beta}\,\mathsf z^\beta.
\end{equation}

Let $u$ be the primitive generator of a rational ray $\mathfrak d$. Gross, Hacking, and Keel blow up nodes as needed and define the wall function $f_{\mathfrak d}$ using invariants relative to the boundary component corresponding to $\mathfrak d$ \cite[Definition 3.3]{GHK15Mirror}. Summing the relative invariants of contact order $\kappa$ over the curve classes that push forward to $\beta$ on $Y$ gives $N_{\kappa u,\beta}$ \cite[Lemma 4.3]{Bousseau20}. The canonical scattering diagram defined by these wall functions is consistent \cite[Theorem 3.8]{GHK15Mirror}.
The theta elements $\vartheta_i$ ($i\in\mathcal B(\Z)$) form a topological basis of a commutative $\C[[P]]$-algebra, and the structure constants $\alpha_{i,j;k}$ are given by sums over pairs of broken lines \cite[Theorems 0.1, 2.34]{GHK15Mirror}. For $n=1,2$, we subdivide the boundary and sum the terms pushing forward to the same curve class \cite[\S 6.2]{GHK15Mirror}.

\subsection{Lattices, deformation types, and translations}\label{subsec:lattice-types}

By Sakai's description of the Picard lattice \cite[Propositions 2, 8, \S 4]{Sakai01}, $\rk\Pic(Y)=10$, and $D^\perp/\Z D$ with the sign of the intersection form reversed is isometric to $E_8$.
Since $Y$ is not minimal, it contains a $(-1)$-curve. In the computations of Sections~\ref{sec:looijenga} and~\ref{sec:convergence}, we choose one such curve $O$ and label the components starting from the one meeting $O$. Since $O\cdot D=1$, the class $D$ is primitive and $O\cdot D_i=\delta_{i0}$.
Equip $M=D^\perp/\Z D$ with $(\bar x,\bar y)=-x\cdot y$. In computations using $O$, we identify $M$ with $\langle O,D\rangle^\perp$ via $\bar x\mapsto x-(x\cdot O)D$.

Let $A$ be the lattice in $M$ spanned by the images of all boundary components. Since $\sum_i D_i=D$, it is generated by the images of $D_1,\dotsc,D_{n-1}$. Since $A\cong A_{n-1}$ ($A=0$ when $n=1$), we have $1\le n\le9$.
Letting $K\subset\Pic(Y)$ be the lattice of classes orthogonal to every $D_i$, under the above identification we have
\[
  R=K/\Z D\cong K\cap O^\perp=A^\perp\cap M,\qquad B(\bar x,\bar y)=-x\cdot y.
\]
Hence $(R,B)$ is a positive-definite even lattice of rank $9-n$.

There are $10$ deformation types of square-zero Looijenga pairs \cite[Theorem 4.8]{Lutz24}, and for $n\ge2$ they are classified by the Weyl group orbits of embeddings $A_{n-1}\hookrightarrow E_8$ \cite[Propositions 9.15, 9.16]{Friedman16}.
Let $\bar A=(A\otimes\Q)\cap M$ be the saturation of $A$, and set $s=[\bar A:A]$.
For $n\ne8$ there is a single deformation type for each $n$, while for $n=8$ there are two, corresponding to $s=1,2$.
For $n=1,2,3,4$, the lattice $R$ is $E_8,E_7,E_6,D_5$, respectively \cite[Tables 3, 4]{Sakai01}.

For $\eta\in K$, define the translation $t_\eta$ on $\Pic(Y)$ by Kac's formula \cite[p.~177]{Sakai01},
\begin{equation}\label{eq:eichler-translation}
  t_\eta(x) = x + (x \cdot D)\eta - \left(x \cdot \eta + \frac{1}{2}(x \cdot D)\eta^2\right) D.
\end{equation}
We write $\Adm_Y$ for the group of isometries of $\Pic(Y)$ fixing each $D_i$.
The map $t_\eta$ fixes each $D_i$ and satisfies $t_{\eta+D}=t_\eta$ and $t_\eta t_{\eta'}=t_{\eta+\eta'}$.
Since the image of $t_\eta(O)-O$ in $R$ is $\bar\eta$, the assignment $\bar\eta\mapsto t_\eta$ defines an injective homomorphism $R\hookrightarrow\Adm_Y$.

\begin{definition}\label{def:boundary-degree}
Define the \emph{boundary degree} of a curve class $\beta\in\Pic(Y)$ by $\partial\beta=(\beta\cdot D_i)_{0\le i<n}\in\Z^n$.
Let $\delta\in\Z^n$ and $F=\sum_{\beta\in\Pic(Y)}a_\beta\mathsf z^\beta\in\C[[P]]$.
We call $F$ a \emph{homogeneous series of boundary degree $\delta$} if $\partial\beta=\delta$ whenever $a_\beta\ne0$.
We say that $F$ is \emph{translation-invariant} if $a_{t_v\beta}=a_\beta$ for all $\beta\in\Pic(Y)$ and $v\in R$.
\end{definition}

\begin{proposition}[Translation invariance]\label{prop:sq0-lattice}
The generating series $h_p$ and the structure constants $\alpha_{i,j;k}$ are translation-invariant.
\end{proposition}

\begin{proof}
Since $D$ is nef, any class $E$ satisfying $E^2=K_Y\cdot E=-1$ has $D\cdot E=1$ and is therefore effective \cite[Lemma 2.13]{GHK15Moduli}.
Hence $\Adm_Y$ preserves the component $x^2>0$, $x\cdot D>0$ of the positive cone as well as the set of inequalities $x\cdot E\ge0$ for all such $E$.
Thus $\Adm_Y$ is realized as the monodromy group of an analytic family of Looijenga pairs \cite[Definitions 1.7, 4.2, Theorem 5.15]{GHK15Moduli}.
Since monodromy preserves each $D_i$ and the orientation of the cycle, it fixes the contact vector $p$. Deformation invariance in log Gromov--Witten theory \cite{GS13} gives $N_{p,t_v\beta}=N_{p,\beta}$. Hence both $h_p$ and the structure constants given by sums over pairs of broken lines are translation-invariant.
\end{proof}

\subsection{The height filtration and the section ring of an elliptic curve}\label{subsec:height-filtration}

Set $d(\beta)=D\cdot\beta$. Since $d(O)=1$ implies $\Pic(Y)=D^\perp\oplus\Z O$, setting $u(\chi)=\chi(O)$ gives an isomorphism
\[
  (\operatorname{res},u):\cT_{\Pic(Y)}\xrightarrow{\sim}\cT_{D^\perp}\times\C^\times
\]
of principal $\C^\times$-bundles. Hence $\mathcal P_r=\cO_{\cT_{D^\perp}}u^r$. Replacing $O$ by $O'$ gives $u'(\chi)=\chi(O'-O)u(\chi)$, and since $O'-O\in D^\perp$, the ratio of the coordinates is the pullback of a unit on the base.

Let $e_0,\dotsc,e_{n-1}$ be the standard basis of $\Z^n$, and read the indices modulo $n$.
Define $\omega:\mathcal B(\Z)\to\Z^n$ by $\omega(0)=0$ and $\omega([m,j])=ae_i+be_{i+1}$. Here we write $(j,m)=av_i+bv_{i+1}$ ($a,b\in\Z_{\ge0}$). Since consecutive $v_i,v_{i+1}$ form a lattice basis and the deck transformation sends $i$ to $i+n$, the value is uniquely determined.

\begin{lemma}[Boundary degree]\label{lem:weights}
The generating series $h_p$ and the structure constant $\alpha_{i,j;k}$ are homogeneous of boundary degrees $\omega(p)$ and $\omega(i)+\omega(j)-\omega(k)$, respectively.
\end{lemma}

\begin{proof}
If $N_{p,\beta}\ne0$, then $\beta\cdot D_i$ equals the sum of the contact orders along the branches of $D_i$ through the image of the marked point \cite[Corollary 2.30]{ACGS25}.
Hence $\partial\beta=\omega(p)$.
Under the torus action of Gross, Hacking, and Keel, the weight of $\vartheta_i$ is $\omega(i)$ and the weight of $\mathsf z^\beta$ is $\partial\beta$ \cite[Theorem 5.2]{GHK15Mirror}.
Comparing the weights of the product $\vartheta_i\vartheta_j$ and each term $\mathsf z^\beta\vartheta_k$ yields $\partial\beta=\omega(i)+\omega(j)-\omega(k)$.
\end{proof}

The sums of the components of $\partial\beta$ and $\omega(i)$ are $d(\beta)$ and $\operatorname{ht}(i)$, respectively.
Thus $d(\beta)=\operatorname{ht}(i)$ in each term of $h_i$, and for points $i,j,k$ of heights $a,b,c$ we have $d(\beta)=a+b-c$ in each term of $\alpha_{i,j;k}$. Since $d(P)\subset\Z_{\ge0}$, we have $\alpha_{i,j;k}=0$ if $c>a+b$, so the submodules spanned over $\C[[P]]$ by the theta elements of height at most $m$ form a multiplicative filtration.

Writing $\varphi_m(r)=\varphi(r,m)$, define the map $\varphi:\R\times\R_{>0}\to\Pic(Y)\otimes\R$ that is linear on each cone by
\begin{equation}\label{eq:lambda-rec}
  \varphi_1(0)=\varphi_1(1)=0,\qquad
  \varphi_1(i-1)+\varphi_1(i+1)-2\varphi_1(i)=D_{i\bmod n}\quad(i\in\Z).
\end{equation}
Since consecutive $v_i,v_{i+1}$ form a lattice basis, the values at lattice points lie in $\Pic(Y)$.

We write $-(r,c)$ for the velocity of each segment of a broken line, and call $(r,c)\in\Z^2$ the \emph{exponent} of that segment \cite[(2.1), Definition 2.16]{GHK15Mirror}.
On the universal cover, we use the presentation in which $\varphi=0$ on the cone spanned by $v_0,v_1$, and write $\mathsf z^\beta x_0^r w_0^{-c}$ for the monomial corresponding to a curve class $\beta$ and exponent $(r,c)$.
Then the initial term of a broken line with initial exponent $(j,m)$ is $\mathsf z^{\varphi_m(j)}x_0^jw_0^{-m}$.
We complete $\C[P][x_0^{\pm1}]$ with respect to the ideal generated by the nonconstant curve monomials.
In this ring, for a point $[m,j]$ of height $m>0$, set
\[
 \Theta_{m,j}=\sum_{r\equiv j\bmod nm}\mathsf z^{\varphi_m(r)}x_0^r.
\]
By equation~\eqref{eq:lambda-rec}, $\varphi_m(r)$ is a nonnegative integer combination of boundary components with sum of coefficients tending to infinity as $|r|\to\infty$, so the sum is finite in each quotient ring.
The contribution of the straight broken lines is $\Theta_{m,j}w_0^{-m}$. We write $\Theta_{m,j}(\chi,x_0)$ for the series obtained by evaluating each term at $\chi\in\cT_{\Pic(Y)}$. Since $D_i\in D^\perp$, each coefficient depends only on $\operatorname{res}(\chi)$.

When $D$ is an elliptic fiber, Gross, Hacking, and Keel \cite[arXiv v1, \S 0.2, pp.~6--7]{GHK15Mirror} observed that the cone over the Tate curve appears at the boundary of the parameter space and that the theta elements restrict to classical theta functions.

\begin{proposition}[Straight terms and the section ring of an elliptic curve]\label{prop:leading-tate}
Let $\chi\in\cT_{\Pic(Y)}$ and $q=\chi(D)$. Define the line bundle $L_\chi$ on $\C^\times/q^\Z$ by $(x_0,w_0)\sim(qx_0,cx_0^{-n}w_0)$, where $c=\chi(\varphi_1(n))^{-1}$.
Write $\bar\vartheta_{[m,j]}$ for the image of $\vartheta_{[m,j]}$ in the associated graded algebra of the height filtration. The structure constants of this algebra are series with exponents in $D^\perp$ and converge absolutely and locally uniformly on $\cT_{D^\perp}$. The graded $\C$-algebra whose structure constants are the sums of these series at $\operatorname{res}(\chi)$ is isomorphic to the section ring of $L_\chi$ via $\bar\vartheta_{[m,j]}\mapsto\Theta_{m,j}(\chi)$ for $m>0$. Here $\Theta_{m,j}(\chi)$ is the section represented by $\Theta_{m,j}(\chi,x_0)$.
\end{proposition}

\begin{proof}
There are $nm$ points of height $m>0$. Since the height of a broken line drops at each bend, for $a,b>0$ only pairs of straight broken lines contribute to the highest degree $a+b$ of the product \cite[Theorem 2.34]{GHK15Mirror}.
The $\bar\vartheta_{[a+b,k]}$ component of $\bar\vartheta_{[a,i]}\bar\vartheta_{[b,j]}$ is the sum, over $(r,r^{\prime})\in\Z^2$ satisfying $r\equiv i\bmod na$, $r^{\prime}\equiv j\bmod nb$, and $r+r^{\prime}=k$, of the terms
$\mathsf z^{\varphi_a(r)+\varphi_b(r^{\prime})-\varphi_{a+b}(k)}$.

By equation~\eqref{eq:lambda-rec}, $\varphi_1(i+n)-\varphi_1(i)=\varphi_1(n)+iD$.
Hence $\varphi_m(r+nm)-\varphi_m(r)=m\varphi_1(n)+rD$, and therefore
\begin{equation}\label{eq:A-h-quasi}
  \chi(\varphi_m(r+nm))=c^{-m}q^r\chi(\varphi_m(r)).
\end{equation}
Replacing $r$ by $r+knm$ multiplies the coefficient by $c^{-km}q^{kr+nmk(k-1)/2}$.
Hence $\Theta_{m,j}(\chi,x_0)$ converges absolutely and locally uniformly on $\cT_{D^\perp}\times\C^\times$.
Since the Laurent coefficients of a holomorphic function satisfying $f(qx_0)=c^m x_0^{-nm}f(x_0)$ satisfy the same recurrence, these $nm$ series form a basis of $H^0(\C^\times/q^\Z,L_\chi^m)$ \cite[\S 5]{Mumford72}.
The series defining the above structure constant evaluated at $\chi$ is the coefficient of $x_0^k$ in $\Theta_{a,i}(\chi,x_0)\Theta_{b,j}(\chi,x_0)$ divided by $\chi(\varphi_{a+b}(k))$, so it converges absolutely and the correspondence preserves multiplication.
\end{proof}

\subsection{Orbits of curve classes and one-variable generating series}\label{subsec:orbit-decomp}

Adding $D$ to a curve class does not change its boundary degree. To extract the exponent of the formal monomial $q=\mathsf z^D$, define $\deg:\Pic(Y)\to\Z$ by $\deg\beta=(O+D)\cdot\beta$.
Since $D$ is nef and $(O+D)\cdot O=0$, the degree of every effective curve class is nonnegative.
Setting $\Lambda=\ker\deg$, since $\deg D=1$ we have
\[
  \Pic(Y)=\Z D\oplus\Lambda,\qquad
  \mathsf z^\beta=q^{\deg\beta}\mathsf z^{\beta-(\deg\beta)D}.
\]
Evaluation at $\chi\in\cT_{\Pic(Y)}$ sends $q$ to $\chi(D)$. Writing $q$ for this value as well and extending $\rho=\chi|_\Lambda$ to $\Pic(Y)$ by $\rho(D)=1$, we have $\chi(\beta)=q^{\deg\beta}\rho(\beta)$.

We identify $R$ with $K\cap O^\perp$. For each $\beta\in\Pic(Y)$, define $\xi_\beta\in R^\vee$ by $B(\xi_\beta,v)=-\beta\cdot v$.

\begin{proposition}[Orbit decomposition of curve classes]\label{prop:orbit-decomp}
Let $F=\sum_{\gamma\in\Pic(Y)}a_\gamma\mathsf z^\gamma\in\C[[P]]$ be a translation-invariant homogeneous series of boundary degree $\delta$, and let $m=\sum_i\delta_i>0$.
Let $\lambda\in R^\vee/mR$. If there exists a class $\gamma$ with $a_\gamma\ne0$ and $[\xi_\gamma]=\lambda$, then among such classes there is a class $\beta$ of minimal self-intersection, unique up to translation, such that
\begin{equation}\label{eq:orbit-integer}
  \sum_{[\xi_\gamma]=\lambda}a_\gamma\mathsf z^\gamma
  =\left(\sum_{j\ge0}a_{\beta+jD}q^j\right)
   \sum_{v\in R}\mathsf z^{t_v\beta}.
\end{equation}
In particular, $F\in\C[\Lambda]((q))$.
A necessary and sufficient condition for $F$ to converge absolutely and locally uniformly on $\cT_{\Pic(Y)}$ is that each generating series $\sum_{j\ge0}a_{\beta+jD}q^j$ obtained in this way has radius of convergence at least $1$.
\end{proposition}

\begin{proof}
Let $[\xi_\beta]=[\xi_\gamma]=\lambda$ and $a_\beta a_\gamma\ne0$.
Since $\beta\cdot D=m$, equation~\eqref{eq:eichler-translation} gives $\xi_{t_v\beta}=\xi_\beta+mv$.
Setting $v=(\xi_\gamma-\xi_\beta)/m\in R$, the difference $\gamma-t_v\beta$ lies in $K=\Z D\oplus R$ and is orthogonal to $R$.
Hence we can write $\gamma=t_v\beta+jD$ ($j\in\Z$) uniquely, and $\gamma^2=\beta^2+2mj$.

By translation invariance, $a_{\beta+jD}=a_\gamma\ne0$, so $\beta+jD\in P$.
Since the cone defining $P$ is strictly convex and $D\in P$, the integer $j$ is bounded below, which determines a unique orbit of minimal self-intersection.
Choosing $\beta$ to be a representative of this orbit gives $j\ge0$ and yields equation~\eqref{eq:orbit-integer}.
By equation~\eqref{eq:eichler-translation},
\[
 \deg(t_v\beta)=\deg\beta+B(\xi_\beta,v)+\frac{m}{2}B(v,v),\qquad
 \rho(t_v\beta)=\rho(\beta)\rho(v)^m .
\]
Since $B$ is positive definite, only finitely many pairs $(j,v)$ contribute up to any given degree.
Each term of the second factor decays uniformly like a Gaussian on compact subsets of $\cT_{\Pic(Y)}$, and distinct $(j,v)$ give distinct curve classes, which yields the conclusion.
\end{proof}

Let $m>0$. By Proposition~\ref{prop:sq0-lattice} and Lemma~\ref{lem:weights}, the generating series of height $m$ and the structure constants of level $m$ satisfy the hypotheses of Proposition~\ref{prop:orbit-decomp}.
Since only effective curve classes contribute to the generating series, we have $h_{[m,j]}\in\C[\Lambda][[q]]$.

\subsection{Generating series of height \texorpdfstring{$1$}{1} and convergence}

Let $0\le j<n$. Any class contributing to the generating series $h_{[1,j]}$ satisfies $\beta\cdot D_i=\delta_{ij}$ (Lemma~\ref{lem:weights}).
To describe such classes by sections, we deform $(Y,D)$ to a pair consisting of a rational elliptic surface $X\to\PP^1$ and a type $I_n$ fiber $D$.
For each $n$ there exists an example whose other singular fibers are $\nu=12-n$ fibers of type $I_1$ \cite[\S 4, p.~210]{Miranda90}, and for $n=8$ such examples exist in both deformation types \cite[\S\S 7.1, 7.2]{DoranThompson18}.
Hence, by the classification in Section~\ref{subsec:lattice-types}, we can choose such an $X$ in every deformation type. We identify $\Pic(Y)$ with $\Pic(X)$ along the deformation.

\begin{proposition}[Expression of curve classes by sections]\label{prop:specialization}
If $\beta\in\Pic(X)$ satisfies $\beta\cdot D_i=\delta_{ij}$, then there exists a unique section $P$ meeting $D_j$ such that
$\beta=P+((\beta^2+1)/2)D$. In particular, $O$ is a section.
\end{proposition}

\begin{proof}
Since the restriction of $\beta$ to the generic fiber has degree $1$, it determines a unique rational point, which extends to a section $P$.
The difference $\beta-P$ is the class of a vertical divisor, and since all fibers other than $D$ are irreducible, we can write $\beta-P=\sum_i a_iD_i$.
If $P$ meets $D_k$, then $\delta_{ij}-\delta_{ik}=a_{i-1}-2a_i+a_{i+1}$.
Multiplying by $i$ and summing modulo $n$ gives $j=k$, and hence $a_i$ is constant.
Since $P^2=-1$, we obtain $a_i=(\beta^2+1)/2$.
\end{proof}

\begin{proposition}[Generating series of height $1$]\label{prop:section-series}
Summing over all sections $P$ meeting $D_j$, we have
\[
  h_{[1,j]}=\left(\sum_P\mathsf z^P\right)\prod_{\ell\ge1}(1-q^\ell)^{-\nu},
\]
and this series converges absolutely and locally uniformly on $\cT_{\Pic(Y)}$.
\end{proposition}

\begin{proof}
By Proposition~\ref{prop:specialization}, every class contributing to $h_{[1,j]}$ can be written as $P+dD$ for a section $P$ and an integer $d$. By deformation invariance and the comparison in Section~\ref{subsec:tropicalization}, $N_{[1,j],P+dD}$ equals the relative invariant of contact order $1$ along $D_j\setminus\operatorname{Sing}D$. Its target is the open surface obtained from $X$ by removing the nodes of $D$ and all boundary components other than $D_j$ \cite[Definition 3.1, Lemma 3.2]{GHK15Mirror}.
The unique horizontal component of a genus-$0$ stable map in class $P+dD$ maps isomorphically onto $P$. The images of vertical components are contained in singular fibers, and their multiplicities are bounded by the intersection number with an ample divisor.
Hence there are only finitely many image cycles in the Chow variety \cite[Corollary 13.11]{Rydh08}, and the locus with no curve components in $D$ is open and closed.
On this locus, the transverse intersection point of $P$ and $D_j$ is the unique contact point. Conversely, if the target of a relative stable map is expanded, then since $D_j\setminus\operatorname{Sing}D\simeq\C^\times$, the image in each level is contained in a single fiber.
Since the contact order is $1$, the map to that fiber is an isomorphism, and no tree consisting solely of contracted components can be attached. Then the scaling of the target remains as an automorphism, contradicting stability.
Hence the morphism forgetting the marked point is an isomorphism from the space of relative stable maps onto the open and closed locus above.
Letting $p$ be the contact point of $g: C\to X$, the two-term complex $[T_pC\xrightarrow{\mathrm dg} N_{D_j/X}|_{g(p)}]$ added to the virtual tangent complex by the marked point and the contact condition is acyclic by transversality \cite{Li01,Li02}.
Thus the ordinary and relative virtual fundamental classes coincide on this open and closed locus.

Fix the degree of the vertical components over each of the remaining $\nu$ fibers of type $I_1$. By partial normalization at the attachment points along the section, the virtual degree on this open and closed locus is the product of the local contributions of the individual fibers \cite[Lemma 5.4, Remark 5.5]{BryanLeung00}. Since $N_{P/X}\cong\cO_{\PP^1}(-1)$, the local contribution is the number of partitions of that degree \cite[Lemmas 5.6--5.8, \S 6]{BryanLeung00}.
Hence $d\ge0$, and multiplying the generating series of the individual fibers yields the claimed product expression. Convergence follows from Proposition~\ref{prop:orbit-decomp}.
\end{proof}

\section{Convergence and construction of the mirror family}\label{sec:convergence}

\subsection{Convergence of sums over broken lines}

We call $p/t$ the slope of a point $(p,t)$ on the universal cover. Let $m>0$ and $\mu\in\R\setminus\Q$.
We represent the theta element $\vartheta_{[m,j]}$ as the sum $\vartheta_{[m,j]}^\mu$ over broken lines with endpoint $(\mu,1)$ \cite[Definition 2.24]{GHK15Mirror}. The contribution of each broken line is the term attached to its final segment.

Lift a wall $\mathfrak d$ to the universal cover, and let $(j_0,m_0)$ be its primitive generator and $s=j_0/m_0$ its slope.
When a segment of exponent $(u,v)$ bends at this wall, its term is multiplied by a nonconstant term in the expansion of
\[
 f_{\mathfrak d}(T_s)^{|m_0u-j_0v|},\qquad
 T_s=\mathsf z^{-\varphi_{m_0}(j_0)}x_0^{-j_0}w_0^{m_0}
\]
\cite[Definitions 2.16, 3.3]{GHK15Mirror}.

Let $(m\sigma,m)$ be the initial exponent of a broken line. Here $m\sigma\equiv j\bmod nm$.
Let $s_i$ be the slope of the wall at the $i$-th bend, and let $d_i$ be the $w_0$-degree of the term multiplied there.
Let $(r,c)$ be the exponent of the final segment, and write $\mathsf z^\gamma$ for the factor arising from the initial term and the powers of each $T_{s_i}$; then
\[
 (r,c)=(m\sigma,m)-\sum_i d_i(s_i,1),\qquad
 \gamma=\varphi_m(m\sigma)-\sum_i\varphi_{d_i}(d_i s_i).
\]

\begin{lemma}[Slopes and terminal exponent of a broken line]\label{lem:broken-energy}
If we set $\alpha=|r-c\mu|$ and $\beta=|\sigma-\mu|$, then $\alpha>0$ and
\[
  m\sigma^2-\sum_i d_i s_i^2 \ge 2\mu r-c\mu^2+\alpha\beta \ge 2\mu r-c\mu^2+\frac{\alpha^2}{m}.
\]
\end{lemma}

\begin{proof}
On a segment of exponent $(u,v)$, since $(p',t')=-(u,v)$, the quantity $tu-pv$ is constant, and across a wall the change in the exponent is parallel to the position, so this value does not change.
If this constant were zero, then $(p/t)'=-(tu-pv)/t^2=0$, so the slope could not go from the initial rational number $\sigma$ to the terminal irrational number $\mu$.
Hence $\alpha>0$, and the slope changes monotonically. Since each $s_i$ lies between $\sigma$ and $\mu$, we have $\alpha=m\beta-\sum_i d_i|s_i-\mu|\le m\beta$.
Subtracting $2\mu r-c\mu^2$ from the left-hand side gives $m\beta^2-\sum_i d_i|s_i-\mu|^2\ge \alpha\beta$, which yields the claim.
\end{proof}

Let $\mathcal O_q$ be the set of all elements of $\C[\Lambda][x_0^{\pm1}]((q))$ that remain in the same ring when $x_0$ is replaced by $q^kx_0$ for every $k\in\Z$. This is a subring closed under $x_0\partial_{x_0}$.

\begin{proposition}[Sums over broken lines]\label{prop:broken-sum}
For an integer $c\le m$, the coefficient of $w_0^{-c}$ in $\vartheta_{[m,j]}^\mu$ belongs to $\mathcal O_q$.
If all generating series $h_{\kappa u}$ of height at most $m-c$ converge absolutely and locally uniformly on $\cT_{\Pic(Y)}$, then the sum over broken lines giving this coefficient also converges absolutely and locally uniformly on $\cT_{\Pic(Y)}\times\C^\times$.
\end{proposition}

\begin{proof}
Let $a\ge1$. From $\deg D_i=\delta_{i0}$ and equation~\eqref{eq:lambda-rec}, we have $\deg\varphi_a(j)=0$ for $0\le j\le na$.
Since $\deg\varphi_a(j+na)-\deg\varphi_a(j)=j$, setting $k=\lfloor j/(na)\rfloor$ gives
\[
 \deg\varphi_a(j)=kj-\frac{na}{2}k(k+1)
 =\frac{j^2}{2na}-\frac{j}{2}+O(na).
\]
Therefore $\deg\gamma=(m\sigma^2-\sum_i d_i s_i^2)/(2n)-r/2+O_{m,c,n}(1)$.
With $c$ fixed, since $r\in\Z$, the quantity $\alpha=|r-c\mu|>0$ has a positive lower bound.
By Lemma~\ref{lem:broken-energy} and $\alpha\beta\ge\alpha^2/(2m)+\alpha\beta/2$, we have $\deg\gamma\ge\varepsilon(r^2+|\sigma|)-C$ for some $\varepsilon>0$ and $C$.

There are at most $m-c$ bends. Each $s_i$ lies between $\sigma$ and $\mu$, and its denominator is at most $m-c$.
Therefore, for each initial exponent, the number of bending patterns is bounded by a polynomial in $1+|\sigma|$.
At each bend, $|m_0u-j_0v|=O(1+|\sigma|)$, and the degree of $T_s$ needed in the expansion is at most $m-c$, so the binomial coefficients are likewise bounded by a polynomial.
Since $h_{\kappa u}$ contains no negative powers of $q$, for every $\ell\in\Z$ the degree after $x_0\mapsto q^\ell x_0$ is at least $\varepsilon(r^2+|\sigma|)+\ell r-C$. Therefore only finitely many broken lines contribute in degree at most any given bound, and the coefficient belongs to $\mathcal O_q$.

Next we estimate $\chi(\gamma)x_0^r=q^{\deg\gamma}\rho(\gamma)x_0^r$.
By the recurrence relation for $\varphi_a$, the class $\varphi_a(j)-(j/n)\varphi_1(n)$ modulo $\Q D$ depends only on $j\bmod na$.
Therefore $\gamma-(r/n)\varphi_1(n)$ takes only finitely many values modulo $\Q D$, and on compact sets we have $|\rho(\gamma)x_0^r|\le e^{C'(1+|r|)}$.
There are only finitely many generating series $h_{\kappa u}$ of height at most $m-c$, and by assumption each converges absolutely and locally uniformly. By the lower bound on $\deg\gamma$, the sum over $r,\sigma$ also converges absolutely and locally uniformly.
\end{proof}
By Propositions~\ref{prop:orbit-decomp} and \ref{prop:broken-sum}, in each $w_0$-degree only finitely many terms contribute at or below any given $q$-degree. Therefore, by comparing terms for each curve class and collecting by $q$-degree, we see that the wall-crossing formula and product formula of Gross, Hacking, and Keel also hold in $\mathcal O_q((w_0))$.
\subsection{Reconstruction equations and induction}

Define the automorphism $g_0$ of $\mathcal O_q((w_0))$ over $\C[\Lambda]((q))$ by the substitution
\[
 g_0(x_0)=qx_0,\qquad g_0(w_0)=\mathsf z^{-\varphi_1(n)}x_0^{-n}w_0.
\]
Since $\varphi_m(j+nm)-\varphi_m(j)=m\varphi_1(n)+jD$, the automorphism $g_0$ sends the monomial of initial exponent $(j,m)$ to that of $(j+nm,m)$.
On $\mathcal O_q((w_0))$, let $\{F,H\}=(w_0\partial_{w_0}F)(x_0\partial_{x_0}H)-(x_0\partial_{x_0}F)(w_0\partial_{w_0}H)$, and let $\CT$ denote the coefficient of $x_0^0w_0^0$.
At a wall of slope $s=j_0/m_0$, we have $\{T_s^\kappa,x_0^rw_0^{-a}\}=\kappa(m_0r-j_0a)T_s^\kappa x_0^rw_0^{-a}$. Write $h=(h_{[m,j]})$ for the sequence of generating series and define the wall-crossing Hamiltonian $H_s$ and the ordered product $g_{\mu,h}$ by
\begin{equation}\label{eq:ghk-hamiltonian}
 H_s=\sum_{\kappa\ge1}h_{[\kappa m_0,\kappa j_0]}T_s^\kappa,\qquad
 g_{\mu,h}=\Bigl(\prod_{\mu<s\le\mu+n}^{\nearrow} E_{H_s}\Bigr)\circ g_0.
\end{equation}
When the slope of the endpoint increases from $\mu$ to $\mu+n$, the operator $E_{-H_s}$ acts at the wall of slope $s$ \cite[Definition 2.26, Theorem 3.8]{GHK15Mirror}.
On the other hand, by the deck transformation $(p,t)\mapsto(p+nt,t)$, we have $\vartheta_{[m,j]}^{\mu+n}=g_0\vartheta_{[m,j]}^\mu$.
Therefore we obtain $g_{\mu,h}\vartheta_{[m,j]}^\mu=\vartheta_{[m,j]}^\mu$.

Let $a\ge1$. The leading term of $\vartheta_{[a,i]}^\mu$ is $\Theta_{a,i}w_0^{-a}$, and $\Theta_{a,i}\in\mathcal O_q$ by Proposition~\ref{prop:broken-sum}.
By the same recurrence as in equation~\eqref{eq:A-h-quasi}, every $f\in\mathcal O_q$ satisfying $g_0(fw_0^{-a})=fw_0^{-a}$
can be written uniquely as a $\C[\Lambda]((q))$-linear combination of the $\Theta_{a,i}$.
Since $g_0$ preserves the Poisson bracket, the bracket $[\Theta_{a,i},\Theta_{b,j}]_{a,b}$ with respect to $\mathrm dx_0/x_0$ can also be expanded in the $\Theta_{a+b,k}$.

\begin{proposition}[Reconstruction equations for the generating series]\label{prop:formal-ghk}
Let $a,b>0$ and $m=a+b$. Write $g_{\mu,h}^{<m}$ for the ordered product~\eqref{eq:ghk-hamiltonian} with each $H_s$ truncated to heights less than $m$.
For $i\bmod na$ and $j\bmod nb$, if we expand
$[\Theta_{a,i},\Theta_{b,j}]_{a,b}=\sum_{k\bmod nm}A_k\Theta_{m,k}$,
then
\[
 \sum_{k\bmod nm} A_k h_{[m,k]}
 =-\CT\bigl(\Theta_{b,j}w_0^{-b}(g_{\mu,h}^{<m}-g_0)\vartheta_{[a,i]}^\mu\bigr).
\]
\end{proposition}

\begin{proof}
In Lemma~\ref{lem:wall-ct} let $R=\C[\Lambda]((q))$, $A=\mathcal O_q$, $v=w_0$, $\ell=\CT$, and $p_s=H_s$, and set
\[
 u=\vartheta_{[a,i]}^\mu,\qquad u_0=\Theta_{a,i}w_0^{-a},\qquad z=z_0=\Theta_{b,j}w_0^{-b}.
\]
The map $g_0$ preserves the degree in $w_0$, and $\CT$ annihilates brackets. Since $g_0u_0=u_0$ and $g_{\mu,h}u=u$, the left-hand side of the lemma vanishes.
Since $g_0$ preserves $z$ and the constant term, the first term on the right-hand side equals $\CT(z(g_{\mu,h}^{<m}-g_0)u)$. The second term is
$\CT(\kappa_m[\Theta_{a,i},\Theta_{b,j}]_{a,b}w_0^{-m})$.
Each residue class $k\bmod nm$ has a unique representative in $(m\mu,m\mu+nm]$, so $\CT(\kappa_m\Theta_{m,k}w_0^{-m})=h_{[m,k]}$.
Thus the second term equals $\sum_k A_k h_{[m,k]}$, and moving the first term to the other side gives the assertion.
\end{proof}

\begin{proposition}[Reduction to finitely many heights]\label{prop:conv-induction}
If for each height $m$ with $Q_m\ne0$ all $h_{[m,k]}$ converge absolutely and locally uniformly on $\cT_{\Pic(Y)}$, then all generating series and structure constants converge in the same way.
By Theorem~\ref{thm:hp0-table}, for $n\ge5$ it suffices to check height $1$.
\end{proposition}

\begin{proof}
Assume convergence of the generating series below height $m$, and suppose that $Q_m=0$.
Collect the equations of Proposition~\ref{prop:formal-ghk} for all pairs of basis elements with $a+b=m$.
Since $g_{\mu,h}^{<m}-g_0$ raises the $w_0$-degree, the drop in height of any broken line contributing to the right-hand side is at most $a+b-1$.
Hence by Proposition~\ref{prop:broken-sum}, the right-hand side is holomorphic on $\cT_{\Pic(Y)}$. The coefficient matrix is also holomorphic by the product of the $\Theta_{a,i}$ and the action of $x_0\partial_{x_0}$, and both have only finitely many negative powers of $q$.

At each $\chi\in\cT_{\Pic(Y)}$ the coefficient matrix represents $\beta_m^\vee$ for the section ring of $L_\chi$ (Proposition~\ref{prop:leading-tate}) and has rank $nm$ since $Q_m=0$.
Since there is a formal solution $(h_{[m,k]})_k$, every minor of order $(nm+1)$ of the augmented matrix has zero Laurent expansion and hence vanishes on $\cT_{\Pic(Y)}$.
Hence a unique solution exists, and by Cramer's rule it is holomorphic on $\cT_{\Pic(Y)}$ and, for fixed $\rho$, meromorphic at $q=0$.
By uniqueness over $\C((q))$, the $q$-expansion of the $k$-th component is obtained by substituting $\rho$ into $h_{[m,k]}$.
Since each coefficient is a Laurent polynomial in $\rho$, the series $h_{[m,k]}$ is the multivariable Laurent expansion of this component and converges absolutely and locally uniformly on $\cT_{\Pic(Y)}$.

For any pair of broken lines contributing to $\alpha_{[a,i],[b,j];[c,k]}$ in the product formula for theta elements \cite[Theorem 2.34, \S 6.2]{GHK15Mirror}, the sum of the terminal exponents is $(k,c)$.
Since the sum of the height drops of the two broken lines is $a+b-c$, there are only finitely many pairs of terminal heights, and the denominators of the slopes of the walls at which they bend are at most $a+b-c$.
Therefore we may use as the endpoint slope an irrational number $\mu$ such that no rational number of denominator at most $a+b$ lies between it and $k/c$ when $c>0$, and any irrational number $\mu$ when $c=0$.
Applying Proposition~\ref{prop:broken-sum} to both broken lines, the subsum with the specified sum of terminal exponents also converges absolutely and locally uniformly.
\end{proof}

\subsection{Proof of convergence by lattice enlargement}

For $n\le4$, we reduce to the case $n'\ge5$ by enlarging the lattice.
Let $M$ be an oriented lattice of rank $2$, and write $x^u$ for the basis element of the group ring $\C[M]$ corresponding to $u\in M$.
For primitive vectors $u_i$ and independent variables $t_{ij}$, attach $\prod_{j=1}^{\ell_i}(1+t_{ij}x^{u_i})$ to the incoming ray $\R_{\ge0}u_i$, and add outgoing rays following Gross, Hacking, and Keel \cite[Definition 3.21, Theorem 3.23]{GHK15Mirror} so that the scattering diagram is consistent.
Combine the outgoing walls in each direction into a single wall. Let $u_\rho$ be the primitive generator of an outgoing ray $\rho$, and write $f_{\rho,a}(t)$ for the coefficient of $x^{-au_\rho}$ ($a>0$) in its wall function and $L_{\rho,a}(t)$ for that in its logarithm.
For $0<r<1$, set $\|\sum_{\mathbf p}c_{\mathbf p}t^{\mathbf p}\|_r=\sum_{\mathbf p}|c_{\mathbf p}|r^{\sum_{ij}p_{ij}}$.

\begin{lemma}[Lattice enlargement and comparison of absolute convergence]\label{lem:cover}
Let $M\subset M'$ have index $d$, and suppose that $u_i=d_iw_i$ with $w_i$ primitive in $M'$ and $\ell_i d_i=d$.
On $M'$, attach $d_i$ independent binomials to each $w_i$, and write $L'_{\rho,a}$ for the coefficients of the logarithms.
If $\|L'_{\rho,a}\|_r<\infty$ for all $\rho,a$ and $0<r<1$, then $\|L_{\rho,a}\|_r<\infty$ as well for all such indices and radii.
\end{lemma}

\begin{proof}
In $\C[M]\subset\C[M']$, writing $u_\rho=k_\rho w_\rho$ with $w_\rho$ primitive in $M'$, we have $x^{u_\rho}=(x^{w_\rho})^{k_\rho}$.
Since $\det_M(u_\rho,v)=(k_\rho/d)\det_{M'}(w_\rho,v)$, raising the wall function to the power $k_\rho/d$ leaves the wall-crossing action on $M$ unchanged.
Since $dM'\subset M$ and a $d$-th root with constant term $1$ is unique, consistency is preserved on $M'$ as well.

For $1\le j\le\ell_i$, set $t_{ij}=s_i^{d_i}$. Since $\ell_i d_i=d$, the incoming wall function becomes
$1+s_i^{d_i}x^{d_iw_i}=\prod_{j=1}^{d_i}(1+\xi_{ij}s_ix^{w_i})$ ($|\xi_{ij}|=1$).
By uniqueness of the outgoing walls \cite[immediately after Theorem 3.23]{GHK15Mirror}, we have
$\frac{k_\rho}{d}L_{\rho,a}((s_i^{d_i})_{ij})=L'_{\rho,k_\rho a}((\xi_{ij}s_i)_{ij})$,
so the sum of absolute values on the left-hand side is also finite.

For each $a$, $f_{\rho,a}$ is a polynomial in $L_{\rho,1},\dotsc,L_{\rho,a}$, and conversely.
The coefficients of $f_{\rho,a}$ are nonnegative \cite[Proposition C.13]{GHKK18}, so no cancellation occurs when variables are grouped together.
Therefore $\|f_{\rho,a}\|_{r^{\max_i d_i}}\le\|f_{\rho,a}((s_i^{d_i})_{ij})\|_r<\infty$. Returning to the logarithm yields the conclusion.
\end{proof}

\begin{proof}[Proof of Theorem~\ref{thm:main-convergence} \textup{(1)}]
For $n\ge5$, absolute and locally uniform convergence follows from Propositions~\ref{prop:section-series} and~\ref{prop:conv-induction}.

For $n\le4$, on each surface in Table~\ref{tab:enlarged-models}, we blow up $\ell_i$ general points on the $i$-th boundary component and successively contract the $(-1)$-curves in the boundary.
By Section~\ref{subsec:lattice-types}, there is a unique deformation type for each $n$ with $1\le n\le4$.
Let $p$ be the contraction, and let $d_i$ be the multiplicity of the $i$-th component in $p^*D$.

\begin{table}[htb]
  \centering
  \caption{Number $n$ of boundary components and number $n'$ of components after lattice enlargement}
  \label{tab:enlarged-models}
  \begin{tabular}{@{}ccccccc@{}}
    \toprule
    $n$ & Starting surface & $(\ell_i)$ & $(d_i)$ & $d$ & Lattice lengths of edges & $n'$ \\
    \midrule
    $1$ & $\PP^2$ & $(6, 3, 2)$ & $(1, 2, 3)$ & $6$ & $(3, 1, 2)$ & $6$ \\
    $2$ & $\PP^2$ & $(4, 4, 2)$ & $(1, 1, 2)$ & $4$ & $(4, 2, 2)$ & $8$ \\
    $3$ & $\PP^2$ & $(3, 3, 3)$ & $(1, 1, 1)$ & $3$ & $(3, 3, 3)$ & $9$ \\
    $4$ & $\PP^1 \times \PP^1$ & $(2, 2, 2, 2)$ & $(1, 1, 1, 1)$ & $2$ & $(2, 2, 2, 2)$ & $8$ \\
    \bottomrule
  \end{tabular}
\end{table}

Let $u_i$ be the primitive generators of the rays of the fan in cyclic order.
Consider the linear forms taking values $d_i,d_{i+1}$ on each adjacent pair $u_i,u_{i+1}$, and let $M'$ be the set of all points on which all of these forms take integer values.
In each row of the table, $[M':M]=d=\ell_i d_i$, and the lattice length of the edge joining $w_i=u_i/d_i$ and $w_{i+1}$ is $d/(d_i d_{i+1})$.
Form a fan using the rays through the lattice points on each edge, and blow up $d_i$ points on the component corresponding to $w_i$.
The number $n'$ of boundary components of the resulting square-zero pair $(Y',D')$ is the sum of the lattice lengths of the edges, and satisfies $n'\ge5$.

In both models, the curve class corresponding to the outgoing exponent $-au_\rho$ and $t^{\mathbf p}$ is $\beta=\pi^*\bar\beta-\sum p_{ij}E_{ij}$. Here $\pi$ is the morphism to the toric surface, $E_{ij}$ are its exceptional curves, and $\bar\beta$ is determined by its intersection numbers with the boundary \cite[Definition 3.24, Theorem 3.25]{GHK15Mirror}.
Let $i$ be the integral point corresponding to $a u_\rho$ in the toric model. The coefficient $L_{\rho,a}$ of the outgoing logarithm corresponds to the sum obtained from the coefficient $a h_i$ of the logarithm of the canonical wall by removing the $a$-fold covers of the exceptional curves \cite[Lemma 3.15, Theorem 3.33]{GHK15Mirror}. For each $a$, only finitely many terms are removed.
We attach primes to the symbols after enlargement. For $0<r<1$, absolute convergence at $\chi'(\beta')=r^{\beta'\cdot\sum E'_{ij}}$ gives $\|L'_{\rho,a}\|_r<\infty$, and hence $\|L_{\rho,a}\|_r<\infty$ by Lemma~\ref{lem:cover}.
When the outgoing exponent is fixed, the intersection numbers with each contracted component are also fixed (Lemma~\ref{lem:weights}).
Therefore, when $p_*\beta$ changes by $jD$, the class $\beta$ changes by $jp^*D$. Indeed, subtracting $jp^*D$ from the difference yields an exceptional class orthogonal to the negative-definite exceptional lattice.
Hence for $p_*\beta=\beta_0+jD$, the quantity $\sum p_{ij}=\sum\beta\cdot E_{ij}$ is a linear expression of slope $\sum_i\ell_i d_i$.
Letting $r\to1$, restoring the finitely many removed terms, and dividing by $a$, we obtain $\limsup_{j\to\infty}|a_{\beta_0+jD}|^{1/j}\le1$ for each generating series $h_i=\sum_\beta a_\beta\mathsf z^\beta$.
The convergence assertion then follows from Propositions~\ref{prop:orbit-decomp} and \ref{prop:conv-induction} together with deformation invariance.
In either case there are only finitely many negative powers on $\beta_0+\Z D$ (since $P$ is strictly convex). For every $0<r<1$, considering this subseries of the absolutely convergent series at $|\chi(D)|=r$ shows that the positive-power part has radius of convergence at least $1$.
\end{proof}

\subsection{Degeneration and compactification of the mirror family}\label{subsec:mirror-degeneration}

By Lemma~\ref{lem:weights}, only terms of height $c\le a+b$ occur in the product of theta elements of heights $a,b$. By absolute convergence in Theorem~\ref{thm:main-convergence}~(1), associativity still holds after evaluating the structure constants at a character. This defines a multiplication on $\mathcal A$ preserving the height filtration. The coefficient of a term of height $c$ is a section of $\mathcal P_{a+b-c}$, and for $m\ge a$ and $\ell\ge b$ we have $\mathcal P_{m-a}\mathcal P_{\ell-b}\mathcal P_{a+b-c}\subset\mathcal P_{m+\ell-c}$, giving $\cR_m\cR_\ell\subset\cR_{m+\ell}$.

We use the analytic constructions of relative $\Spec$ and $\Proj$ over the character spaces \cite[(1.3), (2.10)]{Axelsson86}. The fiber at a point $s$ of the base is the analytification of the $\Spec$ or $\Proj$ of the $\C$-algebra obtained by evaluating the coefficients of a local presentation at $s$.

Set $\mathcal P=\bigoplus_{r\ge0}\mathcal P_r$. By Section~\ref{subsec:height-filtration} we have $\mathcal P=\cO_{\cT_{D^\perp}}[u]$, and the complement of the zero section in the line bundle $\Spec_{\cT_{D^\perp}}\mathcal P$ is $\cT_{\Pic(Y)}$. We have $\cR=\bigoplus_i\mathcal P\vartheta_i$, $\deg\vartheta_i=\operatorname{ht}(i)$, and $\mathcal J=u\cR$.
For $\chi\in\cT_{\Pic(Y)}$, write $\mathcal A(\chi)$ for the fiber of $\mathcal A$ at $\chi$ and $\vartheta_i(\chi)$ for the image of $\vartheta_i$. In this case $Z_\chi,E_\chi,\cR_\chi$ denote the fibers over $\operatorname{res}(\chi)$, and we set $N_\chi=N_{E_\chi/Z_\chi}$.

\begin{theorem}[Degeneration and compactification of the mirror family]\label{thm:mirror-degeneration}
The algebra $\cR$ is locally of finite presentation, and the morphism $\Spec_{\cT_{D^\perp}}\cR\to\Spec_{\cT_{D^\perp}}\mathcal P$ is flat. For each $\chi\in\cT_{\Pic(Y)}$, the fiber over $\chi$ is $(\Spec\mathcal A(\chi))^{\mathrm{an}}$. The fiber at the zero vector over $\operatorname{res}(\chi)$ is $(\Spec(\cR_\chi/(u)))^{\mathrm{an}}$, and $\cR_\chi/(u)$ is isomorphic as a graded algebra to the section ring of $L_\chi$.
The morphism $Z\to\cT_{D^\perp}$ of Theorem~\ref{thm:main-convergence}~\textup{(3)} is a flat projective family of Gorenstein surfaces, and $E$ is a relative Cartier divisor smooth over the base.
The inclusions $\cR_m\hookrightarrow\operatorname{res}_*\mathcal A_m$ in each degree induce a graded isomorphism to the Rees algebra of the height filtration
\[
  \operatorname{res}^*\cR\xrightarrow{\sim}\bigoplus_{m\ge0}\mathcal A_m.
\]
\end{theorem}

\begin{proof}
At $u=0$, only the terms of height $a+b$ remain in the product of theta elements of heights $a,b$, so Proposition~\ref{prop:leading-tate} gives an isomorphism of $\cR_\chi/(u)$ with the section ring of $L_\chi$.
Since $\deg L_\chi^3=3n\ge3$, we can choose two sections of $L_\chi^3$ with no common zero. Extending them with constant coefficients in the theta basis, we see by properness that they have no common zero on nearby fibers either and form a regular sequence in the section ring of each fiber.
Lifting the two sections locally to $x,y\in\cR_3$, we find that each fiber of $\cR/(u,x,y)$ has Hilbert series $(1-z^3)^2+nz(1+z+z^2)^2$, so this quotient is finite locally free. By induction on degree and comparison of Hilbert series, lifts of a homogeneous basis form a basis of $\cR$ over $\cO_{\cT_{D^\perp}}[u,x,y]$. Thus $\cR$ is locally of finite presentation and generated in degrees at most $6$.

Since $\cR$ is free over $\mathcal P$ and each $\cR_m$ is locally free over the base, the morphism in the theorem and the structure morphism of $Z$ are both flat. Here the polynomial and analytic presentations give the same completions of the local rings on each chart.
Since a suitable Veronese subring is generated in degree $1$, $Z$ is projective. The ring $\cR_\chi/(u)$ is a domain and is Gorenstein by Serre duality. Since $u$ is a nonzerodivisor, $\cR_\chi$ is also a domain and is Gorenstein at the vertex. Since the closure of each $\C^\times$-orbit contains the vertex, the ring is Gorenstein everywhere.
Outside $E$, the element $u$ gives a local unit of degree $1$, as does, at each point of $E$, the ratio of sections of degrees $m+1,m$ that do not vanish there ($m\gg0$). Thus $Z_\chi$ is Gorenstein, $u$ defines a relative Cartier divisor $E$, and $\cO_Z(E)\simeq\cO_Z(1)$ is relatively ample. Since each $E_\chi$ is an elliptic curve, $E$ is smooth over the base.

Evaluation of the coefficients at $\chi$ preserves multiplication and induces $\cR_\chi/(u-\chi(O))\xrightarrow{\sim}\mathcal A(\chi)$, $\vartheta_i\mapsto\vartheta_i(\chi)$. In degree $m$ we have $u^{m-a}\vartheta_i\longmapsto\chi(O)^{m-a}\vartheta_i(\chi)$ for $a=\operatorname{ht}(i)\le m$, so the map $\operatorname{res}^*\cR_m\to\mathcal A_m$ adjoint to the inclusion in each degree is also an isomorphism.
\end{proof}

\begin{proof}[Conclusion of the proof of Theorem~\ref{thm:main-convergence}]
Assertion \textup{(2)} follows from Theorem~\ref{thm:mirror-degeneration}. The isomorphism to the Rees algebra sends $\operatorname{res}^*\mathcal J$ to the ideal generated by $\vartheta_0\in\mathcal A_1$. Multiplication by this element is the inclusion $\mathcal A_m\hookrightarrow\mathcal A_{m+1}$. The degree-$0$ part of the ring obtained by inverting this element is $\mathcal A$, giving the isomorphism in \textup{(4)}.
For $\chi\in\cT_{\Pic(Y)}$, write $s_\chi$ for the section of $\cO_{Z_\chi}(1)$ defined by the inverse image $(u/\chi(O))\vartheta_0\in(\cR_\chi)_1$ of $\vartheta_0\in\mathcal A_1(\chi)$. A theta element $\vartheta_i(\chi)$ of height $m$ is represented on $Z_\chi\setminus E_\chi$ by $\vartheta_i/s_\chi^m$.

Write $f_\chi$ for the inverse of the map $\C^\times/q^\Z\xrightarrow{\sim}E_\chi$ induced by the isomorphism of Proposition~\ref{prop:leading-tate}. Since the zero divisor of $s_\chi$ is $E_\chi$, its differential gives
\begin{equation}\label{eq:normal-marking}
 N_\chi\xrightarrow[\sim]{\mathrm ds_\chi}\cO_{Z_\chi}(1)|_{E_\chi}\xrightarrow{\sim} f_\chi^*L_\chi.
\end{equation}
Assertion \textup{(3)} follows from $\deg L_\chi=n$. The $m$-th power of this isomorphism sends the leading coefficient of $\vartheta_{[m,j]}(\chi)$ to $f_\chi^*\Theta_{m,j}(\chi)$. Since these form a basis, matching leading coefficients and lowering the pole order gives \textup{(4)} by $H^0(Z_\chi,\cO_{Z_\chi})=\C$.
For $m>0$, the leading-coefficient map is surjective and $H^1(E_\chi,N_\chi^m)=0$, so the restriction exact sequence shows that for $i>0$ the group $H^i(Z_\chi,\cO_{Z_\chi}(mE_\chi))$ is the same as for $m=0$. Since $E_\chi$ is ample, these groups vanish by Serre vanishing.
Hence by Serre duality and the adjunction formula, the residue map
\begin{equation}\label{eq:mirror-residue}
  H^0(Z_\chi,\omega_{Z_\chi}(E_\chi))\xrightarrow{\sim}H^0(E_\chi,\omega_{E_\chi})
\end{equation}
is an isomorphism. The divisor of zeros of a nonzero section is disjoint from the ample divisor $E_\chi$ and is therefore empty.
Thus $-K_{Z_\chi}\sim E_\chi$, and since $E_\chi^2=\deg N_\chi=n$, if $Z_\chi$ is smooth then it is a del Pezzo surface of degree $n$.
\end{proof}

\subsection{Smoothness of mirror surfaces}

\begin{proposition}[Smoothness of mirror surfaces]\label{prop:mirror-fibres}
The following hold for the family $Z\to\cT_{D^\perp}$ of Theorem~\ref{thm:main-convergence}.
\begin{enumerate}
  \item There exists a $\chi\in\cT_{D^\perp}$ such that $Z_\chi$ is smooth.
  \item Let $\alpha\in K$ satisfy $\alpha^2=-2$. If $\chi\in\cT_{D^\perp}$ satisfies $\chi(\alpha)=1$, then $Z_\chi$ is singular.
\end{enumerate}
\end{proposition}

\begin{proof}
By deformation invariance, let $Y$ be the rational elliptic surface of Proposition~\ref{prop:specialization}.
For (2), we express $\alpha$ as the difference of two sections.
Since the image of $\alpha$ is primitive in the unimodular lattice $D^\perp/\Z D$, there exists $\beta\in O+D^\perp$ with $\beta\cdot\alpha=1$.
Since $\beta$ has degree $1$ on the generic fiber, it determines a section $P_1$.
Since $\beta-P_1$ is vertical and every fiber other than $D$ is irreducible, we have $P_1\cdot\alpha=1$.
Hence $(P_1+\alpha)^2=-1$, and by Proposition~\ref{prop:specialization}, $P_2=P_1+\alpha$ is also a section meeting the same boundary component, with $P_1\cdot P_2=0$.

Choose a blowup of nodes $p:\widetilde Y\to Y$ and a toric model $\pi:(\widetilde Y,\widetilde D)\to(\bar Y,\bar D)$ \cite[Proposition 1.3]{GHK15Mirror}.
In (2), if we first contract $P_1,P_2$ and apply the same proposition, then since blowing up nodes commutes with contraction, the two curves become exceptional curves of $\pi$.
The centers of the blowup $\pi$ are distinct. If there were an infinitely near point, then $Y\setminus D=\widetilde Y\setminus\widetilde D$ would contain a complete smooth rational curve, contradicting the fact that every fiber over $\mathbb A^1$ is an integral curve of arithmetic genus $1$.

Write $p^*D=\sum_i d_i\widetilde D_i$,
and let $\widetilde\vartheta_v,\widetilde\omega(v)$ be the theta elements and boundary weights after subdivision. Then $\operatorname{ht}(v)=\sum_i d_i\widetilde\omega_i(v)$.
Since the exceptional lattice of $p$ is unimodular,
there is a unique exceptional class $J(v)$ satisfying $J(v)\cdot\widetilde D_i=\widetilde\omega_i(v)$ for the contracted components.
By the same comparison of weights as in Lemma~\ref{lem:weights}, any class contributing to the $\widetilde\vartheta_w$-component of the product $\widetilde\vartheta_u\widetilde\vartheta_v$ satisfies
\[
  \widetilde\beta=p^*p_*\widetilde\beta+J(u)+J(v)-J(w),\qquad
  p^*D\cdot\widetilde\beta=\operatorname{ht}(u)+\operatorname{ht}(v)-\operatorname{ht}(w).
\]
Hence $p_*\widetilde\beta$ uniquely determines $\widetilde\beta$, and the coefficients before and after subdivision are equal \cite[Theorem 5.2, \S 6.2]{GHK15Mirror}.
If a character $\lambda:\Pic(\widetilde Y)\to\C^\times$ satisfies $|\lambda(p^*D)|<1$, then by Theorem~\ref{thm:main-convergence} the structure constants after subdivision also converge absolutely, and the algebra after subdivision is isomorphic to $\mathcal A(\lambda\circ p^*)$ via $\widetilde\vartheta_v\mapsto\lambda(J(v))\vartheta_v(\lambda\circ p^*)$.

Let $H$ be the pullback of an ample integral divisor on $\bar Y$, and let $E_{ij}$ be the exceptional curves over points of $\bar D_i$.
The classes $H,p^*D$ are nef, and since $p^*D\cdot E_{ij}=d_i>0$, their sum is ample.
Choose a monoid $P$ on $\widetilde Y$ as in Section~\ref{subsec:tropicalization} so that it intersects both nonnegatively and intersects their sum positively away from the origin.
Suppose that a character $c:\Pic(\widetilde Y)\to\C^\times$ satisfies $|c(p^*D)|<1$. For an integer $M\ge0$ and $t\in\C^\times$, define the characters $\lambda_{t,M},\chi_t$ by
\[
  \lambda_{t,M}(\beta)=c(\beta)t^{(H+Mp^*D)\cdot\beta},\qquad
  \chi_t=\lambda_{t,0}\circ p^*.
\]
The structure constants converge absolutely for $0<|t|<|c(p^*D)|^{-1/(H\cdot p^*D)}$. Since $p^*D\cdot\widetilde\beta$ is constant for each structure constant, specifying the degree in $t$ also determines $(H+p^*D)\cdot\widetilde\beta$, and only finitely many classes contribute.
Taylor expansion at $t=0$ yields a $\C[[t]]$-algebra $\mathcal A_{c,M}=\bigoplus_v\C[[t]]\widetilde\vartheta_v$.

Let $G=(\mathsf z^\beta\mid H\cdot\beta>0)$ and $\mathfrak m=(\mathsf z^\beta\mid\beta\ne0)$ be ideals of $\C[P]$, and set $I=G$ if $M=0$ and $I=\mathfrak m$ if $M>0$. For each $N\ge1$, $\mathsf z^\beta\mapsto c(\beta)t^{(H+Mp^*D)\cdot\beta}$ defines a homomorphism $\C[P]/I^N\to\C[t]/(t^N)$.
Since $H\cdot\widetilde D_i>0$ for each $i$, $\mathcal A_{c,M}/(t^N)$ is the coordinate ring of the family obtained by base change along this map from the mirror family modulo $I^N$ \cite[Theorems 2.28, 2.34, Corollary 3.16, Remark 3.18]{GHK15Mirror}.
At $t=0$, for $u,v$ in the same cone we have $\widetilde\vartheta_u\widetilde\vartheta_v=\widetilde\vartheta_{u+v}$ \cite[proof of Theorem 2.28]{GHK15Mirror}. Each cone is unimodular and the height is linear on it, so applying Nakayama's lemma to each filtered piece shows that the theta elements corresponding to the primitive generators of the rays generate $\mathcal A_{c,M}$.

The field $k$ of meromorphic functions generated over $\Q$ by $t$ and the structure constants of $\mathcal A_{c,0}$ is countable.
Evaluation at a point $t_0$ in the disk above avoiding the zeros and poles of all nonzero elements, and Laurent expansion at the origin,
embed $k$ into $\C$ and $\C((t))$, respectively.
Extension of scalars of $\bigoplus_v k\widetilde\vartheta_v$, defined by the same structure constants, gives $\mathcal A(\chi_{t_0})$ and $\mathcal A_{c,0}[1/t]$, respectively.
Since smoothness is preserved and descends under field extensions, and the surface is smooth along the smooth Cartier divisor $E_{\chi_{t_0}}$, the surface $Z_{\chi_{t_0}}$ is smooth if and only if $\Spec\mathcal A_{c,0}[1/t]$ is smooth.

(1) There exists $0\ne g\in\C[P]$ vanishing on the relative singular locus of the $\mathfrak m$-adic completion \cite[Theorem 4.6]{GHK15Mirror}.
Assume that $g(c)\ne0$. If $\Spec\mathcal A_{c,0}[1/t]$ is singular, then it has a singular point over a finite extension of $\C((t))$.
By the height identity, $\widetilde\vartheta_v\mapsto t^{M\operatorname{ht}(v)}\widetilde\vartheta_v$ gives an isomorphism $\mathcal A_{c,M}[1/t]\to\mathcal A_{c,0}[1/t]$.
Since the heights of the common generators are positive, for sufficiently large $M$ this point extends to a homomorphism from $\mathcal A_{c,M}$ to the valuation ring that sends the $2$nd Fitting ideal of the relative differentials to zero.
Since formation of this ideal commutes with base change \cite[Definition-Lemma 4.1]{GHK15Mirror}, we also obtain a singular point modulo each $t^N$. Thus $g(\lambda_{t,M})\in\bigcap_{N\ge1}(t^N)=0$, but at $t=1$ this polynomial has value $g(c)\ne0$, a contradiction.
Hence the fiber over $\operatorname{res}(\chi_{t_0})$ is smooth.

(2) Since $p^*(D^\perp)$ is a direct summand, we can choose $c$ such that $\operatorname{res}(c\circ p^*)=\chi$.
Let $E_{ij},E_{ij'}$ be the strict transforms of $P_1,P_2$; then $E_{ij'}-E_{ij}=p^*\alpha$, so $c(E_{ij})=c(E_{ij'})=:b$.
Pulling back the ray chart of the $G$-adic completion along $\lambda_{t,0}$ and absorbing a unit into $X_+$, we obtain
\[
  X_-X_+=\lambda_{t,0}(\widetilde D_i)X_i^{-\widetilde D_i^2}\prod_l(1+c(E_{il})/X_i)
\]
\cite[Lemma 3.15, proof of Lemma 4.5]{GHK15Mirror}. Because of the double factor on the right-hand side, $X_i=-b$ and $X_-=X_+=0$ give compatible singular points modulo each $t^N$.
Hence the induced homomorphism $\mathcal A_{c,0}\to\C[[t]]$ sends the same Fitting ideal to zero, and inverting $t$ still yields a singular point.
Thus $Z_{\chi_t}$ is singular on a dense subset of the disk. The image of the relative singular locus is closed, and $\operatorname{res}(\chi_1)=\chi$, so $Z_\chi$ is also singular.
\end{proof}

\section{The boundary of the mirror family and holomorphic anomaly equations}\label{sec:completions}

\subsection{Change of origin and change to the theta basis}\label{subsec:level-one}

Let $\chi\in\cT_{\Pic(Y)}$ and set $S_m(\chi)=H^0(E_\chi,N_\chi^m)$.
Write $\bar\vartheta_i(\chi)\in S_m(\chi)$ for the leading coefficient along $E_\chi$ of the theta element $\vartheta_i(\chi)$ of height $m$. These form a basis of $S_m(\chi)$. In particular, $\bar\vartheta_0(\chi)=1$.
For $m>0$ we define the linear functional $h_m(\chi)\in S_m(\chi)^\vee$, and for $a,b\ge0$ and $0\le c\le a+b$ the linear map $\alpha_{a,b;c}(\chi):S_a(\chi)\otimes S_b(\chi)\to S_c(\chi)$, by the following formulas.
\begin{gather}
 h_m(\chi)(\bar\vartheta_i(\chi))=h_i(\chi)\qquad(\operatorname{ht}(i)=m),\label{eq:intro-mirror-coeff}\\
 \alpha_{a,b;c}(\chi)(\bar\vartheta_i(\chi)\otimes\bar\vartheta_j(\chi))
 =\sum_{\operatorname{ht}(k)=c}\alpha_{i,j;k}(\chi)\bar\vartheta_k(\chi)
 \quad(\operatorname{ht}(i)=a,\ \operatorname{ht}(j)=b).\label{eq:intro-product-map}
\end{gather}
Both $h_m(\chi)$ and $\alpha_{a,b;c}(\chi)$ depend only on $\operatorname{res}(\chi)$. Indeed, if $\operatorname{res}(\chi')=\operatorname{res}(\chi)$, then we can write $\chi'(\beta)=\lambda^{d(\beta)}\chi(\beta)$ for some $\lambda\in\C^\times$.
Since $s_{\chi'}=\lambda^{-1}s_{\chi}$, we have $\bar\vartheta_i(\chi')=\lambda^{\operatorname{ht}(i)}\bar\vartheta_i(\chi)$. By Lemma~\ref{lem:weights}, the right-hand sides of the two equations are also multiplied by $\lambda^m$ and $\lambda^{a+b}$, respectively.

\begin{proposition}[Change of origin]\label{prop:independent-origin}
For any two $(-1)$-curves $O,O'$ on $Y$, label the boundary components in the same orientation starting from the component meeting each curve. Then the components in equation~\eqref{eq:chosen-components} satisfy
\[
 h^O_{m,j}(\tau,z)=h^{O'}_{m,j}(\tau,z),\qquad
 \alpha^{O;c,k}_{a,i;b,j}(\tau,z)=\alpha^{O';c,k}_{a,i;b,j}(\tau,z).
\]
\end{proposition}

\begin{proof}
Write $P^O_{m,j},P^{O'}_{m,j}$ for the $j$-th point of height $m$ under the labelings determined by $O,O'$, respectively.
On the rational elliptic surface $X$ of Proposition~\ref{prop:specialization}, the section translation $T$ sending $O$ to $O'$ is an automorphism of the surface \cite[\S 7.6]{SchuettShioda10}.
Since $T$ preserves the invariant differential on the general fiber, it also preserves the trivialization of $K_X(D)$. Reversing the orientation of the dual graph changes the sign of the iterated residue at a node, so $T$ preserves the orientation.
For $x\in K$, the class $T_*x-x$ restricts to zero on the generic fiber and is therefore vertical; since it is orthogonal to each $D_i$, it belongs to $\Z D$.
Therefore $T_*$ acts as the identity on $R=K/\Z D$. Since $T_*z_O=z_{O'}$, we have $\chi^{O'}_{\tau,z}(T_*\beta)=\chi^O_{\tau,z}(\beta)$.
By deformation invariance, we compute the log Gromov--Witten invariants on $X$. Since the automorphism $T$ maps $P^O_{m,j}$ to $P^{O'}_{m,j}$, we have $N_{P^O_{m,j},\beta}=N_{P^{O'}_{m,j},T_*\beta}$. The map $T$ also gives a bijection between the pairs of broken lines for the two labelings. By the identity relating the characters above, the two labelings therefore give the same values for the generating series and the structure constants evaluated in equation~\eqref{eq:chosen-components}. The claim follows because $d_{m,j}$ is independent of the labeling.
\end{proof}

Let $O$ be any $(-1)$-curve on $Y$, and as in Section~\ref{subsec:intro-anomaly}, let $D_0$ be the component meeting $O$. Set $\chi=\chi^O_{\tau,z}$.
In the notation of Section~\ref{subsec:orbit-decomp}, we have $\chi(\beta)=q^{\deg\beta}\ee(B(\xi_\beta,z))$.

We change coordinates on the pullback of $L_\chi$ to $\C^\times$ by
\begin{equation}\label{eq:ghk-tate-marking}
 (x_0,w_0)\longmapsto(x,v)=(q^{-1/2}x_0,q^{\nu/24}w_0).
\end{equation}
Since $\varphi_1(n)$ is an integral linear combination of $D_1,\dotsc,D_{n-1}$, we have $\chi(\varphi_1(n))=1$. Thus the deck transformation becomes $(x,v)\mapsto(qx,q^{-n/2}x^{-n}v)$. We write $\delta=(\tau;\psi,\lambda_N)$ for the period presentation induced by equations~\eqref{eq:ghk-tate-marking} and~\eqref{eq:normal-marking}.

\begin{proposition}[Change to the theta basis]\label{prop:aux-indep}
Let $m\ge1$ and $0\le j<nm$. For the period presentation in equation~\eqref{eq:ghk-tate-marking} we have
\begin{equation}\label{eq:theta-scale}
 \bar\vartheta_{[m,j]}(\chi)=q^{-d_{m,j}}T_{\delta,m}\sigma_{m,j}(\tau).
\end{equation}
Let $a,b\ge1$ and $0\le c\le a+b$. In the basis $\sigma^\delta_{m,j}$ at each height, the components of $h_m(\chi)$ and $\alpha_{a,b;c}(\chi)$ are $h_{m,j}(\tau,z)$ and $\alpha_{a,i;b,j}^{c,k}(\tau,z)$ in equation~\eqref{eq:chosen-components}, respectively.
Setting $f_{m,j}=q^{d_{m,j}}\vartheta_{[m,j]}(\chi)$ and $f_{0,0}=1$, we see that the coefficient of $f_{c,k}$ in $f_{a,i}f_{b,j}$ is also $\alpha_{a,i;b,j}^{c,k}(\tau,z)$.
Setting $h=(h_m(\chi)\circ T_{\delta,m})_{m>0}\in W_\tau$, we see that the Hamiltonian of the wall of slope $s$ agrees with $H_s(h)$ in equation~\eqref{eq:intro-germ-wall}.
\end{proposition}

\begin{proof}
From $\chi(\varphi_m(j))=1$ and equations~\eqref{eq:A-h-quasi} and \eqref{eq:ghk-tate-marking}, for $r\equiv j\bmod nm$ we have
\[
  \chi(\varphi_m(r))x_0^rw_0^{-m}=q^{r^2/(2nm)-d_{m,j}}x^rv^{-m}.
\]
Summing as in Proposition~\ref{prop:leading-tate} gives equation~\eqref{eq:theta-scale}. Writing equations~\eqref{eq:intro-mirror-coeff} and~\eqref{eq:intro-product-map} in the basis $\sigma^\delta_{m,j}$ gives equation~\eqref{eq:chosen-components}.
Since $T_s^\kappa$ in equation~\eqref{eq:ghk-hamiltonian} is the reciprocal of the monomial above when $s=r/m$, we obtain $H_s(h)$.
\end{proof}

Let $F$ be a homogeneous series satisfying the assumptions of Proposition~\ref{prop:orbit-decomp} and converging absolutely on $\cT_{\Pic(Y)}$.
When the class $\beta$ of minimal self-intersection in that proposition exists for a given $\lambda$, completing the square in the second factor of equation~\eqref{eq:orbit-integer} using $\xi_{t_v\beta}=\xi_\beta+mv$ yields
\begin{equation}\label{eq:orbit-decomp}
  \sum_{[\xi_\gamma]=\lambda}a_\gamma\chi(\gamma)
  =q^{\deg\beta-B(\xi_\beta,\xi_\beta)/(2m)}
  \left(\sum_{j\ge0}a_{\beta+jD}q^j\right)\vartheta_{m,\lambda}(\tau,z).
\end{equation}
Substituting this into equation~\eqref{eq:chosen-components} yields the theta decomposition of Theorem~\ref{thm:main-jacobi}~(5).

\subsection{Explicit formula for the generating series of height \texorpdfstring{$1$}{1}}\label{subsec:sections}

We express the sections of the rational elliptic surface counted in Section~\ref{sec:looijenga} in terms of the lattice $M$.
Let $p_0=0$, and for $1\le j<n$, define $p_j\in A^\vee$ by $(p_j,D_i)=-\delta_{ij}$ ($1\le i<n$).
Since $P\cdot D=1$ and $P^2=-1$, any section can be written as $P=O+u+((u,u)/2)D$ ($u\in M$).
The condition that it meets $D_j$ is $u=p_j+v$ with $v\in R\otimes\Q$. Conversely, any $u\in M$ satisfying this condition gives a section by Proposition~\ref{prop:specialization}.

Since $M$ is unimodular and $\bar A$ is primitive, the orthogonal projection $M\to\bar A^\vee$ is surjective with kernel $R$.
From the inverse of the Cartan matrix of $A_{n-1}$, we have $(p_j,p_k)=\min(j,k)-jk/n$, and in $A^\vee/A\cong\Z/n\Z$, the class $[p_j]$ corresponds to $j$.
Since $\bar A/A$ is generated by $n/s$, we have $p_j\in\bar A^\vee$ if and only if $s\mid j$.

In this case, write $\lambda(j)\in R^\vee/R$ for the coset of $v$ such that $p_j+v\in M$.
We have $\lambda(0)=0$, and since $M$ is even,
\begin{equation}\label{eq:lambda-j-norm}
  \frac{B(v,v)}2\equiv-\frac{(p_j,p_j)}2=-\frac{j(n-j)}{2n}\pmod{\Z}\qquad(v\in\lambda(j)+R).
\end{equation}
Since $R$ is also primitive, the image of the projection of $M$ to $R$ is $R^\vee$. Hence $\lambda$ is a surjection from $s\Z/n\Z$ onto $R^\vee/R$, and since its kernel is $\bar A/A$, each coset appears $s$ times.
\begin{theorem}[Explicit formula for $h_{1,j}$]\label{thm:level-one-wall}
Write $\theta_\lambda=\vartheta_{1,\lambda}$. With $\eta(\tau)=q^{1/24}\prod_{\ell\ge1}(1-q^\ell)$, the series $h_{1,j}$ is given by
\begin{equation}\label{eq:W-j-formula}
  h_{1,j}(\tau, z) = \begin{cases}
    \eta(\tau)^{-\nu}\,\theta_{\lambda(j)}(\tau, z) & \text{if $s \mid j$,}\\
    0 & \text{if $s \nmid j$}.
  \end{cases}
\end{equation}
\end{theorem}

\begin{proof}
If $s\nmid j$, then there is no section. If $s\mid j$, write $u=p_j+v$. From $\deg P=(u,u)/2$, $\xi_P=v$, and $(p_j,p_j)=j(n-j)/n$,
we obtain $q^{d_{1,j}}\chi(P)=q^{-\nu/24+B(v,v)/2}\ee(B(v,z))$.
Multiplying the product in Proposition~\ref{prop:section-series} by $q^{-\nu/24}$ gives $\eta(\tau)^{-\nu}$.
Summing over $v\in\lambda(j)+R$ yields equation~\eqref{eq:W-j-formula}.
\end{proof}

\subsection{Canonical lifts and holomorphic anomaly equations}

\begin{lemma}[Restriction of characters and mirror surface pairs]\label{lem:character-restriction}
Suppose that $\chi,\chi'\in\cT_{\Pic(Y)}$ agree on $K$. Then there exists a $t\in(\C^\times)^n$ satisfying $\chi'(\beta)=t^{\partial\beta}\chi(\beta)$, and for each such $t$ the map
\[
  \mathcal A(\chi')\xrightarrow{\sim}\mathcal A(\chi),\qquad
  \vartheta_i(\chi')\longmapsto t^{\omega(i)}\vartheta_i(\chi)
\]
is an isomorphism of filtered algebras and induces an isomorphism of surface pairs $(Z_\chi,E_\chi)\xrightarrow{\sim}(Z_{\chi'},E_{\chi'})$. The dual of the pullback $S_m(\chi')\to S_m(\chi)$ of sections sends $h_m(\chi)$ to $h_m(\chi')$.
\end{lemma}

\begin{proof}
Since $K=\ker\partial$, the quotient $\chi'/\chi$ defines a character on $\operatorname{im}\partial$. By the divisibility of $\C^\times$ we can extend this character to $\Z^n$ to obtain $t$.
By Lemma~\ref{lem:weights}, the structure constants are multiplied by $t^{\omega(i)+\omega(j)-\omega(k)}$ and $h_{[m,j]}$ by $t^{\omega([m,j])}$. The former gives preservation of multiplication, and the latter together with equation~\eqref{eq:intro-mirror-coeff} gives the transformation law for $h_m$.
Under the identifications in equation~\eqref{eq:normal-marking} for $\chi,\chi'$, the isomorphism of the boundaries and normal bundles is given on the cover by $(x_0,w_0)\mapsto(t_1x_0/t_0,w_0/t_0)$. Indeed, it suffices to substitute $\partial\varphi_m(j)=\omega([m,j])-(m-j)e_0-je_1$, which follows from equation~\eqref{eq:lambda-rec} and $\partial D_i=e_{i-1}+e_{i+1}-2e_i$, into the series of Proposition~\ref{prop:leading-tate}. We read the indices modulo $n$.
\end{proof}

For each $\chi\in\cT_{\Pic(Y)}$, since $E_\chi$ is a smooth Cartier divisor, $Z_\chi$ is smooth along $E_\chi$. Moreover, by Theorem~\ref{thm:main-convergence}~(5), $\omega_{Z_\chi}(E_\chi)$ is trivial. Let $j_\chi:E_\chi\hookrightarrow Z_\chi$ be the inclusion and write $\mathfrak X_\chi$ for the formal completion of $(Z_\chi,j_\chi,\id_{N_\chi})$ (Definition~\ref{def:formal-completion}).

\begin{theorem}[Formal neighborhood of the boundary of the mirror surface]\label{thm:ghk-is-lift}
Let $O$ be a $(-1)$-curve on $Y$, and let $\chi\in\cT_{\Pic(Y)}$.
There exists a triple $(\tau,z,t)\in\HH\times(R\otimes\C)\times(\C^\times)^n$ satisfying $\chi^O_{\tau,z}(\beta)=t^{\partial\beta}\chi(\beta)$ for every $\beta\in\Pic(Y)$.
For each such triple, write $\delta$ for the pullback to $(E_\chi,N_\chi)$, by the isomorphism of Lemma~\ref{lem:character-restriction}, of the period presentation~\eqref{eq:ghk-tate-marking} determined by $\chi^O_{\tau,z}$. Then the following hold.
\begin{enumerate}
  \item For every $m>0$, we have $h^\delta_m(\mathfrak X_\chi)=h_m(\chi)$.
  \item Let $m\ge1$ and $0\le j<nm$. Writing $F$ for the formal expansion of $\vartheta_{[m,j]}(\chi)$ along $E_\chi$, we have
  $p^{\mathrm{wall}}_{\le m}(\mathfrak X_\chi;\delta)(\rho_m F)=\bar\vartheta_{[m,j]}(\chi)$.
\end{enumerate}
\end{theorem}

\begin{proof}
Taking logarithms of the values of $\chi$ on a basis of $K=\Z D\oplus R$ gives $(\tau,z)$ such that $\chi|_K=\chi^O_{\tau,z}|_K$. Lemma~\ref{lem:character-restriction} gives the existence of $t$.
Write $u$ for the isomorphism of the boundaries and normal bundles induced by the isomorphism of surface pairs in the lemma. If the period presentation for $\chi^O_{\tau,z}$ is $\delta'=(\tau;\psi',\lambda'_N)$, then $\delta=(\tau;(\psi',\lambda'_N)\circ u)$, and the formal completion of the isomorphism of surface pairs extends $u$. By equation~\eqref{eq:wall-pullback} and Lemma~\ref{lem:character-restriction} it suffices to prove (1) and (2) when $\chi=\chi^O_{\tau,z}$.
In this case we use the period presentation in equation~\eqref{eq:ghk-tate-marking} for $\delta=(\tau;\psi,\lambda_N)$.

Let $\mu\in\R\setminus\Q$, and for the $h$ of Proposition~\ref{prop:aux-indep} write $\mathfrak U_{\mu,h}=(U,i_U,\varphi_U)$.
Since $q^{d_{m,j}}\vartheta_{[m,j]}^\mu$ converges absolutely in each degree (Proposition~\ref{prop:broken-sum}) and is invariant under $g_{\mu,h}$ (equation~\eqref{eq:ghk-hamiltonian}),
it defines a global section of $\cO_U(mU_0)$.
Its leading term is $\sigma_{m,j}v^{-m}$, and its constant term vanishes by the inequality $|r-c\mu|>0$ in Lemma~\ref{lem:broken-energy}.

Let $1\le c<m$, $r\in\Z$, and $t=r/c$. By equation~\eqref{eq:canonical-lift-cond} we examine the coefficient of $x^rv^{-c}$ after applying $\theta_{t,\mu}(h)$.
Choosing an irrational $\mu'>t$ such that $(t,\mu']$ contains no rational number of denominator at most $m$, we may change the slope of the endpoint to $\mu'$.
The initial slope $\sigma$ does not lie in $(t,\mu']$ since $m\sigma\in\Z$. Every contributing broken line bends at least once, and each $s_i$ lies between $\sigma$ and $\mu'$.
From $r/c=\sigma+c^{-1}\sum_i d_i(\sigma-s_i)$, if $\sigma\le t$ then $r/c<\sigma$, while if $\sigma>\mu'$ then $r/c>\sigma$, a contradiction in either case.
Hence $p^{\mathrm{wall}}_{\le m}\bigl(\rho_m(q^{d_{m,j}}\vartheta_{[m,j]}^\mu)\bigr)=\sigma_{m,j}$.
For sufficiently large $a\ge m$, we embed $Z_\chi$ using the basis $1,f_{l,j}$ ($1\le l\le a$) of $H^0(Z_\chi,\cO_{Z_\chi}(aE_\chi))$. The corresponding sections $1,q^{d_{l,j}}\vartheta_{[l,j]}^\mu$ of $\cO_U(aU_0)$ have no common zero on the boundary.
By absolute convergence in each degree, evaluating the product formula for theta elements \cite[Theorem 2.34, \S 6.2]{GHK15Mirror} at $\chi$ shows that the same homogeneous relations hold.
Applying equation~\eqref{eq:theta-scale} to sections of pole order $a$ shows that the resulting map $U\to\widehat{Z_\chi}_{E_\chi}$ agrees with $\psi^{-1}$ on the boundary.
The ratios of sections of pole orders $a-1$ and $a$ show that the pullback on the conormal bundle also agrees with the map induced by $\delta^{-1}$.
Thus induction on the powers of the ideal of the boundary gives $\mathfrak U_{\mu,h}\simeq\delta_*\mathfrak X_\chi$. Hence $w_\tau(\delta_*\mathfrak X_\chi)=h$, and (1) follows from Proposition~\ref{prop:aux-indep}.
Since the pullback by this isomorphism sends the formal expansion $\widehat f_{m,j}$ of $f_{m,j}$ to $q^{d_{m,j}}\vartheta_{[m,j]}^\mu$,
we have $p^{\mathrm{wall}}_{\le m}(\mathfrak X_\chi;\delta)(\rho_m \widehat f_{m,j})=T_{\delta,m}\sigma_{m,j}(\tau)$. Equation~\eqref{eq:theta-scale} gives (2).
\end{proof}

\begin{proof}[Proof of Theorem~\ref{thm:main-anomaly}]
We pull back the mirror family by $(\tau,z)\mapsto\chi^O_{\tau,z}|_{D^\perp}$ and use the period presentation $\delta$ in equation~\eqref{eq:ghk-tate-marking}.
Since the leading coefficients $\sigma^\delta_{m,j}$ of the $f_{m,j}$ form a basis at each height, all $\rho_M$ are isomorphisms.
By Theorem~\ref{thm:ghk-is-lift} and Proposition~\ref{prop:aux-indep}, the formal expansion of $f_{m,j}$ is the canonical lift of $\sigma^\delta_{m,j}$.
Each component in equation~\eqref{eq:chosen-components} is holomorphic by Theorem~\ref{thm:main-convergence}~(1), so Theorem~\ref{thm:wall-anomaly} and Corollary~\ref{thm:germ-anomaly} apply.
\end{proof}

\section{Change of period and isomorphisms of mirror surface pairs}\label{sec:jacobi}

We extend the boundary isomorphisms induced by changes of period to isomorphisms of mirror surface pairs, and deduce Theorem~\ref{thm:main-jacobi}~(1) and (2) from Proposition~\ref{prop:naturality}.

\subsection{Transformation laws at height \texorpdfstring{$1$}{1} and isomorphisms of normal bundles}\label{subsec:scale}

Let $O$ be a $(-1)$-curve on $Y$, and write $(Z,E)_{(\tau,z)}$ for the surface pair $(Z_\chi,E_\chi)$ associated with $\chi=\chi^O_{\tau,z}$. Changing $O$ leaves the product coefficients unchanged (Proposition~\ref{prop:independent-origin}). Thus matching the $f_{m,j}$ with the same indices gives an isomorphism of filtered algebras. This induces an isomorphism of surface pairs on the $\Proj$ of the Rees algebras.

Let $o=[0]\in E_\tau$ and set $N=\cO_{E_\tau}(n[o])$. We write $\delta_\tau:(E_\tau,N)\xrightarrow{\sim}(E_\tau,N_\tau)$ for the isomorphism of pairs induced by the following change of coordinates from Lemma~\ref{lem:frame-comparison},
$x=\ee(\zeta-\tau/2+1/2)$ and $\tilde v=\ee(n\tau/8-n(\zeta+1/2)/2)v$.
We compose the isomorphism in equation~\eqref{eq:ghk-tate-marking} with $\delta_\tau^{-1}$ and use the coordinates $\zeta,\tilde v$ on the boundary and normal bundle, respectively.
By $V_{nm,j}(\tau,\zeta)\tilde v^{-m}=\sigma_{m,j}(\tau,x)v^{-m}$, the functions $f_{m,j}$ and the components $h_{m,j},\alpha_{a,i;b,j}^{c,k}$ are unchanged.
Under the residue isomorphism~\eqref{eq:mirror-residue}, write $\Omega_{\mathrm{add}}$ for the log $2$-form corresponding to $\mathrm d\zeta=\mathrm dx/(2\pi\ii x)$.

Let $g\in\{S,T\}$ and $(\tau',z')=g(\tau,z)$, and set $N'=\cO_{E_{\tau'}}(n[0])$.
The boundary isomorphism $\psi_g:E_\tau\to E_{\tau'}$, $\zeta\mapsto\zeta/J_g$, sends $o$ to $[0]$. Thus $\psi_g^*N'\cong N$, and an isomorphism between the two is unique up to a constant factor.
For $t\in\C^\times$, define the isomorphism $\Psi_{N,t}:N\xrightarrow{\sim}\psi_g^*N'$ so that the matrix of the pullback of sections of height $1$ in the basis $V_{n,j}$ is $t\,j_g U_n(g)$.
Setting $u_{g,t}=(\psi_g,\Psi_{N,t})$, we have $R_m(u_{g,t})=t^m j_g U_{nm}(g)$ for $m>0$ (Proposition~\ref{prop:frame-weil}~(1)).

From the transformation law of $h_1$, we determine the value of $t$ when $\psi_g$ extends to an isomorphism of surface pairs.

\begin{lemma}[Transformation law of $h_1$]\label{lem:level-one-scale}
For $\lambda_g$ in equation~\eqref{eq:lambda-ST}, we have
\begin{equation}\label{eq:b1-scale-cond}
  h_1(\tau',z') = J_g^{-2}\,\lambda_g\, j_g\, U_n(g)\, h_1(\tau, z).
\end{equation}
When $h_1(\tau,z)\ne0$, any isomorphism of surface pairs extending $\psi_g$ induces $\Psi_{N,\lambda_g}$ on the normal bundle.
\end{lemma}

\begin{proof}
Since $\nu+3n=12+2n$ is even, $\chi_n=\varepsilon^{-\nu-3n}$ defines a character of $\SL_2(\Z)$.
The values $\chi_n(S)=-\ee(n/4)$ and $\chi_n(T)=\ee(-\nu/24-n/8)$ are the constant factors of $\lambda_S,\lambda_T$, respectively.
By equation~\eqref{eq:U-rho-compare}, for $\widetilde g=(g,\phi)\in\{\widetilde S,\widetilde T\}$ and $m\ge1$ we have
\[
  \chi_n(g)^m j_g U_{nm}(g)
  =\phi(\tau)\,\varepsilon(\widetilde g)^{-\nu m}\rho_{nm}(\widetilde g).
\]
Setting $m=1$ and using the transformation law of $\eta$, equation~\eqref{eq:b1-scale-cond} is equivalent to $\eta^\nu h_1$ transforming with weight $(9-n)/2$, index $1$, and multiplier representation $\rho_n$.
By equation~\eqref{eq:W-j-formula}, its $j$-th component is $\theta_{\lambda(j)}$ if $s\mid j$ and zero otherwise.
The $T$-transformation follows from equation~\eqref{eq:lambda-j-norm}. For the $S$-transformation, we use the following formula \cite[\S 1, immediately before Example 1.9]{CleryGritsenko13}.
\begin{equation}\label{eq:theta-R-S}
  \theta_\lambda(-1/\tau, z/\tau)
  = (-\ii\tau)^{(9 - n)/2} (\det R)^{-1/2}\,\ee\!\left(\frac{B(z, z)}{2\tau}\right) \sum_{\mu \in R^\vee/R} \ee(-B(\lambda, \mu))\,\theta_\mu(\tau, z).
\end{equation}
If $s\mid j,j'$, then $B(\lambda(j),\lambda(j'))\equiv jj'/n\pmod\Z$.
By Section~\ref{subsec:sections}, as $j'$ varies, each coset appears $s$ times, and $s/\sqrt n=(\det R)^{-1/2}$.
Therefore, when $s\mid j$, the normalized sum in equation~\eqref{eq:theta-R-S} becomes $n^{-1/2}\sum_{s\mid j'}\ee(-jj'/n)\theta_{\lambda(j')}$.
When $s\nmid j$, this sum cancels within each coset. Since $(-\ii\tau)^{(9-n)/2}=s_n(\sqrt\tau)^{9-n}$, we obtain the $S$-transformation.

If an extension of $\psi_g$ induces $\Psi_{N,t}$ on the normal bundle, then by $\widehat h_1=h_1$ and Proposition~\ref{prop:naturality}~(4), equation~\eqref{eq:b1-scale-cond} also holds with $\lambda_g$ replaced by $t$.
If $h_1(\tau,z)\ne0$, then invertibility of $U_n(g)$ gives $t=\lambda_g$.
\end{proof}

\subsection{Isomorphisms of surface pairs and the discriminant of the deformation family}\label{subsec:disc-rigidity}

\begin{proposition}[Isomorphism criterion at finitely many heights]\label{prop:finite-isom}
Let $(Z,E),(Z',E')$ be pairs consisting of a reduced projective surface of pure dimension two and a smooth elliptic curve as boundary.
Assume that both surfaces are smooth along their boundaries and that $K_Z(E),K_{Z'}(E')$ are trivial in neighborhoods of the respective boundaries.
Let the normal bundles $N=N_{E/Z}$ and $N'=N_{E'/Z'}$ both have degree $n>0$, and let $\delta,\delta'$ be period presentations of $(E,N),(E',N')$, respectively.
Assume that both surfaces are the $\Proj$ of their respective Rees rings for the pole order filtration and that for each $m\ge1$ the restriction $H^0(Z,\cO_Z(mE))\to S_m$ and the analogous restriction on $Z'$ are surjective.

Formally complete both surfaces along their boundaries and write $\mathfrak X,\mathfrak X'$ for the resulting formal neighborhoods. For $\nu$ in Definition~\ref{def:formal-completion} we use the identity maps of the respective normal bundles.
Let $u=(f,\lambda_N):(E,N)\xrightarrow{\sim}(E',N')$ be an isomorphism of pairs and write $f^*\eta_{\delta'}=\lambda_0\eta_\delta$, $\Omega=\Omega_{\eta_\delta}$, and $\Omega'=\Omega_{\eta_{\delta'}}$.
Using the bases $\sigma^\delta_m,\sigma^{\delta'}_m$ in Proposition~\ref{prop:naturality}, write $\widehat h_m,\widehat h'_m$ for the columns of components of the harmonic coefficients $c_{\eta_\delta}(\mathfrak X),c_{\eta_{\delta'}}(\mathfrak X')$. Then the following three conditions are equivalent.
\begin{enumerate}
  \item The map $u$ is induced by an isomorphism $\Psi$ of surface pairs whose completion $\widehat\Psi$ satisfies $\widehat\Psi^*\Omega'=\lambda_0\Omega$.
  \item For all $m\ge1$, we have $\widehat h'_m=\lambda_0^2 R_m(u)\widehat h_m$.
  \item The equality in (2) holds for all heights $m$ with $Q_m\ne0$.
\end{enumerate}
The isomorphism in (1) is unique if it exists. For $n\ge5$, (1) is equivalent to the equality $\widehat h'_1=\lambda_0^2R_1(u)\widehat h_1$ at height $1$.
\end{proposition}

\begin{proof}
The implication from (1) to (2) follows from Proposition~\ref{prop:naturality}~(4), and (2) clearly implies (3).

Assume (3). Write $\operatorname{res}_m:H^0(Z,\cO_Z(mE))\to\widehat{\mathcal A}_m$ for restriction to the completion.
Since each $\ell_m\rho_m\operatorname{res}_m$ is surjective, all $\rho_m$ are isomorphisms by Section~\ref{subsec:formal-neighborhood}. Matching the leading coefficient by a global section and lowering the pole order of the difference shows that $\operatorname{res}_m$ is also surjective since $\widehat{\mathcal A}_0=\C$.
The complement of the boundary is the affine open set $D_+(s)$ for the homogenizing variable $s$ of the Rees ring, so each projective irreducible component meets the boundary. A section vanishing on the completion vanishes in the local ring at each point of the boundary and hence vanishes globally by reducedness.
Thus $\operatorname{res}_m$ is an isomorphism, and the same holds for $Z'$.
By Corollary~\ref{cor:harmonic-comparison}, $u$ extends to a unique formal isomorphism $\widehat\Psi$.
The maps $\operatorname{res}_m^{-1}\widehat\Psi^*\operatorname{res}'_m$ respect multiplication and the inclusions in the pole order filtration and give a graded isomorphism of Rees rings sending $s'$ to $s$.
Near the boundary, the isomorphism $\Psi:Z\to Z'$ obtained by applying $\Proj$ pulls back ratios of sections of the same degree, so its completion agrees with $\widehat\Psi$. Proposition~\ref{prop:naturality} (1) gives (1). The extension is unique since its action on global sections is determined.
For $n\ge5$, Theorem~\ref{thm:hp0-table} gives $Q_m=0$ for $m\ge2$.
\end{proof}

Below we assume $1\le n\le4$. Then $R$ is $E_8,E_7,E_6,D_5$, respectively (Section~\ref{subsec:lattice-types}).
Let $r=9-n$ be its rank, $\Phi$ its root system, and $W$ its Weyl group,
and write $\sum_{i=1}^r m_i\alpha_i$ for the expansion of the highest root in simple roots.
With $m_0=1$, we have $\#\{0\le i\le r\mid m_i=m\}=\dim Q_m$ (Theorem~\ref{thm:hp0-table}).

Fix $\tau$, and define the line bundle $L_B$ on $T_\tau=(R\otimes\C)/(R+\tau R)$ by the factor of automorphy $\ee(-B(v,z)-\tau B(v,v)/2)$ for $z\mapsto z+u+\tau v$ ($u,v\in R$).
Since every root reflection fixes $O,D_i$ and belongs to $\Adm_Y$, the function $h_{m,j}$ is $W$-invariant, and
by equation~\eqref{eq:orbit-decomp} it is an element of degree $m$ in $A_\tau=\bigoplus_{m\ge0}H^0(T_\tau,L_B^m)^W$.
Since $h(\tau,z)\in\mathcal M_\tau$ by Theorem~\ref{thm:ghk-is-lift}, evaluation defines a graded ring homomorphism
\[
  \phi_\tau: D_\tau\longrightarrow A_\tau,\qquad
  (\phi_\tau F)(z)=F\bigl(h(\tau,z)\bigr).
\]
By the height-$1$ formula \eqref{eq:W-j-formula}, it is an isomorphism in degree $1$.

A surface pair $(Z_h,E)$ realizing $h\in\mathcal M_\tau$ and satisfying the hypotheses of Proposition~\ref{prop:finite-isom} is unique up to an isomorphism inducing the identity on the boundary and on the normal bundle
(Theorem~\ref{thm:cone-deform}~(3), (4) and the proof of Proposition~\ref{prop:finite-isom}).
For each root $\alpha\in\Phi$,
set $H_\alpha=H_\alpha(\tau)=\ker(B(\alpha,-): T_\tau\to E_\tau)$.

\begin{lemma}[Discriminant of the mirror family]\label{lem:disc-test}
For each $\tau\in\HH$, the set of $h\in\mathcal M_\tau$ for which $Z_h\setminus E$ is singular
is the zero locus of a homogeneous polynomial $\Delta_\tau\in D_\tau$ of weight $2|\Phi|/r$.
For all $\tau$ outside a discrete subset of $\HH$,
\begin{equation}\label{eq:disc-divisor}
  \operatorname{div}(\phi_\tau\Delta_\tau)=2\sum_{\alpha>0}H_\alpha.
\end{equation}
\end{lemma}

\begin{proof}
We use the family \eqref{eq:universal-cone} (see \cite{Looijenga77,Looijenga78}). For $n\le3$, let $f(x)=0$ be its equation at $s=1$.
Since the top-weight parts of the partial derivatives form a regular sequence, $D_\tau[x]/(\partial_i f)$ is a free $D_\tau$-module of rank $10,9,8$, respectively. The determinant $\Delta_\tau$ of multiplication by $f$ has weight $60,36,24$, respectively.
For $n=4$, let $M_1,M_2$ be the symmetric matrices of the two quadrics in five variables including $s$, and let $\Delta_\tau$ be the discriminant of $\det(uM_1+vM_2)$. Its weight is $16$.
Multiplication in the theta basis depends holomorphically on $\tau$, and the degrees of the generators and relations as well as $\dim T^1_{-m}$ are constant.
Hence we can locally choose the generators, relations, and representative maps $P_{\lambda,m}$ holomorphically.
By Theorem~\ref{thm:normal-form}, $h_m(Z_t)$ is holomorphic in $(\tau,t)$. By Theorem~\ref{thm:cone-deform} the coefficients of the inverse transformation are also holomorphic in $\tau$, so $\Delta_\tau(h(\tau,z))$ is locally holomorphic and its zero set is independent of the choices.

For every $\chi\in\cT_{\Pic(Y)}$, if we write $\chi|_K=\chi^O_{\tau,z}|_K$, then Lemma~\ref{lem:character-restriction} and Theorem~\ref{thm:ghk-is-lift} give $Z_\chi\cong Z_{h(\tau,z)}$.
Hence by Proposition~\ref{prop:mirror-fibres}~(1), the periods with $\phi_\tau\Delta_\tau\equiv0$ do not fill all of $\HH$, and since they are locally the common zeros of the theta coefficients, they form a discrete set.
We exclude these below.

Let $\alpha_O\in K$ be the lift of $\alpha\in\Phi$ orthogonal to $O$.
If $[z]\in H_\alpha$, then $B(\alpha,z)+a\tau\in\Z$ for some $a\in\Z$.
Therefore $(\alpha_O+aD)^2=-2$ and $\chi^O_{\tau,z}(\alpha_O+aD)=1$ (equation~\eqref{eq:standard-character}). By Proposition~\ref{prop:mirror-fibres}~(2), $\phi_\tau\Delta_\tau$ vanishes on $H_\alpha$.
Since the root reflection acts trivially on the fiber of $L_B$ there, $W$-invariance implies that the vanishing order is even.

By $W$-invariance and comparing traces, we have $\sum_{\alpha\in\Phi}B(\alpha,x)B(\alpha,y)=(2|\Phi|/r)B(x,y)$.
Therefore $2\sum_{\alpha>0}H_\alpha$ and $L_B^{2|\Phi|/r}$ have the same Chern class.
The difference $\operatorname{div}(\phi_\tau\Delta_\tau)-2\sum_{\alpha>0}H_\alpha$ is an effective divisor having zero intersection number with $L_B^{r-1}$, and is therefore zero.
\end{proof}

\begin{lemma}[Automorphisms preserving the discriminant]\label{lem:disc-rigidity}
Let $1 \le n \le 4$.
\begin{enumerate}
  \item For all $\tau\in\HH$ outside an at most countable set of exceptions, $\phi_\tau : D_\tau \to A_\tau$ is an isomorphism of graded rings.
  \item Assume that $E_\tau$ does not have complex multiplication. If a graded automorphism of $A_\tau$ preserves the image of $\bigcup_{\alpha>0}H_\alpha$ in $\Proj A_\tau=T_\tau/W$ and is the identity in degree $1$, then it is the identity in all degrees.
\end{enumerate}
\end{lemma}

\begin{proof}
(1) Since $R$ is a coroot lattice, by Looijenga \cite[(2.6), (2.7), (4.2.1)]{Looijenga76}, for general $\tau$ the ring $A_\tau$ is a polynomial ring with weights $m_0,\dotsc,m_r$.
Indeed, expressing the monomials in the formal generators in each weight in terms of the basis of $W$-orbit sums of $\vartheta_{m,\lambda}$, the determinant is a nonzero convergent series in rational powers of $q$. The zeros over all weights together with the exceptions of Lemma~\ref{lem:disc-test} are at most countable in total.
Fix $\tau$ avoiding these. Letting $U$ be the complement of the zero section in $L_B^{-1}$, we have $\Spec A_\tau\setminus\{0\}\cong U/W$.
The codimension-$1$ ramification of $U\to U/W$ lies over $H_\alpha$ and can be written locally as $x=u^2$.
By equation~\eqref{eq:disc-divisor}, at a general point of the branch locus $\phi_\tau\Delta_\tau$ is a unit multiple of $x$.
Therefore any homogeneous derivation $\delta$ of degree $-k<0$ annihilating $\phi_\tau\Delta_\tau$ lifts holomorphically at a general point of the ramification locus via $\delta u=(\delta x)/(2u)$. Since $U$ is smooth, it extends across the locus of codimension at least $2$.
In the tangent bundle exact sequence $0\to\cO_U\to T_U\to p^*T_{T_\tau}\to0$ of the projection $p: U\to T_\tau$, the left map can be written as $1\mapsto v\partial_v$ in a fiber coordinate $v$. The spaces of global sections of weight $-k$ of the two outer terms are $H^0(T_\tau,L_B^{-k})$ and $H^0(T_\tau,T_{T_\tau}\otimes L_B^{-k})$, respectively, both of which vanish. Hence $\delta=0$.

By Theorem~\ref{thm:cone-deform}~(2), $D_\tau$ is also a polynomial ring with the same weights.
Let $\mathfrak d=(D_\tau)_+$ and $\mathfrak a=(A_\tau)_+$ be the ideals of positive-degree elements.
Suppose that the map $\mathfrak d/\mathfrak d^2\to\mathfrak a/\mathfrak a^2$ induced by $\phi_\tau$ is not an isomorphism, and let $k$ be the largest weight in which it fails to be an isomorphism.
In weights $m>k$, we can choose the images of the generators of $D_\tau$ as generators of $A_\tau$. In weight $k$, extending a basis of the image to choose generators yields a variable $y$ that does not appear in any element of $\phi_\tau(D_\tau)$.
Then $\partial/\partial y$ annihilates $\phi_\tau\Delta_\tau$, a contradiction. Thus the map is an isomorphism in every weight, and by induction on the weight, $\phi_\tau$ is an isomorphism.

(2) Let $V=R\otimes\C$, $\Lambda=R+\tau R$, and $\widetilde W=\Lambda\rtimes W$, and let $\sigma$ be the induced automorphism of $V/\widetilde W$.
The branch divisor of $T_\tau\to T_\tau/W$ consists of the images of the $H_\alpha$, and all ramification indices are $2$.
Since $\sigma$ preserves this divisor and the ramification indices, by the covering theory of torus quotients \cite[\S\S 1, 3.1]{Catanese24} it lifts to a biholomorphic map of $V$ normalizing $\widetilde W$.

Since the elements of $\widetilde W$ with finite conjugacy class are precisely those of $\Lambda$, the differential of the lift is $\Lambda$-periodic and hence constant.
Hence the lift can be written as $z\mapsto Mz+a$, with $M\Lambda=\Lambda$, $MWM^{-1}=W$, and $a\bmod\Lambda\in T_\tau^W=(R^\vee+\tau R^\vee)/\Lambda$.
Since $\operatorname{End}(E_\tau)=\Z$, we have $M\in\GL(R)$, and irreducibility together with the determinant yields $M^*B=B$.
Modulo $W$, $M$ is the identity for $E_8,E_7$ and is restricted to $\pm1$ for $E_6,D_5$.

Translation by $a=u+\tau v$ ($u,v\in R^\vee$) sends the degree-$1$ basis $\theta_\xi$ ($\xi\in R^\vee/R$), up to a common factor, to $\ee(B(\xi,u))\theta_{\xi+v}$.
By assumption, $\xi\mapsto\pm\xi+v$ is the identity, so setting $\xi=0$ gives $v\in R$.
Since the discriminant groups of $E_6,D_5$ are cyclic groups of orders $3,4$, respectively, the minus sign is excluded.
Since the bilinear form on the discriminant group is nondegenerate, we get $u\in R$, and hence $\sigma=\id$.
Fixing $0\ne f\in(A_\tau)_1$, for every $s_m\in(A_\tau)_m$, both $s_m/f^m$ and $f$ are fixed, so $s_m$ is also fixed.
\end{proof}

\subsection{Isomorphisms from changes of period}\label{subsec:mirror-isom}

\begin{theorem}\label{thm:mirror-isom}
Let $1\le n\le9$. For $g\in\{S,T\}$ and $(\tau,z)\in\HH\times(R\otimes\C)$, there exists a unique isomorphism
$\Psi_g:(Z,E)_{(\tau,z)}\to(Z,E)_{g(\tau,z)}$ inducing $\psi_g$ on the boundary and $\Psi_{N,\lambda_g}$ on the normal bundle.
Moreover, the following hold.
\begin{enumerate}
  \item $\Psi_g^*\Omega'_{\mathrm{add}}=J_g^{-1}\Omega_{\mathrm{add}}$.
  \item The composition of these isomorphisms depends only on the element of $\SL_2(\Z)$ represented by the product of $S,T$, and the identity element corresponds to the identity isomorphism.
\end{enumerate}
\end{theorem}

\begin{proof}
Uniqueness follows from Proposition~\ref{prop:finite-isom}. Assertion (1) follows from the equality on the completion in that proposition and the residue isomorphism~\eqref{eq:mirror-residue}.
The case $n \ge 5$ follows immediately from Lemma~\ref{lem:level-one-scale} and Proposition~\ref{prop:finite-isom}.

Let $n\le4$. First consider the case where $E_\tau,E_{\tau'}$ do not have complex multiplication and $\tau,\tau'=g\tau$ avoid the exceptions of Lemma~\ref{lem:disc-test} and Lemma~\ref{lem:disc-rigidity}~(1).
The isomorphism $T_\tau\to T_{\tau'}$, $z\mapsto z/J_g$, maps $H_\alpha(\tau)$ to $H_\alpha(\tau')$. Define a graded ring isomorphism $P_g: A_{\tau'}\to A_\tau$ in degree $m$ by $(P_g f)(z)=\lambda_g^{-m}f(z/J_g)$.

Set $u=\delta_{\tau'}\circ u_{g,1}\circ\delta_\tau^{-1}$. The bijection $\Gamma_u:\mathcal M_\tau\xrightarrow{\sim}\mathcal M_{\tau'}$ of Section~\ref{sec:harmonic} maps the zero locus of one discriminant onto that of the other.
Indeed, changing the identifications of the boundary and normal bundle of $(Z_h,E)$ along $u$ gives wall coordinates $\Gamma_u(h)$. By Proposition~\ref{prop:finite-isom}, the surface pair with these wall coordinates is unique up to isomorphism.
By Theorem~\ref{thm:harmonic-projection}, $h\mapsto\widehat h$ is a weight-preserving triangular polynomial transformation.
Hence the components of $\widehat h_m$ also generate $D_\tau$, and by Proposition~\ref{prop:naturality}~(4), pullback by this bijection gives a graded ring isomorphism
\[
  K_g: D_{\tau'}\longrightarrow D_\tau,\qquad
  K_g(\widehat h'_m)=J_g^{-2}j_g U_{nm}(g)\widehat h_m.
\]

By Lemma~\ref{lem:disc-rigidity}~(1), $F=\phi_\tau K_g$ and $G=P_g\phi_{\tau'}$ are isomorphisms from $D_{\tau'}$ to $A_\tau$, and by Lemma~\ref{lem:level-one-scale} they agree in degree $1$.
The preimages of $\Delta_{\tau'}=0$ under $\Spec F,\Spec G$ are both the cone over the image of the root walls in equation~\eqref{eq:disc-divisor}.
Hence $FG^{-1}$ is the identity by Lemma~\ref{lem:disc-rigidity}~(2).
Applying both maps to $\widehat h'_m$ gives $\widehat h_m(g(\tau,z))=J_g^{-2}\lambda_g^m j_g U_{nm}(g)\widehat h_m(\tau,z)$.
By real analyticity, this equality extends from a dense set to the entire domain, and Proposition~\ref{prop:finite-isom} yields $\Psi_g$.

(2) A product representing the identity element is the identity on the boundary, and when $h_1\ne0$ it is also the identity on the normal bundle by Proposition~\ref{prop:naturality}~(4).
Since $h_{1,0}=\eta^{-\nu}\theta_0\not\equiv0$, this condition holds on a dense open set. The conclusion follows from continuity and uniqueness.
\end{proof}

\subsection{Elliptic translations and transformation laws}\label{subsec:elliptic-trans}

\begin{proposition}\label{prop:elliptic-trans}
Let $u,v\in R$. The translation $t_v$ in equation~\eqref{eq:eichler-translation} induces an isomorphism of mirror surface pairs from $(\tau,z)$ to $(\tau,z+u+\tau v)$.
This isomorphism is the identity on the boundary and preserves $\Omega_{\mathrm{add}}$. Pullback on sections of the normal bundle is multiplication by $\lambda_v(\tau,z)=\ee(-B(v,z)-\tau B(v,v)/2)$.
\end{proposition}

\begin{proof}
By equations~\eqref{eq:standard-character} and \eqref{eq:eichler-translation}, for $\beta\in\Pic(Y)$ we have
\[
  \chi^O_{\tau,z+u+\tau v}(\beta)=\lambda_v(\tau,z)^{\beta\cdot D}\chi^O_{\tau,z}(t_v\beta).
\]
Hence by homogeneity and translation invariance, the $h_{m,j}$ in equation~\eqref{eq:chosen-components} are multiplied by $\lambda_v^m$ and the product coefficients by $\lambda_v^{a+b-c}$.
Writing $f'_{m,j}$ for the translated basis, the assignments $s\mapsto s$ and $f'_{m,j}s^m\mapsto\lambda_v^m f_{m,j}s^m$ give an isomorphism of Rees rings.
On the section ring of the boundary, each degree-$m$ part is multiplied by $\lambda_v^m$, so the map on the boundary is the identity.
Invariance of $\Omega_{\mathrm{add}}$ follows from uniqueness given the residue.
\end{proof}

\begin{proof}[Proof of Theorem~\ref{thm:main-jacobi}~(1) and (2)]
For $g=S,T$, apply Proposition~\ref{prop:naturality}~(4) with $\lambda_0=J_g^{-1}$ to the isomorphism of Theorem~\ref{thm:mirror-isom}.
Assertion (1) follows from $R_m(u_{g,\lambda_g})=\lambda_g^m j_g U_{nm}(g)$ for $m>0$, $R_0=1$, and $(U_{nc}(g)^{-1})^{\mathsf{T}}=\overline{U_{nc}(g)}$ for $c>0$.
Assertion (2) follows by applying Proposition~\ref{prop:naturality}~(4) to the isomorphism of pairs $u$ induced by Proposition~\ref{prop:elliptic-trans}, with $\lambda_0=1$ and $R_m(u)=\lambda_v^m I_{nm}$ for $m>0$.
\end{proof}

\section{Weak mixed mock Jacobi forms and examples}\label{sec:mock-theta}

\subsection{Weak mixed mock Jacobi forms of lattice index}

Let $(\Lambda,B)$ be a positive-definite even lattice of rank $r$, and let $\rho:\Mp_2(\Z)\to\GL(V)$ be a finite-dimensional representation.
Fix a weight $k\in\frac12\Z$ and an index $m\in\Z_{\ge0}$.
For $\gamma=(g,j(\gamma,\tau))\in\Mp_2(\Z)$, we write $g=\bigl(\begin{smallmatrix}a&b\\ c&d\end{smallmatrix}\bigr)$ and $j(\gamma,\tau)^2=c\tau+d$.
The transformation laws below follow those of holomorphic Jacobi forms \cite{EichlerZagier85}, \cite[\S 1]{CleryGritsenko13}. For Jacobi forms with real-analytic completions, see \cite[\S 7.2]{DMZ12}, \cite[\S 2.4]{Alexandrov25}.

\begin{definition}\label{def:mock-jacobi}
\begin{enumerate}
  \item If $\phi:\HH\times(\Lambda\otimes\C)\to V$ is real-analytic in $\tau$ and holomorphic in $z$, and for all $u,v\in\Lambda$ and $\gamma\in\Mp_2(\Z)$ satisfies
  \begin{align}
    \phi(\tau, z + u + \tau v) &= \ee\!\left(-m B(v, z) - \frac{m\tau}{2} B(v, v)\right)\phi(\tau, z), \label{eq:jacobi-ell} \\
    \phi\!\left(\gamma\tau, \frac{z}{c\tau + d}\right) &= j(\gamma, \tau)^{2k}\,\ee\!\left(\frac{m c B(z, z)}{2(c\tau + d)}\right)\rho(\gamma)\,\phi(\tau, z) \label{eq:jacobi-mod},
  \end{align}
  then we call $\phi$ a \emph{real-analytic Jacobi form} of weight $k$, index $m$, and multiplier representation $\rho$.
  If for every $A>0$ and every compact set $K\subset\Lambda\otimes\R$ there exists $C>0$ such that
  $\phi(\tau,\alpha+\tau\beta)=O(\exp(Cy))$ as $y=\operatorname{Im}\tau\to\infty$ uniformly for $|\operatorname{Re}\tau|\le A$ and $\alpha,\beta\in K$, then we say that $\phi$ has \emph{weak growth}.
  \item We use the holomorphic limit of Section~\ref{subsec:intro-anomaly}.
  For a real-analytic Jacobi form $\widehat\phi$ with weak growth and a holomorphic limit, we define ``depth at most $d$'' inductively with respect to a nonnegative integer $d$ (\cite{Zwegers02,DMZ12,ABMP18}, \cite[\S\S 2.2--2.4]{Alexandrov25}).
  For $d=0$, we require holomorphicity in $\tau$, and call such a form a \emph{weakly holomorphic Jacobi form}.
  For $d\ge1$, we impose a finite-sum representation of the form
  \begin{equation}\label{eq:depth-recursion}
    \partial_{\bar{\tau}} \widehat{\phi}
    = \sum_{j} y^{-s_j}\, L_j\bigl(\overline{g_j} \otimes \widehat{\psi}_j\bigr).
  \end{equation}
  Here $s_j\in\frac12\Z$, and $g_j$ is a holomorphic vector-valued modular form of weight $2-s_j$ and multiplier representation $\sigma_j$ that is also holomorphic at the cusps.
  Each $\widehat\psi_j$ is a real-analytic Jacobi form of weight $k-s_j$, index $m$, and multiplier representation $\rho_j$, of depth at most $d-1$.
The representation spaces of $\sigma_j,\rho_j$ are $U_j,V_j$, respectively, and $L_j:\overline{U_j}\otimes V_j\to V$ is an $\Mp_2(\Z)$-equivariant linear map.
  When there exists a $d$ satisfying this condition, we call its minimum the \emph{depth} of $\widehat\phi$.
  \item When the depth of $\widehat\phi$ is finite, let $\phi$ be its holomorphic limit, and call the pair $(\phi,\widehat\phi)$ a \emph{weak mixed mock Jacobi form}.
  We call $\phi$ the holomorphic part and $\widehat\phi$ the completion, and let the depth of the pair be the depth of its completion.
  In the case $\Lambda=0$, $m=0$, we call it a \emph{weak mixed mock modular form}.
\end{enumerate}
\end{definition}

The condition is preserved if the depth bound is increased. Under tensor products, the weights and indices add, and the holomorphic limit is the tensor product of the holomorphic limits of the factors. By the Leibniz rule, the depth is at most the sum of the depths of the two factors.
The holomorphic part is holomorphic in $z$ and satisfies the elliptic transformation law \eqref{eq:jacobi-ell}.

When $r=m=0$, $d=1$, each $g_j$ is a cusp form, and each $\widehat\psi_j$ is constant, we obtain an ordinary mock modular form.
Moreover, $E_2$ and $\widehat E_2=E_2-3/(\pi y)$ give an example of weight $2$ and depth $1$, where in equation~\eqref{eq:depth-recursion} we can choose $s_j=2$ and $g_j=\widehat\psi_j=1$.

\subsection{Theta decomposition}\label{subsec:theta-decomp}

Let $m>0$. For each $\lambda\in\Lambda^\vee/m\Lambda$, define the lattice theta series by
\begin{equation}\label{eq:lattice-theta}
  \vartheta_{m,\lambda}(\tau, z)
  = \sum_{\xi \in \lambda + m\Lambda} \ee\!\left(\frac{\tau B(\xi, \xi)}{2m} + B(\xi, z)\right).
\end{equation}
Sending $\lambda$ to $\lambda/m$ identifies $\Lambda^\vee/m\Lambda$ with the discriminant group of the lattice $(\Lambda,mB)$.
Its order is $m^r\det\Lambda$, and its quadratic form is $\mathfrak q_{\Lambda,m}(\lambda)=B(\lambda,\lambda)/(2m)\bmod\Z$.

\begin{proposition}[Theta decomposition]\label{prop:theta-decomp}
\begin{enumerate}
  \item $(\vartheta_{m,\lambda})_\lambda$ satisfies the elliptic transformation law \eqref{eq:jacobi-ell} and the transformation laws
  \begin{align*}
    \vartheta_{m,\lambda}(\tau + 1, z)
      &= \ee\!\left(\frac{B(\lambda, \lambda)}{2m}\right)\vartheta_{m,\lambda}(\tau, z), \\
    \vartheta_{m,\lambda}\!\left(-\frac{1}{\tau}, \frac{z}{\tau}\right)
      &= \left(\frac{\tau}{\ii}\right)^{r/2} \bigl(\det(\Lambda)\,m^r\bigr)^{-1/2}\,\ee\!\left(\frac{m B(z, z)}{2\tau}\right)
         \sum_{\mu \in \Lambda^\vee/m\Lambda} \ee\!\left(-\frac{B(\lambda, \mu)}{m}\right)\vartheta_{m,\mu}(\tau, z).
  \end{align*}
  That is, it has weight $r/2$ and index $m$, and transforms under the Weil representation $\rho_{\Lambda,m}$ of the discriminant group above.
  \item A real-analytic Jacobi form $\widehat\phi$ of weight $k$, index $m$, and multiplier representation $\rho$ can be written uniquely as
  \begin{equation}\label{eq:theta-decomp}
    \widehat\phi(\tau,z)=\sum_{\lambda\in\Lambda^\vee/m\Lambda}\widehat\phi_\lambda(\tau)\,\vartheta_{m,\lambda}(\tau,z).
  \end{equation}
  The coefficient vector $(\widehat\phi_\lambda)_\lambda$ is a real-analytic modular form of weight $k-r/2$ and multiplier representation $\rho\otimes\rho_{\Lambda,m}^\vee$.
  This correspondence preserves holomorphicity and weak growth in both directions.
  \item $\widehat\phi$ is the completion of a weak mixed mock Jacobi form if and only if $(\widehat\phi_\lambda)_\lambda$ is the completion of a vector-valued weak mixed mock modular form.
  In this case their depths are equal, and their holomorphic parts $\phi$ and $(\phi_\lambda)_\lambda$ satisfy $\phi=\sum_\lambda \phi_\lambda\vartheta_{m,\lambda}$.
\end{enumerate}
\end{proposition}

\begin{proof}
(1) Substitute $\lambda/m$ into the transformation law for the coset theta vector of the lattice $(\Lambda,mB)$ \cite[\S 1, immediately before Example 1.9]{CleryGritsenko13}.

(2) Expand $\widehat\phi$ in a Fourier series in $z$ as $\sum_{\xi\in\Lambda^\vee}c(\tau;\xi)\ee(B(\xi,z))$.
By equation~\eqref{eq:jacobi-ell}, $\widehat\phi_{[\xi]}(\tau)=q^{-B(\xi,\xi)/(2m)}c(\tau;\xi)$ depends only on $\xi\bmod m\Lambda$.
Hence we obtain \eqref{eq:theta-decomp}. The transformation law follows from (1) and the linear independence of the theta series.
Fix a representative of each coset. The Fourier integral over the real torus $(\Lambda\otimes\R)/\Lambda$ preserves holomorphicity and weak growth.
The converse follows from \eqref{eq:theta-decomp}. Indeed, for $z=\alpha+\tau\beta$, the absolute value of each term of the theta series is
$|q|^{B(\xi+m\beta,\xi+m\beta)/(2m)-mB(\beta,\beta)/2}$.

(3) The theta decomposition preserves the existence of the holomorphic limit in both directions. Indeed, both the Fourier integral in (2) and the finite sum \eqref{eq:theta-decomp} apply to the holomorphic extension with $\bar\tau$ treated as an independent variable, and commute with the holomorphic limit by locally uniform convergence.
Assuming weak growth and the existence of a holomorphic limit, we show by induction on $d$ that the condition of having depth at most $d$ is equivalent for both.
The case $d=0$ follows from (2). Let $d\ge1$, and let $\widehat u_j$ be the vector of theta coefficients of $\widehat\psi_j$ in equation~\eqref{eq:depth-recursion}.
Since all indices are $m$ and $\vartheta_{m,\lambda}$ is holomorphic in $\tau$, comparing coefficients yields
\[
  \partial_{\bar\tau}(\widehat\phi_\lambda)_\lambda
  =\sum_j y^{-s_j}(L_j\otimes 1)(\overline{g_j}\otimes\widehat u_j).
\]
Since $\widehat u_j$ has weight $(k-r/2)-s_j$ and depth at most $d-1$ by induction, $(\widehat\phi_\lambda)_\lambda$ has depth at most $d$.
Conversely, contracting the tensor product of $(\widehat\phi_\lambda)_\lambda$ and the theta vector of depth $0$ between the Weil representation and its dual yields $\widehat\phi$. This operation does not increase the depth.
\end{proof}

\subsection{Weight, depth, and principal congruence subgroups}

\begin{proof}[Proof of Theorem~\ref{thm:main-jacobi}~(3)--(5)]
(3) The weights and indices follow from (1) and (2). By Section~\ref{subsec:scale}, the multiplier representation of $\widehat h_m$ is $\varepsilon^{-\nu m}\rho_{nm}$.
For $\widehat \alpha_{a,b;c}$, we form the tensor product of the two inputs and the dual of the output, so the multiplier representation is $\varepsilon^{-\nu\ell}(\rho_{na}\otimes\rho_{nb}\otimes\rho_{nc}^\vee)$. When $c=0$, the output carries the trivial representation.

We examine the growth of the completion.
For positive index, by equations~\eqref{eq:orbit-decomp} and \eqref{eq:chosen-components}, each component of $\phi_\lambda(\tau)$ is the product of a rational power of $q$ and a convergent power series. Hence, by the estimate in Proposition~\ref{prop:theta-decomp}~(2), the holomorphic part has at most exponential growth.
For index $0$, the same conclusion follows from the product matrix $M$ and multiplication by the unit.
For $t\ge y\ge1$, $M^*(\operatorname{Re}\tau-\ii t)$ is uniformly bounded, and
$\int_y^\infty(y+t)^{-s}\,\mathrm dt=O(y^{1-s})$ ($s=3/2,2$).
Therefore, by induction on the height and level via iterated integration of the anomaly equations, the completions also have weak growth.

Next we bound the depth by induction on height.
By Theorem~\ref{thm:main-anomaly}, the holomorphic limits of $\widehat h_m,\widehat \alpha_{a,b;c}$ are $h_m,\alpha_{a,b;c}$, respectively.
Since $\widehat h_1=h_1$ and $\widehat \alpha_{a,b;a+b}$ are holomorphic, they have depth $0$.
Since the product matrix $M$ with $a+b=m$ consists of product coefficients of level $0$, it is a modular form of weight $1/2$ and multiplier representation $\rho_{na}\otimes\rho_{nb}\otimes\rho_{nm}^\vee$, and by equation~\eqref{eq:product-matrix} it is also holomorphic at the cusps.
Equation~\eqref{eq:intro-anomaly-wall} contracts the two input indices of $\overline M$ with $\widehat h_a\otimes\widehat h_b$.
By induction, this tensor product has depth at most $(a-1)+(b-1)=m-2$, so by Definition~\ref{def:mock-jacobi}~(2), $\widehat h_m$ has depth at most $m-1$.

Let $\ell=a+b-c>0$. In the $S_a\otimes S_b\to S_c$ component of equation~\eqref{eq:intro-anomaly-prod}, the output degrees of $\cR^{(s)}$ are $a-s,b-s,c$ in order.
The factors tensored with $\widehat h_s$ are $\widehat \alpha_{a-s,b;c},\widehat \alpha_{a,b-s;c},\widehat \alpha_{a,b;c+s}$ in order. Terms with negative indices are omitted. For an input of degree $0$, we use multiplication by the unit at level $0$, and zero otherwise.
When the output degree of $\cR^{(s)}$ is positive, we use $y^{-3/2}\overline M$; when it is zero, we use $y^{-2}$ and the constant $1$ of the trivial representation.
The tensor product has index $\ell$ and weight smaller than that of $\widehat \alpha_{a,b;c}$ by $3/2,2$, respectively. The contraction is the evaluation obtained by identifying the conjugate of a unitary representation with its dual.
Since the tensor product has depth at most $(s-1)+(\ell-s)=\ell-1$, $\widehat \alpha_{a,b;c}$ has depth at most $\ell$.
This proves (3).

Part (4) follows by applying Proposition~\ref{prop:congruence-level} to the projective classes of the matrices in (1).
The assertions on depth and the holomorphic part in (5) follow from Proposition~\ref{prop:theta-decomp}~(3), and the expression by curve classes is given by equation~\eqref{eq:orbit-decomp}.
\end{proof}

\subsection{Generating series and product coefficients at low heights}\label{subsec:low-heights}

The del Pezzo surface column of Table~\ref{tab:ten-types} lists the deformation type of the smooth fibers of the mirror family for each type (Theorem~\ref{thm:main-convergence}~(5), Proposition~\ref{prop:mirror-fibres}~(1)).
By the classification of smooth del Pezzo surfaces, the deformation type is determined by the degree except in degree $8$. Example~\ref{ex:n8} establishes the correspondence in the table for degree $8$.
The surface types in the leftmost column follow the notation of Sakai \cite[Tables 2--4]{Sakai01}.
At height $1$, $\widehat h_1=h_1$ is holomorphic. The rightmost column of the table shows the expansion of
$q^{\nu/24}h_{1,0}(\tau,0)=q^{\nu/24}\eta(\tau)^{-\nu}\theta_0(\tau,0)$ given by Theorem~\ref{thm:level-one-wall}. The coefficient of $q$ is the sum of $\nu$ and the number of roots of $R$.

\begin{table}[htbp]
\centering
\caption{Lattices of square-zero Looijenga pairs and expansions of $q^{\nu/24}h_{1,0}(\tau,0)$}
\label{tab:ten-types}
\footnotesize
\setlength{\tabcolsep}{4pt}
\renewcommand{\arraystretch}{1.5}
\begin{tabular}{@{}ccccccc@{}}
\toprule
Surface type & $(n,s)$ & del Pezzo surface & $\nu$ & Lattice $(R, B)$ & $\det R$ & $q^{\nu/24} h_{1,0}(\tau, 0)$ \\
\midrule
$A_0^{(1)*}$ & $(1, 1)$ & $\mathrm{Bl}_8\PP^2$ & $11$ & $E_8$ & $1$ & $1 + 251q + 4877q^2 + 49378q^3 + 360005q^4 + \dotsb$ \\
$A_1^{(1)}$ & $(2, 1)$ & $\mathrm{Bl}_7\PP^2$ & $10$ & $E_7$ & $2$ & $1 + 136q + 2081q^2 + 18152q^3 + 117028q^4 + \dotsb$ \\
$A_2^{(1)}$ & $(3, 1)$ & $\mathrm{Bl}_6\PP^2$ & $9$ & $E_6$ & $3$ & $1 + 81q + 972q^2 + 7293q^3 + 41391q^4 + \dotsb$ \\
$A_3^{(1)}$ & $(4, 1)$ & $\mathrm{Bl}_5\PP^2$ & $8$ & $D_5$ & $4$ & $1 + 48q + 454q^2 + 2912q^3 + 14486q^4 + \dotsb$ \\
$A_4^{(1)}$ & $(5, 1)$ & $\mathrm{Bl}_4\PP^2$ & $7$ & $A_4$ & $5$ & $1 + 27q + 205q^2 + 1110q^3 + 4820q^4 + \dotsb$ \\
$A_5^{(1)}$ & $(6, 1)$ & $\mathrm{Bl}_3\PP^2$ & $6$ & $A_2 \oplus A_1$ & $6$ & $1 + 14q + 87q^2 + 392q^3 + 1479q^4 + \dotsb$ \\
$A_6^{(1)}$ & $(7, 1)$ & $\mathrm{Bl}_2\PP^2$ & $5$ & $\bigl(\begin{smallmatrix} 2 & 1 \\ 1 & 4 \end{smallmatrix}\bigr)$ & $7$ & $1 + 7q + 34q^2 + 125q^3 + 406q^4 + \dotsb$ \\
$A_7^{(1)}$ & $(8, 1)$ & $\mathrm{Bl}_1\PP^2$ & $4$ & $\langle 8 \rangle$ & $8$ & $1 + 4q + 14q^2 + 40q^3 + 107q^4 + \dotsb$ \\
$A_7^{(1)\prime}$ & $(8, 2)$ & $\PP^1 \times \PP^1$ & $4$ & $A_1 = \langle 2 \rangle$ & $2$ & $1 + 6q + 22q^2 + 68q^3 + 187q^4 + \dotsb$ \\
$A_8^{(1)}$ & $(9, 3)$ & $\PP^2$ & $3$ & $0$ & $1$ & $1 + 3q + 9q^2 + 22q^3 + 51q^4 + \dotsb$ \\
\bottomrule
\end{tabular}
\end{table}

\begin{proposition}[Nonholomorphicity at height $2$]\label{prop:nonholomorphic}
For every deformation type, $\widehat h_2$ has depth $1$. Indeed, $\partial_{\bar\tau}\widehat h_{2,0}(\ii y,0)\ne0$ for every $y>0$.
\end{proposition}

\begin{proof}
In equation~\eqref{eq:intro-anomaly-wall}, set $m=2$, $k=0$, and $(\tau,z)=(\ii y,0)$.
Since $0<q<1$, each term of the sum is nonnegative by equations~\eqref{eq:W-j-formula} and \eqref{eq:product-matrix}, and since $h_{1,0}\ge\eta(\ii y)^{-\nu}>0$ and $M_{1,0;1,0}^{2,0}\ge1$, the sum is positive. Hence the depth bound $1$ is attained.
\end{proof}

\begin{proposition}[Products of height-$1$ theta elements and the Weil representation]\label{prop:level1-factor}
Change the indices of the product coefficient $\alpha_{1,i;1,j}^{1,k}$ to $r=i+j-k$, $s=k-j$, $t=k-i$ ($\bmod n$).
\begin{enumerate}
  \item The part of the transformation matrices for $S,T$ acting on the indices decomposes as
  \begin{equation}\label{eq:weil-hyp-factor}
    U_n \otimes U_n \otimes \overline{U_n} \;\cong\; U_n \otimes \rho_{\mathrm{hyp}}.
  \end{equation}
  Here $\rho_{\mathrm{hyp}}$ is the Weil representation of the finite quadratic module $((\Z/n\Z)^2,-st/n\bmod\Z)$, given by
  \[
    \rho_{\mathrm{hyp}}(T)_{(s,t),(s',t')} = \delta_{s,s'}\delta_{t,t'}\,\ee\!\left(-\frac{st}{n}\right),
    \qquad
    \rho_{\mathrm{hyp}}(S)_{(s,t),(s',t')} = \frac{1}{n}\,\ee\!\left(\frac{st' + ts'}{n}\right).
  \]
  \item The product coefficient is the product of $h_{1,r}$ and a one-variable indefinite theta series,
  \begin{equation}\label{eq:C111-all-comp}
    \alpha_{1, r + s;\, 1, r + t}^{1,\, r + s + t}(\tau, z)
    = h_{1,r}(\tau, z)\,K_{s, t}(\tau),
    \qquad
    K_{s, t}(\tau)
    = \sum_{\substack{A_1 \equiv s \bmod n \\ A_2 \equiv t \bmod n}} \frac{|A_1| + |A_2| - |A_1 + A_2|}{2}\,q^{-A_1 A_2 / n}.
  \end{equation}
  If $[\bar A:A]\nmid r$, then $h_{1,r}=0$, so the product coefficient also vanishes.
  \item The completion can also be written as $\widehat \alpha_{1,r+s;\,1,r+t}^{1,r+s+t}=h_{1,r}\widehat K_{s,t}$, where $\widehat K$ depends only on $\tau$ (for completions of indefinite theta series of signature $(1,1)$, see \cite[Ch.~2]{Zwegers02}, \cite{ABMP18}).
  It has weight $2$, transforms as
  \[
    \widehat{K}(\tau + 1) = \rho_{\mathrm{hyp}}(T)\,\widehat{K}(\tau),
    \qquad
    \widehat{K}(-1/\tau) = \tau^2\,\rho_{\mathrm{hyp}}(S)\,\widehat{K}(\tau),
  \]
  and satisfies
  \begin{equation}\label{eq:K-anomaly}
    \partial_{\bar{\tau}} \widehat{K}_{s,t}(\tau)
    = \frac{\delta_{s,0} + \delta_{t,0}}{8\pi\ii y^2}
      - \frac{\sqrt{n}}{8\pi\ii y^{3/2}} \sum_{m \bmod 2n} \overline{M_{1,0;1,s+t}^{2,m}(\tau)}\,M_{1,s;1,t}^{2,m}(\tau).
  \end{equation}
\end{enumerate}
\end{proposition}

\begin{proof}
(1) For $T$, we use $\mathfrak q_n(i)+\mathfrak q_n(j)-\mathfrak q_n(k)\equiv\mathfrak q_n(r)-st/n\pmod\Z$.
For $S$, we have $-ii'-jj'+kk'=-rr'+st'+ts'$.

(2) Let $k$ be an integer representative of the output, and let the slope of the endpoint be an irrational number with $k<\mu<k+1$.
Only one of the two broken lines with initial exponents $(u,1),(v,1)$ bends, and it bends once; the wall has slope $w=u+v-k\equiv r\bmod n$.
Then $A_1=u-w=k-v$ and $A_2=v-w=k-u$ independently range over integer representatives of $s,t$, respectively.
When the first broken line bends, its subsequent velocity is $(-A_1,0)$, so it contributes if and only if $A_1(w-\mu)>0$, with multiplicity $|A_1|$.
The same holds for the second broken line, and since $w=k-A_1-A_2$, the sum of the multiplicities is $(|A_1|+|A_2|-|A_1+A_2|)/2$.
By equation~\eqref{eq:intro-germ-wall}, the exponent of $q$ multiplying $h_{1,r}$ is $(u^2+v^2-w^2-k^2)/(2n)=-A_1A_2/n$.

(3) Substitute $\ell=a=b=c=1$ into equations~\eqref{eq:intro-anomaly-conn}--\eqref{eq:intro-anomaly-prod}. In a nonzero entry of the product matrix, the sum of the input indices agrees with the output index modulo $n$, so only $h_{1,r}$ contributes.
Translating each index by $r$ (by $2r$ at height $2$) and using equation~\eqref{eq:product-matrix}, we see that the right-hand side becomes the product of $h_{1,r}$ and the right-hand side of \eqref{eq:K-anomaly}.
Since $h_{1,r}$ is holomorphic, integrating with (2) as the initial value shows that $\widehat \alpha$ also factors in the same form.
By (1) and Theorem~\ref{thm:main-jacobi}~(1), removing the weight $-3/2$, index $1$, and matrix $U_n$ of $h_1=(h_{1,r})_r$ leaves $\widehat K$ with weight $2$, index $0$, and representation $\rho_{\mathrm{hyp}}$.
\end{proof}

\subsection{Examples of weak mixed mock modular forms}\label{subsec:examples}

We compute the theta decomposition of $h_{m,k}$ for square-zero Looijenga pairs whose boundary has $9$ or $8$ components.
At height $1$, all nonzero theta coefficients are equal to $\eta^{-\nu}$ (Theorem~\ref{thm:level-one-wall}).
In Theorem~\ref{thm:main-jacobi}~(5), set $\phi=h_m$, and write $h_{m,k,\lambda},\widehat h_{m,k,\lambda}$ for the $k$-th components of $\phi_\lambda,\widehat\phi_\lambda$, respectively. We set
\begin{equation}\label{eq:eta-theta-components}
  g_{m,k,\lambda}=\eta^{m\nu}h_{m,k,\lambda},\qquad
  h_{m,k}(\tau,z)=\eta(\tau)^{-m\nu}
  \sum_{\lambda\in R^\vee/mR}g_{m,k,\lambda}(\tau)\,\vartheta_{m,\lambda}(\tau,z).
\end{equation}
Here $\nu=12-n$.
If we set $\widehat g_{m,k,\lambda}=\eta^{m\nu}\widehat h_{m,k,\lambda}$, then $(\widehat g_{m,k,\lambda})_{k,\lambda}$ is the completion of $(g_{m,k,\lambda})_{k,\lambda}$, with weight $(m-1)\nu/2$ and depth at most $m-1$.

\begin{example}[Type $A_8^{(1)}$]\label{ex:n9}
Here $n=9$, and $A_8\subset E_8$ has index $3$. Since $R=0$, we have $\vartheta_{m,0}=1$ and $g_{m,k,0}=\eta^{3m}h_{m,k}$.

In the row $n'=9$ of Table~\ref{tab:enlarged-models}, we choose lattice coordinates in which the vertices of the triangle are $(1,1),(1,-2),(-2,1)$.
For the computations in this example, we label the boundary components $D_0,\dotsc,D_8$ by traversing the lattice points on the edges in this order, and let $O$ be the exceptional curve meeting $D_0$. Set $\chi=\chi^O_{\tau,z}$.
The boundary components and the three exceptional curves generate $\Pic(Y)$, and every generator $\beta$ satisfies $\sum_{i=0}^8 i(\beta\cdot D_i)\equiv0\pmod3$.
Hence, by Lemma~\ref{lem:weights}, $h_{m,k}=0$ whenever $3\nmid k$.
Since $M_{a,i;b,j}^{m,k}\ne0$ in equation~\eqref{eq:product-matrix} implies $k\equiv i+j\pmod3$, induction on the height using Theorem~\ref{thm:main-anomaly} shows that $\widehat h_{m,k}$ also vanishes in the same range.
Since the $S$-transformation of Theorem~\ref{thm:main-jacobi} involves the discrete Fourier transform, $\widehat h_{m,k}$ has period $3m$ in $k$, and applying $S$ twice yields $\widehat h_{m,-k}=\widehat h_{m,k}$.
The holomorphic limit $h_{m,k}$ also has these two symmetries.
Hence, grouping the indices divisible by $3$ in periods of $3m$ in the $S$-transformation of Theorem~\ref{thm:main-jacobi}~(1), we obtain
\begin{equation}\label{eq:n9-S}
  \widehat h_{m,3k}(-1/\tau)
  =\frac{(-1)^{m+1}(-\ii\tau)^{-3/2}}{\sqrt m}
    \sum_{l\bmod m}\ee(-kl/m)\,\widehat h_{m,3l}(\tau).
\end{equation}

When the output index in equation~\eqref{eq:intro-anomaly-wall} is $3k$, the integer pairs contributing in equation~\eqref{eq:product-matrix} are
$(u,v)=(3\ell,3(k-\ell))$ ($\ell\in\Z$). Since $bu-av=3(m\ell-ak)$ when $m=a+b$, we obtain
\begin{equation}\label{eq:n9-anomaly}
 \partial_{\bar\tau}\widehat h_{m,3k}
 =\frac{3\sqrt{2}}{32\pi\ii y^{3/2}}
 \sum_{\substack{a+b=m\\a,b>0}}\sqrt{mab}
 \sum_{\ell\in\Z}\overline{q^{(m\ell-ak)^2/(2abm)}}\,
 \widehat h_{a,3\ell}\widehat h_{b,3(k-\ell)}.
\end{equation}

We compare $h_{m,3k}$ with invariants of coherent sheaves on $\PP^2$.
The description of these invariants via scattering diagrams is due to Bousseau \cite{Bousseau22}.
In the notation of Arg{\"u}z \cite[(4.2)--(4.5), Conjecture 5.9]{Arguz26}, the contact vector $(r,r+3c_1)$ of rank $r=m$ and first Chern number $c_1=-k$ corresponds to $[m,3k]$.
The curve class $\beta$ corresponding to the second Chern number $c_2$ satisfies $\beta\cdot O=-m-\tfrac12 c_1(c_1+3)+c_2$.
Let $0\le k<m$. Since $\deg\beta=\beta\cdot O+m$, equation~\eqref{eq:theta-scale} implies that the exponent of $q$ in $q^{d_{m,3k}}\chi(\beta)$ is $c_2-\frac{m-1}{2m}c_1^2-\frac m8$.
Hence $h_{m,3k}$ is the series obtained by multiplying equation (5.4) of the same paper by $q^{-c_1^2/2}$ so as to match the exponent \cite[(6.2)]{Manschot19} of Vafa--Witten theory \cite{VafaWitten94}.

\emph{Height $1$.} By Theorem~\ref{thm:level-one-wall}, $g_{1,0,0}=g_{1,3,0}=g_{1,6,0}=1$.

\emph{Height $2$ (depth $1$) and Hurwitz class numbers.}
For $N\ge1$ and $\alpha\in\Q$, we write $\theta_{N,\alpha}(\tau)=\sum_{\ell\in\Z}q^{N(\ell+\alpha)^2}$.
Equation~\eqref{eq:n9-anomaly} yields
\begin{equation}\label{eq:n9-h2-shadow}
  \partial_{\bar\tau}\widehat h_{2,3k}(\tau)
  =\frac{3}{16\pi\ii y^{3/2}}\,\eta(\tau)^{-6}\,\overline{\theta_{1,-k/2}(\tau)}
  \qquad(k=0,1).
\end{equation}
Let the Zagier generating series of Hurwitz class numbers $H(N)$ ($H(0)=-1/12$) be
\[
  \mathcal H_0(\tau)=\sum_{\ell\ge0}H(4\ell)q^\ell,\qquad
  \mathcal H_1(\tau)=\sum_{\ell\ge1}H(4\ell-1)q^{\ell-1/4},
\]
and write $\widehat{\mathcal H}_0,\widehat{\mathcal H}_1$ for their real-analytic completions of weight $3/2$ \cite{Zagier75,HirzebruchZagier76}, \cite[(3.21)--(3.22)]{Manschot19}.
Differentiating the lower limit $-\bar\tau$ of the theta integral shows that the $\partial_{\bar{\tau}}$-derivative of $3\eta(\tau)^{-6}(\widehat{\mathcal H}_0, \widehat{\mathcal H}_1)$ agrees with \eqref{eq:n9-h2-shadow}.
On the subspace with basis given by the two indicator functions for $k\equiv0,3\pmod6$, $U_{18}(S)$ acts as $-\frac1{\sqrt2}\bigl(\begin{smallmatrix}1&1\\1&-1\end{smallmatrix}\bigr)$, so the transformation laws also agree.
Hence the difference $(f_0,f_1)=\eta^6(\widehat h_{2,0},\widehat h_{2,3})-3(\widehat{\mathcal H}_0,\widehat{\mathcal H}_1)$ is a holomorphic vector-valued modular form of weight $3/2$ transforming under the dual of the Weil representation of the two theta series $\sum_\ell q^{\ell^2},\sum_\ell q^{(\ell-1/2)^2}$.
For outgoing terms we have $\beta\cdot O\ge0$, so the exponents of $q$ in $h_{2,0},h_{2,3}$ are at least $7/4,1/2$, respectively. From the initial walls, $2O$ contributes $-q^{-1/4}/4$ to $h_{2,0}$. Hence, comparing holomorphic limits gives $f_0=O(q)$ and $f_1=O(q^{3/4})$.
The Weil representation of the two theta series acts by scalars on $\Gamma(4)$ \cite[Lemma 5.5]{Stromberg13}. Hence each $f_i\theta_{1,0}$ is a modular form of weight $2$ on $\Gamma(4)$.
The two components $f_0,f_1$ vanish at every cusp, and the theta series is bounded there, so $f_i\theta_{1,0}\in S_2(\Gamma(4))=0$. Therefore $f_0=f_1=0$.
Hence
\begin{align}
  g_{2,0,0} &= 3\mathcal H_0
    = -\tfrac14+\tfrac32 q+3q^2+4q^3+\tfrac92 q^4+6q^5+6q^6+\dotsb, \label{eq:n9-b20-qseries}\\
  g_{2,3,0} &= 3\mathcal H_1
    = q^{3/4}\bigl(1+3q+3q^2+6q^3+3q^4+9q^5+4q^6+\dotsb\bigr) \label{eq:n9-b23-qseries}.
\end{align}
The series $h_{2,0},h_{2,3}$ agree with the generating series of rank-$2$ rational Vafa--Witten invariants of $\PP^2$ \cite{VafaWitten94}, \cite[(6.14)]{Manschot19}. For a comparison with the Euler numbers of moduli spaces of stable sheaves, see \cite[Proposition 1.1]{BringmannManschot13}.

\emph{Height $3$ (depth at most $2$).}
By the period $9$ and reflection symmetry, the representatives are $h_{3,0},h_{3,3}$.
In equation~\eqref{eq:n9-anomaly}, replacing $\ell$ by $k-\ell$ in the $2+1$ term gives the $1+2$ term.
On the right-hand side appear $\widehat h_{2,0},\widehat h_{2,3}$ of depth $1$, and $\widehat h_3$ is expressed as a double iterated integral.
From the planar scattering diagram we obtain
\begin{align}
  g_{3,0,0} &= \tfrac19-q+3q^2+17q^3+41q^4+78q^5+120q^6+193q^7+\dotsb, \label{eq:n9-b30-qseries}\\
  g_{3,3,0} &= q^{5/3}\bigl(3+15q+36q^2+69q^3+114q^4+165q^5+246q^6+\dotsb\bigr) \label{eq:n9-b33-qseries}.
\end{align}
Dividing both expressions by $\eta^9$ yields series matching the expansion of the rank-$3$ Vafa--Witten partition function of $\PP^2$ to the displayed order \cite[(6.19), Appendix A]{Manschot19}. For the Betti numbers of rank-$3$ stable sheaves and the Appell function expression of the partition function, see \cite{Manschot11P2,Manschot17}.

\emph{Height $4$ (depth at most $3$).}
By the period $12$ and reflection symmetry, the representatives are $h_{4,0},h_{4,3},h_{4,6}$.
From the planar scattering diagram we obtain
\begin{align}
  g_{4,0,0} &= -\tfrac1{16}+\tfrac34 q-\tfrac{27}8 q^2+\tfrac{11}2 q^3+\tfrac{183}2 q^4+\tfrac{693}2 q^5+\tfrac{1829}2 q^6+\dotsb, \label{eq:n9-b40-qseries}\\
  g_{4,3,0} &= q^{21/8}\bigl(13+90q+315q^2+806q^3+1716q^4+3195q^5+\dotsb\bigr), \label{eq:n9-b43-qseries}\\
  g_{4,6,0} &= q^{3/2}\bigl(-\tfrac14+9q+\tfrac{297}4 q^2+275q^3+\tfrac{2901}4 q^4+1575q^5+\dotsb\bigr) \label{eq:n9-b46-qseries}.
\end{align}
The leading term $-q/4$ of $h_{4,6}$ corresponds to the $2$-fold cover of the $(-1)$-curve on the surface after subdivision that gives the leading term $q^{1/2}$ of $h_{2,3}$.
For the modular anomaly of Vafa--Witten partition functions of general rank, see \cite{AMP20,Alexandrov21}.
\end{example}

\begin{example}[Types $A_7^{(1)\prime}$ and $A_7^{(1)}$]\label{ex:n8}
For both types we have $n=8$ and $\nu=4$, and $R$ has rank $1$.
Let $\gamma$ be a generator of $R$ and set $d=B(\gamma,\gamma)$. We have $(s,d)=(2,2)$ for type $A_7^{(1)\prime}$ and $(s,d)=(1,8)$ for type $A_7^{(1)}$.
Write $z=x\gamma$ and set $\xi=\ee(x)$. Representing the theta index $[r\gamma/d]\in R^\vee/mR$ by $r\bmod md$, we obtain
\[
  \vartheta_{m,r}(\tau,z)=\sum_{\ell\equiv r\bmod md}q^{\ell^2/(2md)}\xi^\ell,\qquad
  h_{m,k}=\eta^{-4m}\sum_{r\bmod md}g_{m,k,r}\,\vartheta_{m,r}.
\]
For type $A_7^{(1)}$, we use the generator $\gamma$ for which the map $\lambda: s\Z/8\Z\to R^\vee/R$ of Section~\ref{subsec:sections} satisfies $\lambda(1)=[3\gamma/8]$ (equation~\eqref{eq:lambda-j-norm}).

Many coefficients $g_{m,k,r}$ in this expansion vanish, and the remaining ones satisfy symmetry relations. At height $2$, for example, three series determine all the components for type $A_7^{(1)\prime}$ and four suffice for type $A_7^{(1)}$.

If $g_{m,k,r}\ne0$, then $k\equiv2r\bmod4$ for type $A_7^{(1)\prime}$ and $r\equiv3k\bmod8$ for type $A_7^{(1)}$.
Indeed, for a curve class $\beta$ contributing to this component, the image of $\beta-mO$ in $M$ is $\sum_i(\beta\cdot D_i)p_i+\xi_\beta$ in the notation of Section~\ref{subsec:sections}.
Since the boundary degree gives $\sum_i i\,(\beta\cdot D_i)\equiv k\bmod8$, we have $s\mid k$ and $[r\gamma/d]=[\xi_\beta]=\lambda(k)$ in $R^\vee/R$, giving the stated congruences.
The completions satisfy the same conditions because the indices of the product matrix and the frequencies of the theta series are additive in~\eqref{eq:intro-anomaly-wall}.

In both types the remaining components satisfy $g_{m,-k,-r}=g_{m,k,r}$, and a period in $(k,r)$ is $(2m,m)$ for type $A_7^{(1)\prime}$ and $(m,3m)$ for type $A_7^{(1)}$.
Applying the $S$-transformation twice to the completion gives $\widehat g_{m,-k,-r}=\widehat g_{m,k,r}$. For $(k',r')$ satisfying the congruence, the Fourier kernel $\ee(-kk'/(8m)+rr'/(dm))$ of the $S$-transformation has the stated period in $(k,r)$. These symmetries pass to the holomorphic limit.
For type $A_7^{(1)\prime}$, the reflection in the root $\gamma$ fixes $O,D_i$ and belongs to $\Adm_Y$, so we may also change the sign of $r$ alone.

\emph{Height $1$.} By Theorem~\ref{thm:level-one-wall},
\[
  A_7^{(1)\prime}\colon\quad h_{1,2j}=\eta^{-4}\vartheta_{1,j},\quad h_{1,2j+1}=0,
  \qquad
  A_7^{(1)}\colon\quad h_{1,j}=\eta^{-4}\vartheta_{1,3j}.
\]
Setting $j=0$ for type $A_7^{(1)\prime}$ yields the series in Figure~\ref{fig:intro-trees} of the introduction.

\emph{Height $2$ (depth $1$).}
For type $A_7^{(1)\prime}$, $h_{2,k}=0$ for odd $k$.
The even components fall into three groups: $h_{2,0}=h_{2,8}$, $h_{2,4}=h_{2,12}$, and $h_{2,2}=h_{2,6}=h_{2,10}=h_{2,14}$.
Writing $(g_0,g_1,g_2)=(g_{2,0,0},g_{2,2,1},g_{2,0,2})$, we have
\begin{equation}\label{eq:n82-theta-decomp}
\begin{aligned}
  h_{2,0} &= \eta^{-8}\bigl(\vartheta_{2,0}\,g_0 + \vartheta_{2,2}\,g_2\bigr), \\
  h_{2,4} &= \eta^{-8}\bigl(\vartheta_{2,2}\,g_0 + \vartheta_{2,0}\,g_2\bigr), \\
  h_{2,2} &= \eta^{-8}\bigl(\vartheta_{2,1} + \vartheta_{2,3}\bigr)\,g_1.
\end{aligned}
\end{equation}
The three series obtained from the planar scattering diagram are
\begin{align*}
  g_0 &= -\tfrac{1}{4}+2q+6q^2+8q^3+18q^4+12q^5+32q^6+16q^7+42q^8+26q^9+52q^{10}+\dotsb, \\
  g_1 &= 2q+6q^2+10q^3+14q^4+18q^5+24q^6+26q^7+30q^8+40q^9+38q^{10}+\dotsb, \\
  g_2 &= q^{3/2}\bigl(4+8q+12q^2+16q^3+20q^4+24q^5+32q^6+32q^7+36q^8+48q^9+\dotsb\bigr).
\end{align*}
Set $T_0 = \theta_{8,0} + \theta_{8,1/2}$, $T_1 = \theta_{8,1/8} + \theta_{8,3/8}$, and $T_2 = \theta_{8,1/4} + \theta_{8,3/4}$.
By Theorems~\ref{thm:main-anomaly} and \ref{thm:main-jacobi}~(1), the column vector $\widehat g$ formed by the completions of $g_0,g_1,g_2$ satisfies
\begin{equation}\label{eq:n82-shadow-S}
  \partial_{\bar{\tau}} \begin{pmatrix} \widehat{g}_0 \\ \widehat{g}_1 \\ \widehat{g}_2 \end{pmatrix}
  = \frac{1}{4\sqrt{2}\pi\ii y^{3/2}} \begin{pmatrix} T_0\overline{T_0} + T_2\overline{T_2} \\ 2 T_1\overline{T_1} \\ T_2\overline{T_0} + T_0\overline{T_2} \end{pmatrix},
  \qquad
  \widehat{g}(-1/\tau)
  = \tau^2 \begin{pmatrix} 1/2 & 1 & 1/2 \\ 1/2 & 0 & -1/2 \\ 1/2 & -1 & 1/2 \end{pmatrix} \widehat{g}(\tau).
\end{equation}

For type $A_7^{(1)}$, letting $p=k\bmod2$ and setting $g_{p,\delta}=g_{2,p,3p+8\delta}$ for $\delta=0,1$, we can write
\begin{equation}\label{eq:n81-theta-decomp}
  h_{2,k}(\tau, z)
  =\eta(\tau)^{-8}\bigl(\vartheta_{2,3k}(\tau,z)\,g_{p,0}(\tau)+\vartheta_{2,3k+8}(\tau,z)\,g_{p,1}(\tau)\bigr)
  \qquad (k \bmod 16).
\end{equation}
The four series in this case are
\begin{align*}
  g_{0,0} &= -\tfrac{1}{4}+2q+6q^2+10q^3+14q^4+18q^5+24q^6+26q^7+30q^8+40q^9+36q^{10}+\dotsb, \\
  g_{0,1} &= 2q+6q^2+8q^3+18q^4+12q^5+32q^6+16q^7+42q^8+26q^9+54q^{10}+\dotsb, \\
  g_{1,0} &= q^{5/4}\bigl(3+7q+11q^2+15q^3+20q^4+23q^5+27q^6+36q^7+35q^8+39q^9+\dotsb\bigr), \\
  g_{1,1} &= q^{3/4}\bigl(1+5q+9q^2+13q^3+17q^4+21q^5+28q^6+29q^7+33q^8+44q^9+41q^{10}+\dotsb\bigr).
\end{align*}
By Theorems~\ref{thm:main-anomaly} and \ref{thm:main-jacobi}~(1), the completion $\widehat g=(\widehat g_{0,0},\widehat g_{0,1},\widehat g_{1,0},\widehat g_{1,1})^{\mathsf T}$ satisfies
\begin{equation}\label{eq:n81-shadow}
  \partial_{\bar{\tau}} \widehat{g}_{p,\delta}(\tau)
  = \frac{1}{4\sqrt{2}\pi\ii y^{3/2}} \sum_{\substack{r \bmod 16 \\ r \equiv p \pmod 2}} \theta_{8,\,(3r-8\delta)/16}(\tau)\,\overline{\theta_{8,r/16}(\tau)}
  \qquad (p, \delta \in \{0, 1\})
\end{equation}
and the transformation laws
\begin{equation}\label{eq:n81-ST}
  \widehat{g}(-1/\tau) = \tau^2 S_4\,\widehat{g}(\tau),
  \quad
  \widehat{g}(\tau + 1) = T_4\,\widehat{g}(\tau),
  \quad
  S_4 = \frac{1}{2}\begin{pmatrix} 1 & 1 & 1 & 1 \\ 1 & 1 & -1 & -1 \\ 1 & -1 & -1 & 1 \\ 1 & -1 & 1 & -1 \end{pmatrix},
  \quad
  T_4 = \operatorname{diag}(1, 1, \ii, -\ii).
\end{equation}

We compare the theta coefficients of the two deformation types with the following three Lambert series:
\begin{align}
  \Phi_{\mathrm{odd}}(\tau)
    &= \sum_{\substack{r \ge 1 \\ r\,\text{odd}}} \frac{q^{r(2r+1)/4}}{(1 - q^{r/4})^2}
     = \sum_{a = 0}^{3} \Phi_{\mathrm{odd},a}(\tau), \label{eq:n8-phi-odd} \\
  \Phi_{\mathrm{even}}(\tau)
    &= 2\sum_{t \ge 1}\frac{q^t}{(1 - q^t)^2} + 4\sum_{t \ge 1}\frac{q^{2t(t+1)}}{(1 - q^{2t})^2}, \label{eq:n8-phi-even} \\
  \Delta(\tau)
    &= -2\sum_{k \ge 1}\frac{q^{2k(4k+1)}}{(1 + q^{2k})^2} \label{eq:n8-delta}.
\end{align}
Let $\Phi_{\mathrm{odd},a}$ be the sum of the terms of $\Phi_{\mathrm{odd}}$ whose exponent of $q$ is $a/4\bmod1$.

For the theta coefficients in equations~\eqref{eq:n82-theta-decomp} and \eqref{eq:n81-theta-decomp}, numerical experiments suggest the following relations:
\begin{align}
  A_7^{(1)\prime}\quad &\quad g_0=-\tfrac14+\Phi_{\mathrm{even}},\qquad g_1=\Phi_{\mathrm{odd},0},\qquad g_2=\Phi_{\mathrm{odd},2}, \label{eq:n82-g-closed}\\
  A_7^{(1)}\quad &\quad g_{0,0}=-\tfrac14+\Phi_{\mathrm{odd},0}+\Delta,\quad g_{0,1}=\Phi_{\mathrm{even}}-\Delta,\quad
  g_{1,0}=\Phi_{\mathrm{odd},1},\quad g_{1,1}=\Phi_{\mathrm{odd},3}. \label{eq:n81-g-closed}
\end{align}
To the displayed order, the right-hand sides of both equations agreed with the expansions from the scattering diagram. We also verified the transformation laws above numerically for the vector $\widehat g$ of both types.

\emph{Height $3$ (depth at most $2$).}
For both types, $k\in\Z/24\Z$.
For type $A_7^{(1)\prime}$, we have $r\in\Z/6\Z$, and the $36$ pairs with $k\equiv2r\bmod4$ split into four orbits under the symmetries above.
For each representative, the planar scattering diagram yields the following expansions:
\begin{align*}
  g_{3,0,0} &= \tfrac{1}{9}-\tfrac{4}{3}q+6q^2+\tfrac{152}{3}q^3+\tfrac{482}{3}q^4+408q^5+792q^6+\dotsb, \\
  g_{3,0,2} &= q^{8/3}\bigl(27+120q+306q^2+648q^3+1164q^4+1908q^5+2988q^6+\dotsb\bigr), \\
  g_{3,2,1} &= q^2\bigl(10+60q+186q^2+428q^3+840q^4+1420q^5+2335q^6+\dotsb\bigr), \\
  g_{3,2,3} &= q^{4/3}\bigl(1+20q+92q^2+252q^3+549q^4+996q^5+1718q^6+\dotsb\bigr).
\end{align*}

For type $A_7^{(1)}$, we have $r\in\Z/24\Z$, and the $72$ pairs with $r\equiv3k\pmod8$ split into five orbits:
\begin{align*}
  g_{3,0,0} &= \tfrac{1}{9}-\tfrac{4}{3}q+6q^2+\tfrac{161}{3}q^3+\tfrac{536}{3}q^4+417q^5+828q^6+\dotsb, \\
  g_{3,0,8} &= q^{5/3}\bigl(3+33q+129q^2+318q^3+663q^4+1191q^5+1938q^6+\dotsb\bigr), \\
  g_{3,1,3} &= q^{7/3}\bigl(18+89q+248q^2+545q^3+991q^4+1712q^5+2582q^6+\dotsb\bigr), \\
  g_{3,1,11} &= q^2\bigl(10+59q+180q^2+425q^3+828q^4+1415q^5+2316q^6+\dotsb\bigr), \\
  g_{3,1,19} &= q^2\bigl(9+58q+183q^2+424q^3+831q^4+1410q^5+2317q^6+\dotsb\bigr).
\end{align*}

\emph{Isomorphism classes of the mirror surfaces.} Using the formula at height $1$, we show that a smooth fiber $Z_\chi$ of the mirror family is isomorphic to $\PP^1\times\PP^1$ for type $A_7^{(1)\prime}$ and to $\mathbb F_1=\mathrm{Bl}_1\PP^2$ for type $A_7^{(1)}$. By Lemma~\ref{lem:character-restriction} we may assume that $\chi=\chi^O_{\tau,z}$.
The translation $\zeta\mapsto\zeta+1/2$ of the boundary $E_\tau$ lifts to the normal bundle as $(\ee(\zeta),v)\mapsto(-\ee(\zeta),v)$, and by equation~\eqref{eq:tate-theta} acts on $\sigma_{1,j}$ by multiplication by $(-1)^j$.
Since the lift has the freedom of scalar multiplication, Proposition~\ref{prop:finite-isom} implies that this translation extends to an automorphism of the surface pair if and only if either all even components or all odd components of $h_{1,j}$ vanish.
For type $A_7^{(1)\prime}$, the odd components vanish. For type $A_7^{(1)}$, the map $x\mapsto[\vartheta_{1,3j}(\tau,x\gamma)]_{j\bmod 8}$ is the embedding of $E_\tau$ by the complete linear system of degree $8$ in equation~\eqref{eq:tate-theta}. Shifting $x$ to $x+1/2$ multiplies the $j$-th component by $(-1)^j$ and changes the projective image, so this condition does not hold.
On $\PP^1\times\PP^1$, the complete linear systems of degree $2$ on the boundary defined by the two projections are preserved by this translation, so it extends to a product of automorphisms of the factors.
On $\mathrm{Bl}_1\PP^2$, an automorphism must fix the intersection point of the unique $(-1)$-curve with the boundary, so the translation does not extend.

For the Hirzebruch surfaces $\PP^1\times\PP^1$ and $\mathbb F_1$, see \cite{Yoshioka95} for the Betti numbers of rank-$2$ stable sheaves
and \cite{Manschot12Hirz,Alexandrov21} for the Vafa--Witten partition functions.
\end{example}

\subsection{Computation of coefficients via planar tropical trees}\label{subsec:tropical-trees}

For type $A_7^{(1)\prime}$ in Example~\ref{ex:n8}, substituting $g_1=2q+6q^2+10q^3+\dotsb$ into equation~\eqref{eq:n82-theta-decomp} yields
\begin{equation}\label{eq:b22-from-theta}
\begin{aligned}
  h_{2,2}(\tau,z)
  &=\eta(\tau)^{-8}\bigl(\vartheta_{2,1}(\tau,z)+\vartheta_{2,3}(\tau,z)\bigr)g_1(\tau)\\
  &=q^{19/24}\Bigl(2(\xi+\xi^{-1})+
  \bigl(2(\xi^3+\xi^{-3})+22(\xi+\xi^{-1})\bigr)q+\dotsb\Bigr).
\end{aligned}
\end{equation}
Using the Gross--Pandharipande--Siebert formula \cite[Proposition 2.7, Theorem 2.8]{GPS10}, we compute the coefficient $22$ of $q^{43/24}\xi$ in this expansion from a weighted sum of planar tropical trees.

\smallskip
\noindent
\begin{minipage}[c]{.60\linewidth}
  \setlength{\parindent}{1em}%
  \indent For this surface we use the following toric model.
  Let the primitive generators of the rays of the complete fan in Figure~\ref{fig:trop-fan} be
  \[
    \begin{aligned}
      w_0=r_0&=(1,1),   & r_1&=(0,1),\\
      w_1=r_2&=(-1,1),  & r_3&=(-1,0),\\
      w_2=r_4&=(-1,-1), & r_5&=(0,-1),\\
      w_3=r_6&=(1,-1),  & r_7&=(1,0).
    \end{aligned}
  \]
  In the toric surface defined by this fan, we blow up one point on each boundary component corresponding to $w_0,\dotsc,w_3$, avoiding the nodes of the boundary.
  Let $D_i$ be the strict transform of the boundary component corresponding to $r_i$, and let $E_j$ be the exceptional curve corresponding to $w_j$.
\end{minipage}\hfill
\begin{minipage}[c]{.38\linewidth}
  \centering
  \TropFan
  \captionof{figure}{The fan of the toric surface.}\label{fig:trop-fan}
\end{minipage}\par\smallskip

Let $a=(a_0,a_1,a_2,a_3)\in\Z_{\ge0}^4$, and for each $j$ let $p_j$ be a partition of $a_j$.
For each part $d$ of $p_j$, place one incoming edge of direction $w_j$ and weight $d$ on a line in general position.
Its vector is $dw_j$, and incoming edges with the same vector are treated as distinct.
We count planar tropical trees $T$ in which these incoming edges merge in pairs into a single outgoing edge.
Let the lengths of the internal edges be positive; if the vectors of the two edges entering a vertex $V$ are $u_V,v_V$, then the vector of the edge leaving that vertex is $u_V+v_V$.

Since the outgoing edge of a tree contributing to $h_{2,2}$ satisfies $\sum_j a_jw_j=-2r_1=(0,-2)$,
we can write $a=(u,v,u+1,v+1)$ ($u,v\in\Z_{\ge0}$).
We write $m_{j,d}$ for the number of times a part $d$ occurs in $p_j$.
We define the weighted sum $c(a)\in\Q$ over all tuples of partitions $(p_0,p_1,p_2,p_3)$ and all trees $T$ corresponding to each tuple by
\[
  c(a)=\sum_{p_j\vdash a_j\ (0\le j\le3)}
  \underbrace{\prod_{j,d}\frac{1}{m_{j,d}!}\left(\frac{(-1)^{d-1}}{d^2}\right)^{m_{j,d}}}_{\text{partition weight}}
  \sum_T\underbrace{\prod_V|\det(u_V,v_V)|}_{\text{tree multiplicity}}.
\]

The curve class $\beta$ for $a$ is determined by $\beta\cdot D_i=2\delta_{i1}$ and $\beta\cdot E_j=a_j$ \cite[Theorems 3.25, 3.33]{GHK15Mirror}. Indeed, $D_i,E_j$ generate $\Pic(Y)$.
In this computation we set $O=E_0$ and represent the generator $\gamma$ of $R$ by $E_1+E_3-2E_0-2D_0-D_1-D_7$.
Then $\deg\beta=u+2$ and $-\beta\cdot\gamma=2(u-v)+1$.
Hence, by equations~\eqref{eq:theta-scale} and \eqref{eq:chosen-components}, we obtain
\begin{equation}\label{eq:tropical-term}
  h_{2,2}(\tau,z)=q^{19/24}\sum_{u,v\ge0}c(u,v,u+1,v+1)\,q^u\xi^{2(u-v)+1}.
\end{equation}
The term $q^{43/24}\xi$ corresponds to $u=v=1$, that is, $a=(1,1,2,2)$.
Summing the contributions of the $11$ trees in Figure~\ref{fig:trop-22} by partition gives $c(1,1,2,2)=6-20-20+56=22$.

\begin{figure}[H]
  \TropTwentyTwo
  \caption{The trees giving the coefficient of $q^{43/24}\xi$ in $h_{2,2}$. Numbers on incoming edges indicate weights ($1$ is omitted), and numbers at vertices indicate $|\det(u_V,v_V)|$. Below each tree we display the product of the partition weight and the tree multiplicity.}\label{fig:trop-22}
\end{figure}

\subsection{Eta correction and nonnegative integrality}\label{subsec:bps-examples}

Let $\kappa=\gcd(m,k)$.
Using $g_{m,k,\lambda}$ from equation~\eqref{eq:eta-theta-components}, we can write the series in Conjecture~\ref{conj:eta-bps} as
\[
  g^{\mathrm{BPS}}_{m,k,\lambda}(\tau)
  =\sum_{r\mid\kappa}
    \frac{\mu(r)(-1)^{\kappa-\kappa/r}}{r^2}\,
    \frac{\eta(\tau)^{m\nu}}{\eta(r\tau)^{(m/r)\nu}}
    \sum_{\substack{\lambda'\in R^\vee/((m/r)R)\\r\lambda'=\lambda}}
    g_{m/r,k/r,\lambda'}(r\tau).
\]
For both types in Example~\ref{ex:n8}, they are as follows. To the displayed order, all coefficients are nonnegative integers.

\noindent\emph{Height $2$.}
\begin{align*}
  A_7^{(1)\prime}\qquad g^{\mathrm{BPS}}_{2,0,0} &= 12q^2+24q^4+56q^6+48q^8+88q^{10}+\dotsb,\\
  g^{\mathrm{BPS}}_{2,2,1} &= 2q+6q^2+10q^3+14q^4+18q^5+24q^6+26q^7+30q^8+\dotsb,\\
  g^{\mathrm{BPS}}_{2,0,2} &= q^{3/2}\bigl(4+8q+12q^2+16q^3+20q^4+24q^5+32q^6+\dotsb\bigr),\displaybreak[1]\\
  A_7^{(1)}\qquad g^{\mathrm{BPS}}_{2,0,0} &= 12q^2+2q^3+20q^4+6q^5+48q^6+10q^7+36q^8+14q^9+\dotsb,\\
  g^{\mathrm{BPS}}_{2,0,8} &= 2q+6q^2+8q^3+18q^4+12q^5+32q^6+16q^7+42q^8+\dotsb,\\
  g^{\mathrm{BPS}}_{2,1,3} &= q^{5/4}\bigl(3+7q+11q^2+15q^3+20q^4+23q^5+27q^6+\dotsb\bigr),\\
  g^{\mathrm{BPS}}_{2,1,11} &= q^{3/4}\bigl(1+5q+9q^2+13q^3+17q^4+21q^5+28q^6+\dotsb\bigr).\\
\intertext{\noindent\emph{Height $3$.}}
  A_7^{(1)\prime}\qquad g^{\mathrm{BPS}}_{3,0,0} &= 60q^3+177q^4+324q^5+876q^6+1524q^7+1872q^8+3528q^9+\dotsb,\\
  g^{\mathrm{BPS}}_{3,0,2} &= q^{8/3}\bigl(27+120q+306q^2+648q^3+1164q^4+1908q^5+\dotsb\bigr),\\
  g^{\mathrm{BPS}}_{3,2,1} &= q^2\bigl(10+60q+186q^2+428q^3+840q^4+1420q^5+\dotsb\bigr),\\
  g^{\mathrm{BPS}}_{3,2,3} &= q^{4/3}\bigl(1+20q+92q^2+252q^3+549q^4+996q^5+\dotsb\bigr),\displaybreak[1]\\
  A_7^{(1)}\qquad g^{\mathrm{BPS}}_{3,0,0} &= 63q^3+195q^4+333q^5+912q^6+1539q^7+1926q^8+3555q^9+\dotsb,\\
  g^{\mathrm{BPS}}_{3,0,8} &= q^{5/3}\bigl(3+33q+129q^2+318q^3+663q^4+1191q^5+\dotsb\bigr),\\
  g^{\mathrm{BPS}}_{3,1,3} &= q^{7/3}\bigl(18+89q+248q^2+545q^3+991q^4+1712q^5+\dotsb\bigr),\\
  g^{\mathrm{BPS}}_{3,1,11} &= q^2\bigl(10+59q+180q^2+425q^3+828q^4+1415q^5+\dotsb\bigr),\\
  g^{\mathrm{BPS}}_{3,1,19} &= q^2\bigl(9+58q+183q^2+424q^3+831q^4+1410q^5+\dotsb\bigr).
\end{align*}

\printbibliography[title={References}]

\par\bigskip
\begingroup\small
\noindent\textsc{Yuma Mizuno, School of Mathematical Sciences, University College Cork, Western Road, Cork, Ireland.}\par
\noindent Email address: \href{mailto:YMizuno@ucc.ie}{\texttt{YMizuno@ucc.ie}}
\par\endgroup

\end{document}